\documentclass[10pt,letterpaper,twoside,reqno]{amsart}
\usepackage[letterpaper,hmargin=1.25in,vmargin=1in,headheight=12pt,headsep=16pt]{geometry}
\usepackage[T1]{fontenc}
\usepackage{lmodern}
\usepackage{combelow}
\usepackage{amsmath,amssymb,amsthm,mathtools}
\usepackage{enumitem}
\usepackage{xcolor}
\definecolor{refgreen}{RGB}{0,120,42}
\definecolor{citered}{RGB}{195,18,24}
\usepackage[bookmarksnumbered=true,colorlinks=true,
  linkcolor=refgreen,citecolor=citered,urlcolor=black]{hyperref}
\hypersetup{pdftitle={Global well-posedness of KP-I on T\texttwosuperior\space in the energy space},
  pdfauthor={Francisc Bozgan and Alexandru F. Radu}}

\makeatletter
\renewcommand{\subsection}{\@startsection{subsection}{2}{\z@}%
  {1.0\linespacing plus .3\linespacing minus .15\linespacing}%
  {.35\linespacing}{\normalfont\bfseries\raggedright}}
\makeatother

\numberwithin{equation}{section}
\newtheorem{theorem}{Theorem}[section]
\newtheorem{proposition}[theorem]{Proposition}
\newtheorem{lemma}[theorem]{Lemma}
\newtheorem{corollary}[theorem]{Corollary}
\theoremstyle{definition}
\newtheorem{remark}[theorem]{Remark}
\newcommand{\T}{\mathbb T}
\newcommand{\Z}{\mathbb Z}
\newcommand{\R}{\mathbb R}
\DeclareMathOperator{\Rea}{Re}
\DeclareMathOperator{\supp}{supp}
\title[Global well-posedness of KP-I on $\mathbb{T}^2$ in the energy space]
  {Global well-posedness of KP-I on $\mathbb{T}^2$\\in the energy space}
\author{Francisc Bozgan}
\address{NYUAD Research Institute, New York University Abu Dhabi,
Saadiyat Island, PO Box 129188, Abu Dhabi, United Arab Emirates}
\email{ftb208@nyu.edu}
\author{Alexandru F. Radu}
\address{Simion Stoilow Institute of Mathematics of the Romanian
Academy, 21 Calea Grivi\cb{t}ei, 010702 Bucharest, Romania}
\email{alexandru.radu@imar.ro}
\date{}

\begin{document}
\flushbottom
\displaywidowpenalty=10000
\begin{abstract}
We prove that the flow associated with the Kadomtsev--Petviashvili I equation on $\T^2$, initially defined for regular data, extends uniquely to a global continuous flow on the energy space $\mathbf E^1$. The resulting solutions conserve the spatial mean, the mass and the Hamiltonian. If the initial data lie in $\mathbf E^\sigma$ for some integer $\sigma\geq 2$, then the corresponding solution belongs to $C(\R;\mathbf E^\sigma)$. On bounded subsets of $\mathbf E^1$ the flow is Lipschitz in the $L^2$ metric, uniformly on compact time intervals. The main ingredient of the proof is a periodic trilinear estimate, obtained by counting lattice points near the resonance surface, which controls the full range of low longitudinal frequencies in a single square sum and avoids the logarithmic loss arising from summation over dyadic frequency intervals.
\end{abstract}
\maketitle

\setlength{\parindent}{12pt}
\setlength{\parskip}{1.25pt plus .75pt minus .5pt}
\setlength{\abovedisplayskip}{8.5pt plus 2.5pt minus 2pt}
\setlength{\belowdisplayskip}{8.5pt plus 2.5pt minus 2pt}
\setlength{\abovedisplayshortskip}{4pt plus 1pt}
\setlength{\belowdisplayshortskip}{6pt plus 2pt minus 1pt}
\setlength{\jot}{4pt}

\section{Introduction}\label{sec:introduction}

We consider the initial value problem for the periodic Kadomtsev--Petviashvili I equation on the square torus $\T^2 = (\R/2\pi\Z)^2$,
\begin{equation}\label{eq:KP}
\partial_t u + \partial_x^3 u - \partial_x^{-1}\partial_y^2 u + \partial_x\Big(\frac{u^2}{2}\Big) = 0, \qquad u(0,x,y) = \phi(x,y).
\end{equation}
With the normalization of~\eqref{eq:KP}, the transverse term is~$-\partial_x^{-1}\partial_y^2 u$ for KP-I and~$+\partial_x^{-1}\partial_y^2 u$ for KP-II. Both equations were derived on~$\R^2$ to determine whether a solitary wave of the Korteweg--de Vries equation remains stable when its amplitude and phase are allowed to vary slowly with~$y$.

Kadomtsev and Petviashvili \cite{KP} introduced the equation to describe weakly nonlinear dispersive waves propagating mainly in the $x$ direction with weak transverse effects in $y$. For solutions independent of $y$, \eqref{eq:KP} reduces to the periodic Korteweg--de Vries equation. In the water wave problem the sign of the transverse term in \eqref{eq:KP} corresponds to strong surface tension \cite{KSSSemi}. For justifications of the KP approximation we refer to Lannes and Saut \cite{LannesSaut} and Ming, Zhang and Zhang \cite{MZZ}.

\subsection{The main result}

We use normalized Haar measure $d\mu=(2\pi)^{-2}dxdy$ on $\T^2$ and set
\begin{equation*}
\widehat{f}(m, n) = \int_{\T^2} f(x, y)e^{-i(mx+ny)}\,d\mu(x, y), \qquad \Gamma = \{(m, n) \in \Z^2 : m \neq 0\}.
\end{equation*}
The multiplier $\partial_x^{-1}$ has symbol $(im)^{-1}$ on $\Gamma$ and zero for $m=0$. All initial data and solutions are real valued and satisfy $\widehat{f}(0, n)=0$ for $n \neq 0$. Thus the $x$-mean of $f$ is the constant $\widehat{f}(0,0)$, which can be arbitrary. We say that $f$ has zero $x$-mean if $\widehat{f}(0, n)=0$ for all $n \in \Z$.

Following Ionescu, Kenig and Tataru \cite{IKT} and Zhang \cite{Zhang}, let
\begin{equation}\label{eq:energy-weight}
p(m,n) = 1 + \frac{|n|}{|m|(1+|m|)}, \qquad (m,n) \in \Gamma.
\end{equation}
For an integer $\sigma \geq 1$, $\mathbf E^\sigma = \mathbf E^\sigma(\T^2)$ consists of the real distributions $\phi$ on $\T^2$ with $\widehat{\phi}(0,n) = 0$ for $n \neq 0$ and
\begin{equation}\label{eq:Enorm}
\|\phi\|_{\mathbf E^\sigma}^2 = |\widehat{\phi}(0,0)|^2 + \big\|p(m,n)(1+|m|)^\sigma \widehat{\phi}(m,n)\big\|_{\ell^2(\Gamma)}^2 < \infty.
\end{equation}
In particular,
\begin{equation}\label{eq:energy-norm-equivalence}
\|\phi\|_{\mathbf E^1}^2 \sim |\widehat{\phi}(0,0)|^2 + \|\partial_x\phi\|_{L^2}^2 + \|\partial_x^{-1}\partial_y\phi\|_{L^2}^2.
\end{equation}
Here $\|\cdot\|_{L^r}$ denotes the $L^r(\T^2)$ norm. We use $A \lesssim B$ for $A \leq CB$ with a constant independent of the frequencies and the varying parameters in the estimate, and $A \sim B$ for $A \lesssim B \lesssim A$. Subscripts indicate additional dependence of the constant.

As in \cite{IKT} we set $\mathbf E^\infty = \bigcap_{\sigma \geq 1}\mathbf E^\sigma$ with the Fr\'echet topology induced by the norms \eqref{eq:Enorm}. For $v \in \mathbf E^1$ we denote the mass and the Hamiltonian by
\begin{equation}\label{eq:conserved-energies}
\widetilde{E}^0(v) = \int_{\T^2} v^2\,d\mu, \qquad \widetilde{E}^1(v) = \int_{\T^2} \Big((\partial_x v)^2 + (\partial_x^{-1}\partial_y v)^2 - \frac{v^3}{3}\Big)\,d\mu.
\end{equation}
The cubic integral is finite by Lemma \ref{lem:L4} applied to $v - \widehat{v}(0,0)$. By a distributional solution on an interval $I$ we mean a real $u \in C(I;L^2(\T^2))$ with $\widehat{u}(t,0,n) = 0$ for $n \neq 0$ which satisfies the differential equation in \eqref{eq:KP} in $\mathcal{D}'(I^\circ \times \T^2)$.

We can now state the analogue on $\T^2$ of the main result of Ionescu, Kenig and Tataru~\cite{IKT}.

\begin{theorem}\label{thm:main}
The following statements hold for the initial value problem \eqref{eq:KP}.
\begin{enumerate}[label=(\roman*),leftmargin=*]
\item For every $\phi \in \mathbf E^\infty$ there exists a unique global distributional solution $u \in C(\R;\mathbf E^\infty)$ with $u(0) = \phi$. Let $S^\infty(t)\phi = u(t)$. For every $T > 0$ and every integer $\sigma \geq 1$,
\begin{equation}\label{eq:target-persistence}
\sup_{|t| \leq T}\|S^\infty(t)\phi\|_{\mathbf E^\sigma} \leq C(T,\sigma,\|\phi\|_{\mathbf E^1})\|\phi\|_{\mathbf E^\sigma}.
\end{equation}
\item For every $T > 0$ the mapping $\phi \mapsto S^\infty(\cdot)\phi|_{[-T,T]}$ extends uniquely to a continuous mapping
\begin{equation}\label{eq:target-flow}
S_T^1 : \mathbf E^1 \longrightarrow C([-T,T];\mathbf E^1).
\end{equation}
The extensions agree on common time intervals and for every $\phi \in \mathbf E^1$ define a global distributional solution $u \in C(\R;\mathbf E^1)$ with $u(0) = \phi$. Writing $S(t)\phi = u(t)$, we have $S(0) = \mathrm{Id}$ and $S(t+s) = S(t)S(s)$ for all $s,t \in \R$. Moreover, for every $R > 0$ and all $\phi,\psi \in \mathbf E^1$ with $\|\phi\|_{\mathbf E^1} + \|\psi\|_{\mathbf E^1} \leq R$,
\begin{equation}\label{eq:target-lipschitz}
\sup_{|t| \leq T}\|S(t)\phi - S(t)\psi\|_{L^2} \leq C_{R,T}\|\phi - \psi\|_{L^2}.
\end{equation}
\item For every $\phi \in \mathbf E^1$ and $t \in \R$ we have $\int_{\T^2} S(t)\phi\,d\mu = \int_{\T^2} \phi\,d\mu$ and
\begin{equation}\label{eq:target-conservation}
\widetilde{E}^0(S(t)\phi) = \widetilde{E}^0(\phi), \qquad \widetilde{E}^1(S(t)\phi) = \widetilde{E}^1(\phi).
\end{equation}
\end{enumerate}
\end{theorem}

In particular, given $\phi \in \mathbf E^1$, for every sequence $\phi_j \in \mathbf E^\infty$ converging to $\phi$ in $\mathbf E^1$ and every $T > 0$ we have
\begin{equation}\label{eq:intro-approximation}
S^\infty(\cdot)\phi_j \longrightarrow S_T^1(\phi) \quad \text{in } C([-T,T];\mathbf E^1).
\end{equation}
Uniqueness in part (ii) means that the limit in \eqref{eq:intro-approximation} is independent of the approximation. The question of uniqueness among all distributional solutions in $C(I;\mathbf E^1)$ is left open here. In Section \ref{sec:persistence} we prove uniqueness in $C(I;\mathbf E^3)$ for every compact interval $I$, and show that $S(\cdot)\phi \in C(\R;\mathbf E^\sigma)$ if $\phi \in \mathbf E^\sigma$, $\sigma \geq 2$ an integer.

\subsection{Previous results}

On $\R^2$, the difficulty with a direct iteration of the integral equation associated to \eqref{eq:KP} was pointed out by Molinet, Saut and Tzvetkov \cite{MSTIll}. They showed that the flow map fails to be $C^2$ at the origin in the usual anisotropic Sobolev spaces. Even at the level of the energy space, Koch and Tzvetkov \cite{KT} proved that the flow map fails to be uniformly continuous on bounded sets. The estimate \eqref{eq:target-lipschitz} on $\T^2$ measures the distance between two solutions in $L^2$.

For early existence results at high regularity we refer to Ukai \cite{Ukai} and I\'orio and Nunes \cite{IorioNunes}, for the higher energy theory on $\R^2$ to \cite{MSTGlobal,Kenig04,MSTBackground}, and for results in weighted spaces to \cite{CKS,CIKS}. Ionescu, Kenig and Tataru \cite{IKT} proved global well-posedness on $\R^2$ in the energy space. They localized the solution in time on intervals whose length depends on the $x$ frequency and combined bilinear estimates and energy estimates with a Bona--Smith approximation argument \cite{BonaSmith}.

In $H^{s,0}(\R^2)$, with Fourier weight $(1+|\xi|^2)^{s/2}$ in the $x$ variable, local well-posedness was proved for $s = 1$ by Guo, Peng and Wang \cite{GPW} and for $s > 1/2$ independently by Guo \cite{Guo} and Kinoshita, Sanwal and Schippa \cite{KSSQuasi}. Guo and Molinet \cite{GuoMolinet} obtained unconditional local well-posedness in $H^{s,0}(\R^2)$ for $s > 3/4$ and unconditional global well-posedness in the energy space.

For the periodic problem, Schwarz \cite{Schwarz} constructed global weak solutions for small data by Fourier--Galerkin approximation, and Colliander \cite{CollianderPeriodic} removed the restriction on the size of the data (see also Wu and Wen \cite{WuWen}). Isaza, Mej\'ia and Stallbohm \cite{IMS92} proved local existence and uniqueness in $H^s$ for $s \geq 3$. Saut and Tzvetkov \cite{STPeriodic} showed how resonances on the lattice obstruct the usual bilinear estimates in Bourgain spaces for equations of KP-I type. On both $\T^2$ and $\R \times \T$, Ionescu and Kenig \cite[Theorems 9.1.1 and 9.1.2]{IKPeriodic} proved global well-posedness in the second energy space, with Fourier weight $1 + m^2 + n^2/m^2$ on $\Gamma$. On the cylinder $\R \times \T$, Robert \cite{RobertCylinder} proved global well-posedness in the first energy space and extended the stability result of Rousset and Tzvetkov \cite{RT} for KdV line solitons of sufficiently small speed.

For higher order KP equations we refer to Saut and Tzvetkov \cite{STHigher,STFifth} and, in the periodic case, to Robert \cite{RobertIll,RobertFifth}. For KP-I with generalized dispersion see \cite{SanwalSchippa,KSSQuasi,KSSSemi} in two dimensions and Herr, Sanwal and Schippa \cite{HSS} in three. At negative regularity, Carles \cite{Carles} proved norm inflation in $H^{s,0}$ for $s < -1$. The second author \cite{Radu26} constructed infinitely many weak singular solutions of periodic KP-I with zero initial data in $C_t H^{-\sigma,0}$ for every $\sigma > 0$.

On $\T^2$ the result closest to Theorem \ref{thm:main} is due to Zhang \cite[Theorem 1.1]{Zhang}. Using the short-time method of \cite{IKT}, Zhang proved global existence and uniqueness in $C(\R;\mathbf E^\infty)$ and obtained a continuous extension of this flow to the Besov space $B^1_{2,1}$ for a time depending on the $B^1_{2,1}$ norm of the data. To compare the two spaces let $I_k = \{m \in \Z : 2^{k-1} \leq |m| < 2^k\}$, $k \geq 1$, as in \cite{Zhang}. For $\phi$ of zero $x$-mean,
\begin{equation}\label{eq:intro-summations}
\|\phi\|_{\mathbf E^1} \sim \Big(\sum_{k \geq 1} 2^{2k}\|p\,\widehat{\phi}\|_{\ell^2(I_k \times \Z)}^2\Big)^{\frac{1}{2}}, \qquad
\|\phi\|_{B^1_{2,1}} = \sum_{k \geq 1} 2^k\|p\,\widehat{\phi}\|_{\ell^2(I_k \times \Z)}.
\end{equation}
For instance, take $\widehat{\phi}(\pm 2^j,0) = 2^{-j}/j$ for $j \geq 1$ with all other coefficients zero. Since $p(m,0) = 1$, we have
\begin{equation*}
2^{j+1}\|p\,\widehat{\phi}\|_{\ell^2(I_{j+1} \times \Z)} = 2^{j+1}\Big(2\frac{2^{-2j}}{j^2}\Big)^{\frac{1}{2}} = \frac{2\sqrt{2}}{j}.
\end{equation*}
By \eqref{eq:intro-summations}, $\phi \in \mathbf E^1 \setminus B^1_{2,1}$. On $B^1_{2,1}$ the flow in Theorem \ref{thm:main} agrees with Zhang's flow on its interval of existence by density of smooth data and the continuous inclusion $B^1_{2,1} \subset \mathbf E^1$.

\subsection{The summation over low frequencies}

Consider two classical solutions $u_1,u_2$ with zero $x$-mean, and put $w = u_1 - u_2$, $z = (u_1 + u_2)/2$ and $\mathcal{L} = \partial_x^3 - \partial_x^{-1}\partial_y^2$. Subtracting the equations and integrating by parts gives
\begin{equation}\label{eq:difference-equation}
(\partial_t + \mathcal{L})w + \partial_x(zw)=0, \qquad \frac{d}{dt}\|w(t)\|_{L^2}^2=-\int_{\T^2} (\partial_x z)w^2\,d\mu.
\end{equation}
The conservation laws give a bound on $\|z(t)\|_{\mathbf E^1}$ by Lemma~\ref{lem:global-energy-bound}. In \eqref{eq:difference-equation} it is important to use only the $L^2$ regularity of $w$ in both factors. In particular, when the two factors $w$ have comparable high $x$ frequencies of size $H$, one has to sum over all lower frequencies of $\partial_x z$.

Let $H = 2^{k_{\max}}$, $M = 2^{k_{\min}}$ be the largest and smallest of the three dyadic scales $2^{k_i}$. For functions $f_i$ of $(m, n, \tau)$ supported in $|m|\sim 2^{k_i}$ and $|\tau-\omega(m, n)|\leq 2J_i$, where $\omega(m, n) = m^3+n^2/m$, write the trilinear estimate in the form
\begin{equation*}
\sum_{(m, n)\in \Gamma}\int_\R |(f_1 * f_2)(m, n, \tau)f_3(m, n, \tau)|\,d\tau\leq C (J_1J_2J_3)^{\frac{1}{2}} \prod_{i=1}^3 \|f_i\|_{\ell^2_{m, n} L^2_\tau}.
\end{equation*}
For Zhang's sharp dyadic intervals with $J_i = 2^{j_i}$ and $j_{\mathrm{med}}\geq k_{\max}-5$, \cite[Proposition 3.4(i)]{Zhang} gives $C\lesssim H^{-1}$ if $j_{\max}\leq k_1+k_2+k_3-20$ or if the largest modulation occurs at a frequency strictly above the lowest scale. When $j_{\max}\geq k_1+k_2+k_3-20$ and the largest modulation occurs on the lowest frequency, \cite[Proposition 3.4(ii)]{Zhang} gives $C\lesssim H^{-3/4}M^{-1/4}$. In the resonant range $J_{\max}\ll H^2 M$, the estimate on a single annulus of Kinoshita, Sanwal and Schippa \cite[Proposition 4.9, (37)]{KSSpre} gives $C\lesssim H^{-1}$ for $\alpha = 2$ and $J_{\mathrm{med}}\geq H$. Here the subscripts $\min$, $\mathrm{med}$ and $\max$ refer to the increasing rearrangement of the three indices or widths.

Suppose that we had $C \lesssim H^{-1}$ on every low annulus. In the energy estimate we use intervals of length comparable to $\delta/H$, $0 < \delta \leq 1$, at frequency $H$. On a unit time interval we would have to add up $O(H/\delta)$ such bounds. For $H = 2^k$, denoting by $P_\ell$ the projection to $|m| \sim 2^\ell$ and putting $b_\ell = 2^\ell\|p\,\widehat{P_\ell z}\|_{\ell^2}$, the sum in the low frequency would then be of the form
\begin{equation*}
\frac{H}{\delta}\frac{1}{H}\sum_{\ell=0}^k b_\ell \leq \frac{\sqrt{k+1}}{\delta}\Big(\sum_{\ell=0}^k b_\ell^2\Big)^{\frac{1}{2}}.
\end{equation*}
For equal $b_\ell$ this is an equality. The logarithmic divergence in trying to reach $\mathbf E^1$ on $\T^2$ was pointed out by Robert \cite[p.~1775]{RobertCylinder}. In Remark \ref{rem:sharpness-H-inverse} we give an example with $J_1 = J_2 = J_3 = H$ for which $C \gtrsim H^{-1}$ on each of the $k$ annuli $M = 2^\ell$, $0 \leq \ell < k$.

In the bilinear estimate, interpolation with a bound involving $p$ on one factor gives a summable power of $M^{-1}$ (Lemma \ref{lem:dyadic-bilinear}). For \eqref{eq:difference-equation}, when $z$ has the low frequency, the derivative on $z$ already requires one power of $M$. Our main estimate, Lemma \ref{lem:low-frequency-trilinear}, allows us to take the entire sum of low frequencies inside the trilinear form. More precisely, for $|m| \sim H$ on the supports of $f_1,f_2$ and $1 \leq |m| \lesssim H$ on the support of $f_3$, we get
\begin{equation*}
C \lesssim \min\Big\{\frac{1}{H},\Big(\frac{H}{J_{\max}}\Big)^{\frac{1}{2}}\Big\}, \qquad J_{\mathrm{med}} \geq H.
\end{equation*}
In particular the bound by $H^{-1}$ also holds on a single annulus when the largest modulation falls on the lowest frequency.

\subsection{Outline of the proof}

We explain the count giving the factor $H^{-1}$. On reflecting the third factor in all variables, we have $\mathbf{k}_1 + \mathbf{k}_2 + \mathbf{k}_3 = 0$, $\tau_1 + \tau_2 + \tau_3 = 0$, where $\mathbf{k}_i = (m_i,n_i)$. By Lemma \ref{lem:resonance-geometry} the resonance function is
\begin{equation*}
\Omega = \sum_{i = 1}^3 \omega(\mathbf{k}_i) = m_1m_2m_3(3 - \rho^2), \quad \rho = \frac{n_1m_2 - n_2m_1}{m_1m_2m_3}.
\end{equation*}
By a permutation we can assume $J_3=J_{\max}$ and $|m_1| \sim H$. Fixing $(\mathbf{k}_3, \tau_3)$ restricts $\Omega$ to an interval of length $O(J_{\mathrm{med}})$. A bound $A$ for the number of admissible pairs $(\mathbf{k}_1, \mathbf{k}_2)$, localized in slope as in Lemma \ref{lem:cell-cauchy-schwarz}, gives the factor $(J_{\min}A)^{1/2}$ by Cauchy--Schwarz. Thus we need
\begin{equation*}
A \lesssim \frac{J_{\max}J_{\mathrm{med}}}{H^2}.
\end{equation*}

The difficulty is when both $|m_3|$ and $|\rho m_3|$ are small compared to $H$. Then $|m_1|,|m_2| \sim H$ and by reflection in $n$ we can take $\rho \leq 0$. Using $|\Omega| \lesssim J_{\max}$ we get
\begin{equation*}
\Big|\Big(\frac{n_1}{m_1} - \sqrt{3}m_1\Big) - \Big(\frac{n_2}{m_2} + \sqrt{3}m_2\Big)\Big|
= |(\rho + \sqrt{3})m_3| \lesssim \frac{J_{\max}}{H^2}.
\end{equation*}
Thus when $a_1=n_1/m_1-\sqrt{3}m_1$ varies over an interval of length $J_{\max}/H^2$, the second slope varies over one of comparable length. Cover the first interval by $O(J_{\max}/H)$ intervals of length $H^{-1}$. On each, given $m_1$ we have $O(1)$ choices for $n_1$. Lemma~\ref{lem:lattice-count} gives $O(J_{\mathrm{med}}/H)$ choices for $m_1$, which proves the desired bound for $A$.

For the time localization it matters that the square sum over $k$ in \eqref{eq:intro-summations} comes before the supremum in $t_0$. Indeed, for a classical solution of zero $x$-mean we can bound this sum by conservation at $t_0$. With $I_{k,t_0}=\{t:|t-t_0|\leq 3\delta 2^{-k}\}$ we use (Section~\ref{sec:stability-spaces})
\begin{equation*}
\|u\|_{F^\sigma} = \sup_{t_0 \in \R}\Big(\sum_{k \geq 0} 2^{2\sigma k}\|P_k u\|_{F_k(I_{k,t_0})}^2\Big)^{\frac{1}{2}}.
\end{equation*}
In Duhamel's formula we sum the squares of the initial terms at this time. By \eqref{eq:energy-dyadic-equivalence},
\begin{equation*}
\sum_{k\geq 0}2^{2\sigma k}\|p(D)P_k u(t_0)\|_{L^2}^2\lesssim_\sigma\|u(t_0)\|_{\mathbf E^\sigma}^2.
\end{equation*}
This accounts for the ordinary energy supremum in Proposition~\ref{prop:stability-linear} in place of the frequency localized seminorm of \cite[Section 1]{IKT}. After conjugating by the free group, for the rescaled profile we take $s=1/2+1/16$, so the modulations are absolutely summable and the forcing in $H^{s-1}$ admits sharp time cutoffs.

Let $I=[t_1,t_2]$ have length $T>0$. For the free extension \eqref{eq:free-extension} of either solution $u$ we have $\sup_{t\in\R}\|u^I(t)\|_{\mathbf E^1}=\|u\|_{L^\infty(I;\mathbf E^1)}$ by unitarity. Taking $\phi=u(0)$ and $0<\delta\leq1$, we obtain
\begin{equation*}
\left\{\begin{aligned}
\|u^I\|_{F^1}
&\lesssim \|u\|_{L^\infty(I;\mathbf E^1)} + \Big\|\mathbf{1}_I\partial_x\Big(\frac{u^2}{2}\Big)\Big\|_{N^1},\\
\Big\|\mathbf{1}_I\partial_x\Big(\frac{u^2}{2}\Big)\Big\|_{N^1}
&\lesssim \delta^{\frac{1}{4}}\|u^I\|_{F^1}^2,\\
\|u\|_{L^\infty(I;\mathbf E^1)}
&\lesssim \big(1+\|\phi\|_{\mathbf E^1}^2\big)\|\phi\|_{\mathbf E^1}.
\end{aligned}\right.
\end{equation*}
The last bound follows from conservation (Lemma~\ref{lem:global-energy-bound}). For $w,z$ as in \eqref{eq:difference-equation} we have
\begin{equation*}
\left\{\begin{aligned}
\|w^I\|_{\overline{F}^0}
&\lesssim \|w\|_{L^\infty(I;L^2)} + \|\mathbf{1}_I\partial_x(zw)\|_{\overline{N}^0},\\
\|\mathbf{1}_I\partial_x(zw)\|_{\overline{N}^0}
&\lesssim \delta^{\frac{1}{4}}\|z^I\|_{F^1}\|w^I\|_{\overline{F}^0},\\
\|w\|_{L^\infty(I;L^2)}^2
&\leq \|w(t_1)\|_{L^2}^2 + C\Big(\frac{T}{\delta}+\sqrt{\delta}\Big)\|z^I\|_{F^1}\|w^I\|_{\overline{F}^0}^2.
\end{aligned}\right.
\end{equation*}
For the last inequality we integrate \eqref{eq:difference-equation} and use the count above (Proposition~\ref{prop:transport-energy}).

With $t_0$ independent of $k$, the third line of each system controls the energy term in the first. Here the $L^\infty(I;\mathbf E^1)$ and $L^\infty(I;L^2)$ norms replace the seminorms $\mathbf B^1(T)$ and $\overline{\mathbf B}^0(T)$ of Ionescu, Kenig and Tataru~\cite[(2.16), (2.17), Proposition~3.2]{IKT}, who take a separate time supremum for each $k\geq1$.

For products, both factors are restricted to time intervals of length comparable to $\delta/H$ in Section~\ref{sec:bilinear-estimates}. Thus $J_{\mathrm{med}}\geq H/\delta$, from which we gain $\delta^{1/4}$ on summing. To keep the center $t_0$ when $u_\ell=P_\ell u$, $\ell\leq k-4$, we write
\begin{equation*}
P_k(u_\ell v) = u_\ell P_k v + [P_k, u_\ell]v.
\end{equation*}
Thus $P_k v$ stays on $I_{k,t_0}$. The commutator gains $2^{\ell-k}$, so separate time suprema suffice. If $\sup_I\|u(t)\|_{\mathbf E^1}\le R$ for $u=u_1$ or $u_2$, the free extension \eqref{eq:free-extension} satisfies
\begin{equation*}
\|u^I\|_{F^1}\lesssim R+\delta^{\frac{1}{4}}\|u^I\|_{F^1}^2,
\end{equation*}
so $\|u^I\|_{F^1}\lesssim R$ by continuity in $|I|$ for small $\delta=\delta(R)$.

To integrate \eqref{eq:difference-equation} on $I=[t_1,t_2]$ we average cutoffs of width $Q^{-1}=\delta/H$ over $I$ and telescope at the endpoints. By \eqref{eq:all-modulation-trilinear} we gain
\begin{equation*}
\frac{|I|Q}{H}+\sum_{j\geq0}\Big(\frac{H}{2^jQ}\Big)^{\frac{1}{2}}\lesssim\sqrt{\delta},\qquad |I|\le\delta^{\frac{3}{2}}.
\end{equation*}
With $X=\|w^I\|_{\overline F^0}$, $Y=\sup_I\|w(t)\|_{L^2}$ we obtain
\begin{equation*}
\begin{split}
Y^2&\leq\| w(t_1) \|_{L^2}^2+\sup_{t\in I}\left|\int_{t_1}^t\int_{\T^2}w^2(r)\partial_x z(r)\,d\mu\,dr\right|\\
&\leq\| w(t_1) \|_{L^2}^2+C\sqrt{\delta}\| z^I \|_{F^1}\| w^I \|_{\overline F^0}^2,\\
X&\lesssim Y+\| \mathbf 1_I\partial_x(z^Iw^I) \|_{\overline N^0}\\
&\lesssim Y+\delta^{\frac{1}{4}}\| z^I \|_{F^1}\| w^I \|_{\overline F^0}.
\end{split}
\end{equation*}
Since $\| z^I \|_{F^1}\lesssim R$, we take $\delta=\delta(R)$ small enough that $X\lesssim Y$. Then $Y^2\leq\| w(t_1) \|_{L^2}^2+Y^2/2$.

For higher derivatives we use \eqref{eq:higher-energy-symbol-bound}. We iterate, using $|e^{-imct}-e^{-imdt}|\le |m|\,|t|\,|c-d|$ for different means $c,d$.

Let $\phi_L$ be the Fourier truncations of $\phi\in\mathbf E^1$. By \eqref{eq:target-lipschitz} for classical solutions and the uniform $\mathbf E^1$ bound at time $s$ we have in $L^2$, uniformly for bounded times,
\[
S(t)\phi=\lim_{L\to\infty} S(t)\phi_L,\qquad
S(t)S(s)\phi=\lim_{L\to\infty} S(t+s)\phi_L=S(t+s)\phi.
\] On bounded subsets of $\mathbf E^1$ the cubic integral is continuous for the $L^2$ metric. Lower semicontinuity of the quadratic part of the Hamiltonian then gives
\begin{equation*}
\widetilde{E}^1(S(t)\phi) \leq \widetilde{E}^1(\phi) = \widetilde{E}^1(S(-t)S(t)\phi) \leq \widetilde{E}^1(S(t)\phi).
\end{equation*}
Thus we have conservation of the Hamiltonian in \eqref{eq:target-conservation} before proving strong convergence in $\mathbf E^1$. The convergence of the quadratic parts now gives strong convergence by Lemma \ref{lem:energy-convergence}. Allowing the times to vary as well as the data gives continuity of the mapping \eqref{eq:target-flow}.

\section{Estimates for classical solutions}\label{sec:smooth-flow}

Suppose for the moment that $\widehat{\phi}(0,0) = 0$. We shall approximate $\phi$ in $\mathbf E^1$ by trigonometric polynomials, use an $L^2$ estimate for the difference of the corresponding solutions, and recover convergence in $\mathbf E^1$ from the conservation of the Hamiltonian. For nonzero mean one has to make a translation in $x$ depending on $\widehat{\phi}(0,0)$ before comparing the two solutions (see Section \ref{sec:extension}).

For $\mathbf{k} = (m,n) \in \Gamma$ let
\begin{equation}\label{eq:dispersion}
\omega(\mathbf{k}) = m^3 + \frac{n^2}{m}.
\end{equation}
We set $\omega(0,n) = 0$ for all $n \in \Z$. In general, if $r$ is a function on $\Gamma$, $r(D)$ denotes the Fourier multiplier with symbol $r$ on $\Gamma$ and zero for $m = 0$. We write $\widehat{u}(t,\mathbf{k})$ for the Fourier transform of $u(t)$ in $(x,y)$, and $\|f\|_2 = \|f\|_{\ell^2(\Gamma)L^2(\R)}$ for functions of $(\mathbf{k},\tau)$, with counting measure in $\mathbf{k}$ and Lebesgue measure in $\tau$.

If $u$ is a distributional solution on $I$, then $u^2 \in C(I;L^1)$ since $u \in C(I;L^2)$. Testing \eqref{eq:KP} against $\chi(t)e^{-i(mx+ny)}$, $\chi \in C^\infty_c(I^\circ)$, we get $\partial_t\widehat{u} = i\omega\widehat{u} - \frac{im}{2}\widehat{u^2}$ in $\mathcal{D}'(I^\circ)$ for each $(m,n) \in \Z^2$. Thus $\widehat{u}(\cdot,m,n) \in C^1(I)$, with one-sided derivatives at the endpoints, and $\widehat{u}(t,0,n)$ is constant. In particular for solutions of zero $x$-mean and $\mathbf{k} \in \Gamma$ we have
\begin{equation}\label{eq:FourierKP}
\partial_t\widehat{u}(t,\mathbf{k}) = i\omega(\mathbf{k})\widehat{u}(t,\mathbf{k}) - \frac{im}{2}\sum_{\substack{\mathbf{k}_1 + \mathbf{k}_2 = \mathbf{k} \\ \mathbf{k}_1,\mathbf{k}_2 \in \Gamma}} \widehat{u}(t,\mathbf{k}_1)\widehat{u}(t,\mathbf{k}_2),
\end{equation}
where the sum converges absolutely by the Cauchy--Schwarz inequality.

\subsection{The cubic term in the Hamiltonian}

For $(m,n) \in \Gamma$, $p(m,n)(1+|m|) = 1 + |m| + \frac{|n|}{|m|} \leq 2|m| + \frac{|n|}{|m|}$, so
\begin{equation}\label{eq:weight-comparison}
m^2 + \frac{n^2}{m^2} \leq \big(p(m,n)(1+|m|)\big)^2 \leq 5\Big(m^2 + \frac{n^2}{m^2}\Big).
\end{equation}
Hence by \eqref{eq:Enorm} and Plancherel's identity we have \eqref{eq:energy-norm-equivalence}, i.e., $\|\phi\|_{\mathbf E^1}^2 \sim |\widehat{\phi}(0,0)|^2 + K(\phi)$, where
\begin{equation}\label{eq:quadratic-energy}
K(\phi) = \sum_{(m,n) \in \Gamma} \Big(m^2 + \frac{n^2}{m^2}\Big)|\widehat{\phi}(m,n)|^2 = \|\partial_x\phi\|_{L^2}^2 + \|\partial_x^{-1}\partial_y\phi\|_{L^2}^2.
\end{equation}
For the cubic term in \eqref{eq:conserved-energies} we shall use the following inequality.

\begin{lemma}\label{lem:L4}
For $u \in \mathbf E^1$ of zero $x$-mean,
\begin{equation}\label{eq:L4}
\|u\|_{L^4(\T^2)} \lesssim \|u\|_{L^2}^{\frac{1}{4}}\big(\|\partial_x u\|_{L^2}^2 + \|\partial_x^{-1}\partial_y u\|_{L^2}^2\big)^{\frac{3}{8}}.
\end{equation}
\end{lemma}

\begin{proof}
It suffices to prove \eqref{eq:L4} for trigonometric polynomials, since the partial sums of the Fourier series of $u$ converge in $\mathbf E^1$ and by \eqref{eq:L4} would be Cauchy in $L^4$. For $f \in C^1(\T;\R)$ we have
\begin{equation}\label{eq:max-average-variation}
\max_{\T} f \leq \int_{\T} f\,d\mu + \pi \int_{\T} |f'|\,d\mu,
\end{equation}
with $d\mu = \frac{dx}{2\pi}$, since $\max f - \min f$ is bounded by the variation of $f$ on either of the two arcs joining a minimum to a maximum. Applying \eqref{eq:max-average-variation} in $x$ to $u^2$ and using $\|u\|_{L^2} \leq \|\partial_x u\|_{L^2}$, we get
\begin{equation*}
\int_{\T} \max_x |u(x,y)|^2\,d\mu_y \leq \|u\|_{L^2}^2 + 2\pi \int_{\T^2} |u\partial_x u|\,d\mu \lesssim \|u\|_{L^2}\|\partial_x u\|_{L^2}.
\end{equation*}
It remains to estimate $\|u\|_{L^\infty_y L^2_x}^2$. To this end notice that $\partial_x\partial_x^{-1}\partial_y u = \partial_y u$, since $\widehat{u}(0,n) = 0$. Integrating by parts in $x$ we have
\begin{equation*}
\frac{d}{dy}\int_{\T} u(x,y)^2\,d\mu_x = 2\int_{\T} u\partial_x(\partial_x^{-1}\partial_y u)\,d\mu_x
= -2\int_{\T} \partial_x u\,\partial_x^{-1}\partial_y u\,d\mu_x.
\end{equation*}
Hence by \eqref{eq:max-average-variation} applied to $y \mapsto \|u(\cdot,y)\|_{L^2_x}^2$ and by \eqref{eq:quadratic-energy},
\begin{equation*}
\begin{split}
\|u\|_{L^\infty_y L^2_x}^2 &\leq \|u\|_{L^2}^2 + 2\pi \int_{\T^2} |\partial_x u|\,|\partial_x^{-1}\partial_y u|\,d\mu
\lesssim K(u), \\
\|u\|_{L^4}^4 &\leq \|u\|_{L^2_y L^\infty_x}^2 \|u\|_{L^\infty_y L^2_x}^2
\lesssim \|u\|_{L^2}\|\partial_x u\|_{L^2} K(u) \leq \|u\|_{L^2} K(u)^{\frac{3}{2}}.
\end{split}
\end{equation*}
\end{proof}

It follows in particular that $\widetilde{E}^1$ is well defined on $\mathbf E^1$, since $v - \widehat{v}(0,0) \in L^4$ for all $v \in \mathbf E^1$. If $\widehat{v}(0,0) = 0$, by H\"older's inequality, \eqref{eq:L4} and Young's inequality with exponents $\frac{4}{3}$ and $4$,
\begin{equation}\label{eq:cubic-coercivity}
\frac{1}{3}\Big|\int_{\T^2} v^3\,d\mu\Big| \leq \frac{1}{3}\|v\|_{L^2}\|v\|_{L^4}^2 \leq C\|v\|_{L^2}^{\frac{3}{2}} K(v)^{\frac{3}{4}} \leq \frac{1}{2}K(v) + C\|v\|_{L^2}^6,
\end{equation}
so by \eqref{eq:conserved-energies} and \eqref{eq:cubic-coercivity},
\begin{equation}\label{eq:smooth-energy-bound}
\frac{1}{2}K(v) - C\|v\|_{L^2}^6 \leq \widetilde{E}^1(v) \leq \frac{3}{2}K(v) + C\|v\|_{L^2}^6.
\end{equation}

\subsection{The classical flow}

By a classical solution on $I$ we mean a real solution of the equation in \eqref{eq:KP} in $C^1(I;H^r(\T^2))$ for every $r \geq 0$, satisfying $\widehat{u}(t,0,n) = 0$ for $n \neq 0$. We start with data in
\begin{equation*}
\mathcal{D}_0 = \{\phi \in C^\infty(\T^2;\R) : \widehat{\phi}(0,n) = 0 \text{ for all } n \in \Z\}.
\end{equation*}
Here it is important to distinguish $\mathcal{D}_0$ from the zero $x$-mean subspace of $\mathbf E^\infty$. For instance, for $\phi(x,y) = \cos x\, h(y)$, $h$ real, the condition $\phi \in \mathbf E^\infty$ amounts to $h \in H^1(\T)$. On the other hand, truncation to $|m|,|n| \leq N$ gives approximations in $\mathcal{D}_0$ to any datum of zero $x$-mean in $\mathbf E^\sigma$, converging in the norm \eqref{eq:Enorm}.

By \cite[Theorem 9.1.1]{IKPeriodic}, for $\phi\in \mathcal{D}_0$ there is a unique global solution $u\in C(\R;Z^2_{(3)}) \cap C^1(\R;H^{-1})$ of \eqref{eq:KP}. Indeed, $\phi$ belongs to the second energy space $Z^2_{(3)}(\T^2)$ of Ionescu and Kenig since
\begin{equation*}
\Big\|\Big(1 + m^2 + \frac{n^2}{m^2}\Big)\widehat{\phi}\Big\|_{\ell^2(\Gamma)}\leq \|(1 + m^2 + n^2)\widehat{\phi}\|_{\ell^2(\Gamma)} < \infty.
\end{equation*}
Applying \cite[Theorem 9.5.1]{IKPeriodic} with $r > 7$ we get $u\in C(\R;H^r)$ for all such $r$. Since on $\Gamma$ we have
\begin{equation*}
|\omega(m,n)| \leq (1 + m^2 + n^2)^{\frac{3}{2}}, \qquad p(m,n)(1+|m|)^\sigma \lesssim_\sigma (1 + m^2 + n^2)^{\frac{\sigma+1}{2}},
\end{equation*}
it follows from \eqref{eq:KP} and the algebra property of $H^{r+3}$ that $u \in C^1(\R;H^r)$ for every $r \geq 0$, and from \eqref{eq:Enorm} that $u \in C(\R;\mathbf E^\sigma)$ for every integer $\sigma \geq 1$. Thus $u$ is a classical solution with $u(t) \in \mathcal{D}_0$ for all $t \in \R$. We denote this solution by $S_0^\infty(t)\phi$. For any $s \in \R$, $u(t+s)$ solves \eqref{eq:KP} with initial datum $u(s)$, so by uniqueness
\begin{equation*}
S_0^\infty(0)\phi = \phi, \qquad S_0^\infty(t+s)\phi = S_0^\infty(t)S_0^\infty(s)\phi, \quad \phi \in \mathcal{D}_0.
\end{equation*}
The same argument applied to $u(t,x-a,y-b)$ shows that $S_0^\infty(t)$ commutes with spatial translations.

For $s,t \in I$ and any classical solution on $I$, including those of nonzero mean, we claim that
\begin{equation}\label{eq:smooth-conservation}
\int_{\T^2} u(t)\,d\mu = \int_{\T^2} u(s)\,d\mu, \quad \widetilde{E}^0(u(t)) = \widetilde{E}^0(u(s)), \quad \widetilde{E}^1(u(t)) = \widetilde{E}^1(u(s)).
\end{equation}
In fact, $\partial_x^{-1}\partial_y$ is self-adjoint with symbol $n/m$ on $\Gamma$. Writing $A = \partial_x^{-1}\partial_y$, we have
\begin{equation*}
\partial_x A^2 u = \partial_x^{-1}\partial_y^2 u, \qquad
\partial_t u = \partial_x F, \qquad F = -\partial_x^2 u + A^2 u - \frac{u^2}{2}.
\end{equation*}
The first identity in \eqref{eq:smooth-conservation} follows by integration on $\T^2$. For the other two we use the skew-adjointness of $\partial_x(A^2 - \partial_x^2)$, whose symbol is $i\omega$, and integrate by parts to obtain
\begin{equation*}
\begin{split}
\frac{d}{dt}\widetilde{E}^0(u) &= 2\int_{\T^2} u\partial_x(A^2 - \partial_x^2)u\,d\mu - \frac{2}{3}\int_{\T^2} \partial_x(u^3)\,d\mu = 0, \\
\frac{d}{dt}\widetilde{E}^1(u) &= \int_{\T^2} \big(2\partial_x u\,\partial_x\partial_t u + 2Au\,A\partial_t u - u^2\partial_t u\big)\,d\mu \\
&= 2\int_{\T^2} F\,\partial_t u\,d\mu = \int_{\T^2} \partial_x(F^2)\,d\mu = 0.
\end{split}
\end{equation*}

\begin{lemma}\label{lem:global-energy-bound}
For every $\phi \in \mathcal{D}_0$,
\begin{equation}\label{eq:smooth-E1-bound}
\sup_{t \in \R}\|S_0^\infty(t)\phi\|_{\mathbf E^1} \lesssim \|\phi\|_{\mathbf E^1} + \|\phi\|_{\mathbf E^1}^3.
\end{equation}
\end{lemma}

\begin{proof}
Applying \eqref{eq:smooth-energy-bound} to $S_0^\infty(t)\phi$ and to $\phi$, we obtain by \eqref{eq:smooth-conservation}
\begin{equation*}
\frac{1}{2} K(S_0^\infty(t)\phi) \leq \widetilde{E}^1(\phi) + C\|\phi\|_{L^2}^6 \leq \frac{3}{2} K(\phi) + 2C\|\phi\|_{L^2}^6,
\end{equation*}
and \eqref{eq:smooth-E1-bound} follows since $\|\phi\|_{L^2}^2 \leq K(\phi) \sim \|\phi\|_{\mathbf E^1}^2$ by \eqref{eq:weight-comparison} and \eqref{eq:quadratic-energy}.
\end{proof}

\subsection{Stability and persistence of regularity}

For the approximation argument we need the following estimates with constants independent of the higher Sobolev norms of the data.

\begin{proposition}\label{prop:classical-bounds}
For every $R,T > 0$ there is a constant $C_{R,T}$ such that for all $\phi,\psi \in \mathcal{D}_0$ with $\|\phi\|_{\mathbf E^1} + \|\psi\|_{\mathbf E^1} \leq R$,
\begin{equation}\label{eq:classical-stability-target}
\sup_{|t| \leq T}\|S_0^\infty(t)\phi - S_0^\infty(t)\psi\|_{L^2} \leq C_{R,T}\|\phi - \psi\|_{L^2}.
\end{equation}
Moreover, for every integer $\sigma \geq 1$ there is a constant $C_{R,T,\sigma}$ such that for all $\phi \in \mathcal{D}_0$ with $\|\phi\|_{\mathbf E^1} \leq R$,
\begin{equation}\label{eq:classical-persistence-target}
\sup_{|t| \leq T}\|S_0^\infty(t)\phi\|_{\mathbf E^\sigma} \leq C_{R,T,\sigma}\|\phi\|_{\mathbf E^\sigma}.
\end{equation}
\end{proposition}

The proof of Proposition \ref{prop:classical-bounds} occupies Sections \ref{sec:low-frequency-sum}--\ref{sec:smooth-stability}. Assuming \eqref{eq:classical-stability-target}, the reader can go directly to Section \ref{sec:extension} for the construction of the flow on $\mathbf E^1$. To prove continuity in time in $\mathbf E^\sigma$, $\sigma \geq 2$, we shall also need \eqref{eq:derivative-increment} and the uniform estimates of Section \ref{sec:smooth-stability}. In \eqref{eq:classical-persistence-target} the constant $C_{R,T,\sigma}$ need not tend to one as $T$ tends to zero.

\section{Lattice points and trilinear estimates}\label{sec:low-frequency-sum}

We shall use two estimates for the convolution of functions supported near the surface $\tau = \omega(m,n)$. In the bilinear estimate of Section \ref{sec:bilinear-estimates} we can fix the dyadic sizes of all three longitudinal frequencies and make use of the weight $p$ on one factor. In the energy estimate of Section \ref{sec:transport-energy} we have to allow, for $|m_1|,|m_2| \sim H$, all values of $m_3 = -m_1-m_2$ with $1 \leq |m_3| \lesssim H$. Already for modulation widths equal to $H$ the best constant on each dyadic interval for $|m_3|$ is of the same order (see Remark \ref{rem:sharpness-H-inverse}). We prove the estimate for the whole sum in Lemma \ref{lem:low-frequency-trilinear}.

\subsection{The trilinear form and the resonance function}\label{sec:trilinear-form}

We extend functions on $\Gamma \times \R$ by zero to $\Z^2 \times \R$. For $\mathbf{k}_i = (m_i,n_i)$, let
\begin{equation*}
\Gamma^3_0 = \{(\mathbf{k}_1,\mathbf{k}_2,\mathbf{k}_3) \in \Gamma^3 : \mathbf{k}_1 + \mathbf{k}_2 + \mathbf{k}_3 = 0\}.
\end{equation*}
Given $\mathcal{T} \subset \Gamma^3_0$ and nonnegative measurable functions $f_1,f_2,f_3$ on $\Gamma \times \R$, set
\begin{equation*}
\Lambda_{\mathcal{T}}(f_1,f_2,f_3) = \sum_{(\mathbf{k}_1,\mathbf{k}_2,\mathbf{k}_3) \in \mathcal{T}} \int_{\R^2} f_1(\mathbf{k}_1,\tau_1) f_2(\mathbf{k}_2,\tau_2) f_3(\mathbf{k}_3,-\tau_1-\tau_2)\,d\tau_1 d\tau_2.
\end{equation*}
We write $\Lambda$ for $\Lambda_{\Gamma^3_0}$. Any two of the $\tau_i$ with $\tau_1 + \tau_2 + \tau_3 = 0$ can be used as variables of integration since the Jacobian has absolute value one. In particular we may permute the factors in $\Lambda$.

For comparison with the estimates of Zhang \cite{Zhang}, let
\begin{equation*}
(f_1 * f_2)(\mathbf{k},\tau) = \sum_{\mathbf{k}_1 \in \Z^2} \int_{\R} f_1(\mathbf{k}_1,\tau_1) f_2(\mathbf{k} - \mathbf{k}_1,\tau - \tau_1)\,d\tau_1.
\end{equation*}
Making the change of variables $(\mathbf{k},\tau) = (\mathbf{k}_1 + \mathbf{k}_2,\tau_1 + \tau_2) = (-\mathbf{k}_3,-\tau_3)$, we get by Tonelli's theorem
\begin{equation}\label{eq:convolution-reflection}
\Lambda(f_1,f_2,f_3) = \sum_{\mathbf{k} \in \Z^2} \int_{\R} (f_1 * f_2)(\mathbf{k},\tau) f_3(-\mathbf{k},-\tau)\,d\tau.
\end{equation}
Since $\omega(-\mathbf{k}) = -\omega(\mathbf{k})$ and $p(-\mathbf{k}) = p(\mathbf{k})$, reflection in $(\mathbf{k},\tau)$ preserves $|m|$, $|\tau - \omega(\mathbf{k})|$ and $p(\mathbf{k})$. Thus by \eqref{eq:convolution-reflection} we can use the estimates for $\Lambda$ below also for the pairing of $f_1 * f_2$ with $f_3$.

We shall also use the reflection $\mathsf{R}(m,n) = (m,-n)$ in the second variable alone. This leaves $\omega$ and $p$ unchanged, and with $\mathsf{R}$ acting on each $\mathbf{k}_i$ and leaving $\tau_i$ fixed,
\begin{equation}\label{eq:transverse-reflection}
\Lambda_{\mathcal{T}}(f_1,f_2,f_3) = \Lambda_{\mathsf{R}\mathcal{T}}(f_1 \circ \mathsf{R}, f_2 \circ \mathsf{R}, f_3 \circ \mathsf{R}).
\end{equation}

For triples in $\Gamma^3_0$ denote by $\Omega$ the resonance function $\sum_{i=1}^3 \omega(\mathbf{k}_i)$. If $f_i$ is supported in $|\tau - \omega(\mathbf{k})| \leq 2J_i$, $i = 1,2,3$, we have on the support of the integrand in $\Lambda$
\begin{equation}\label{eq:Omega-size}
|\Omega| = \Big|\sum_{i=1}^3 \big(\tau_i - \omega(\mathbf{k}_i)\big)\Big| \leq 2(J_1 + J_2 + J_3).
\end{equation}
Following Ionescu, Kenig and Tataru \cite[Lemma 5.1, (5.12)]{IKT}, let
\begin{equation*}
a(m,n) = \frac{n}{m} - \sqrt{3}m, \qquad b(m,n) = \frac{n}{m} + \sqrt{3}m.
\end{equation*}
For a discretization of these coordinates on $\T^2$ see Zhang \cite[(3.8)]{Zhang}. The numbers $a,b$ are the parameters of the endpoints of a chord of the cubic moment curve. Indeed,
\begin{equation*}
b - a = 2\sqrt{3}m, \qquad b^2 - a^2 = 4\sqrt{3}n, \qquad b^3 - a^3 = 6\sqrt{3}\omega(m,n),
\end{equation*}
so for $\gamma(\xi) = (\xi/(2\sqrt{3}),\xi^2/(4\sqrt{3}),\xi^3/(6\sqrt{3}))$ we have $\gamma(b) - \gamma(a) = (m,n,\omega(m,n))$. The sum of the three chords is $(0,0,\Omega)$. We will need to know how close two endpoints of different chords are when $|\Omega|$ is small. Write $a_i = a(\mathbf{k}_i)$, $b_i = b(\mathbf{k}_i)$ and take the indices modulo $3$. Notice that $a(\mathsf{R}\mathbf{k}) = -b(\mathbf{k})$ and $b(\mathsf{R}\mathbf{k}) = -a(\mathbf{k})$.

\begin{lemma}\label{lem:resonance-geometry}
For $(\mathbf{k}_1,\mathbf{k}_2,\mathbf{k}_3) \in \Gamma^3_0$ let
\begin{equation*}
\rho = \frac{n_1m_2 - n_2m_1}{m_1m_2m_3}, \qquad \theta = \rho + \sqrt{3}, \qquad \theta' = \rho - \sqrt{3}.
\end{equation*}
\begin{enumerate}[label=(\roman*),leftmargin=*]
\item $\rho$ is invariant under cyclic permutations, changes sign under $\mathsf{R}$ and satisfies $\rho m_3 = n_1/m_1 - n_2/m_2$.
\item We have
\begin{equation}\label{eq:phase-d}
\Omega = m_1m_2m_3(3 - \rho^2) = -m_1m_2m_3\theta\theta'
\end{equation}
and for $i = 1,2,3$,
\begin{equation}\label{eq:slope-identities}
a_i - b_{i+1} = \theta m_{i+2}, \qquad b_i - a_{i+1} = \theta' m_{i+2}.
\end{equation}
\item Fix $\mathbf{k}_3$ and $m_1$, so $m_2 = -m_1-m_3$ is fixed. For two choices $n_1,n_1'$ of the first transverse frequency, with corresponding values $\rho,\rho'$ and $\Omega,\Omega'$,
\begin{equation}\label{eq:transverse-difference}
\rho - \rho' = -\frac{n_1 - n_1'}{m_1m_2}, \qquad \Omega - \Omega' = m_3(n_1 - n_1')(\rho + \rho').
\end{equation}
For every $z \in \R$ and $K > 0$,
\begin{equation}\label{eq:quadratic-count}
\#\{n_1 \in \Z : |\Omega - z| \leq K\} \leq 2 + 2\Big(\frac{2K|m_1m_2|}{|m_3|}\Big)^{\frac{1}{2}}.
\end{equation}
\end{enumerate}
\end{lemma}

\begin{proof}
Since $\mathbf{k}_1 + \mathbf{k}_2 + \mathbf{k}_3 = 0$,
\begin{equation*}
D = n_1m_2 - n_2m_1 = n_2m_3 - n_3m_2 = n_3m_1 - n_1m_3.
\end{equation*}
This proves (i) upon division by $m_1m_2m_3$. The resonance identity \eqref{eq:phase-d} (see also \cite[(3.5)]{Zhang}) follows from
\begin{equation*}
\begin{split}
m_1^3 + m_2^3 - (m_1+m_2)^3 &= 3m_1m_2m_3, \\
\frac{n_1^2}{m_1} + \frac{n_2^2}{m_2} - \frac{(n_1+n_2)^2}{m_1+m_2}
&= \frac{(n_1m_2-n_2m_1)^2}{m_1m_2(m_1+m_2)} = -\frac{D^2}{m_1m_2m_3}.
\end{split}
\end{equation*}
By (i) we have $a_1 - b_2 = \rho m_3 - \sqrt{3}(m_1+m_2) = \theta m_3$ and $b_1 - a_2 = \rho m_3 + \sqrt{3}(m_1+m_2) = \theta' m_3$. Cyclic permutation gives \eqref{eq:slope-identities}.

To prove (iii), put $n_0 = m_1n_3/m_3$. Using $D = -m_3(n_1-n_0)$ we get
\begin{equation*}
\rho = -\frac{n_1-n_0}{m_1m_2}, \qquad \Omega = 3m_1m_2m_3 - \frac{m_3}{m_1m_2}(n_1-n_0)^2.
\end{equation*}
Subtracting gives $\rho - \rho' = -(n_1-n_1')/(m_1m_2)$ and $\Omega - \Omega' = -m_1m_2m_3(\rho - \rho')(\rho + \rho')$, proving \eqref{eq:transverse-difference}. For \eqref{eq:quadratic-count}, $(n_1-n_0)^2$ is restricted to an interval of length $2K|m_1m_2|/|m_3|$. On either side of $n_0$ the interval for $n_1$ has length at most the square root of this number, by $\sqrt{b} - \sqrt{a} \leq \sqrt{b-a}$ for $0 \leq a \leq b$. Counting integers in the two intervals gives the estimate.
\end{proof}

\subsection{Reduction to counting}

Suppose that we fix $(\mathbf{k}_3,\tau_3)$ in the integral defining $\Lambda$. Then $\tau_2 = -\tau_1-\tau_3$ and the restrictions on $\tau_1$ and $\tau_2$ put $\Omega$ in an interval centered at $\omega(\mathbf{k}_3) - \tau_3$. We use the Cauchy--Schwarz estimate of \cite[Lemma 3.9]{Tao} in the following form. In part (b), when $a_1$ and $b_2$ are close, it suffices to count on one interval for $a_1$, irrespective of the number of such intervals.

\begin{lemma}\label{lem:cell-cauchy-schwarz}
Let $\mathcal{T} \subset \Gamma^3_0$, $J_1,J_2,A > 0$ and let $f_1,f_2,f_3 \in \ell^2_{m,n}L^2_\tau$ be nonnegative, with $f_i$ supported in $|\tau - \omega(\mathbf{k})| \leq 2J_i$ for $i = 1,2$.
\begin{enumerate}[label=(\alph*),leftmargin=*]
\item Suppose that for all $\mathbf{k}_3 \in \Gamma$ and $z \in \R$,
\begin{equation*}
\#\{ \mathbf{k}_1 : (\mathbf{k}_1,-\mathbf{k}_1-\mathbf{k}_3,\mathbf{k}_3) \in \mathcal{T},\ |\Omega - z| \leq 2(J_1 + J_2)\} \leq A.
\end{equation*}
Then
\begin{equation}\label{eq:fixed-third-CS}
\Lambda_{\mathcal{T}}(f_1,f_2,f_3) \leq 2\big(\min(J_1,J_2)A\big)^{\frac{1}{2}} \prod_{i=1}^3 \|f_i\|_2.
\end{equation}
\item Let $W > 0$ and assume that $|a_1 - b_2| \leq W$ on $\mathcal{T}$. If the count in (a) is bounded by $A$ upon imposing the additional restriction $a_1 \in \mathcal{I}$, uniformly in intervals $\mathcal{I}$ of length $W$, then \eqref{eq:fixed-third-CS} holds with $2$ replaced by $2\sqrt{3}$.
\end{enumerate}
\end{lemma}

\begin{proof}
For part (a), let
\begin{equation*}
G(\mathbf{k}_3,\tau_3) = \sum_{\mathbf{k}_1}\int_{\R} f_1(\mathbf{k}_1,\tau_1) f_2(-\mathbf{k}_1-\mathbf{k}_3,-\tau_1-\tau_3)\,d\tau_1,
\end{equation*}
where the sum is over $\mathbf{k}_1$ with $(\mathbf{k}_1,-\mathbf{k}_1-\mathbf{k}_3,\mathbf{k}_3) \in \mathcal{T}$. For fixed $(\mathbf{k}_3,\tau_3)$ we have
\begin{equation*}
|\tau_1 - \omega(\mathbf{k}_1)| \leq 2J_1, \qquad |\tau_1 + \tau_3 + \omega(\mathbf{k}_2)| \leq 2J_2
\end{equation*}
on the support of the integrand. Thus for $z = \omega(\mathbf{k}_3) - \tau_3$ we get
\begin{equation*}
|\Omega - z| = |\omega(\mathbf{k}_1) + \omega(\mathbf{k}_2) + \tau_3| \leq 2(J_1 + J_2),
\end{equation*}
so at most $A$ values of $\mathbf{k}_1$ occur and for each of these the interval for $\tau_1$ has length at most $4\min(J_1,J_2)$. By Cauchy--Schwarz in $(\mathbf{k}_1,\tau_1)$,
\begin{equation*}
G(\mathbf{k}_3,\tau_3)^2 \leq 4\min(J_1,J_2)A\sum_{\mathbf{k}_1 \in \Gamma} \int_{\R} f_1(\mathbf{k}_1,\tau_1)^2 f_2(-\mathbf{k}_1-\mathbf{k}_3,-\tau_1-\tau_3)^2\,d\tau_1.
\end{equation*}
For each $(\mathbf{k}_1,\tau_1)$, extending the sum in $\mathbf{k}_3$ to $\Z^2$ gives
\begin{equation*}
\sum_{\mathbf{k}_3 \in \Z^2} \int_{\R} f_2(-\mathbf{k}_1-\mathbf{k}_3,-\tau_1-\tau_3)^2\,d\tau_3 = \|f_2\|_2^2.
\end{equation*}
It follows by Tonelli's theorem that $\|G\|_2^2 \leq 4\min(J_1,J_2)A\|f_1\|_2^2\|f_2\|_2^2$, which proves \eqref{eq:fixed-third-CS} since $\Lambda_{\mathcal{T}}(f_1,f_2,f_3) \leq \|G\|_2\|f_3\|_2$.

For part (b), if $a_1 \in \mathcal{I}_\nu = [\nu W,(\nu+1)W)$, $\nu \in \Z$, then $b_2 \in \mathcal{I}_\nu^* = [(\nu-1)W,(\nu+2)W)$. Applying part (a) to the triples in $\mathcal{T}$ with $a_1 \in \mathcal{I}_\nu$, we obtain
\begin{equation*}
\begin{split}
\Lambda_{\mathcal{T}}(f_1,f_2,f_3)
&\leq 2\big(\min(J_1,J_2)A\big)^{\frac{1}{2}}\|f_3\|_2 \sum_{\nu \in \Z} \|f_1\mathbf{1}_{a \in \mathcal{I}_\nu}\|_2 \|f_2\mathbf{1}_{b \in \mathcal{I}_\nu^*}\|_2 \\
&\leq 2\big(3\min(J_1,J_2)A\big)^{\frac{1}{2}} \prod_{i=1}^3 \|f_i\|_2,
\end{split}
\end{equation*}
by Cauchy--Schwarz in $\nu$, since $\sum_\nu \mathbf{1}_{\mathcal{I}_\nu} = 1$ and $\sum_\nu \mathbf{1}_{\mathcal{I}_\nu^*} = 3$.
\end{proof}

\subsection{Estimates on dyadic annuli}

Here we fix $m_1,m_2,m_3$ and sum first in the transverse frequencies. One can either count the possible values of $n_1$ using \eqref{eq:quadratic-count}, or sum absolutely in one of the $n_i$ using $p(m_i,n_i)$. We shall need both estimates in Section \ref{sec:bilinear-estimates}.

\begin{lemma}\label{lem:dyadic-trilinear}
Let $k_1,k_2,k_3 \geq 0$ be integers, $H = 2^{\max_i k_i}$, $M = 2^{\min_i k_i}$ and let $J_{\min} \leq J_{\mathrm{med}} \leq J_{\max}$ be the increasing rearrangement of $J_1,J_2,J_3 \geq 1$, with $J_{\mathrm{med}} \geq H$. Assume that $f_i \in \ell^2_{m,n}L^2_\tau$ are nonnegative and supported in
\begin{equation*}
2^{k_i-2} \leq |m| \leq 2^{k_i+2}, \qquad |\tau - \omega(m,n)| \leq 2J_i, \qquad i = 1,2,3.
\end{equation*}
Then
\begin{equation}\label{eq:quadratic-trilinear-coefficient}
\Lambda(f_1,f_2,f_3) \lesssim (J_1J_2J_3)^{\frac{1}{2}} \frac{(HM)^{\frac{1}{4}}}{J_{\max}^{\frac{1}{2}}} \prod_{i=1}^3 \|f_i\|_2.
\end{equation}
Moreover, for any $i$ such that $pf_i \in \ell^2_{m,n}L^2_\tau$ we have
\begin{equation}\label{eq:stability-Zhang-34iii}
\Lambda(f_1,f_2,f_3) \lesssim 2^{k_i}(MJ_{\min})^{\frac{1}{2}}\|pf_i\|_2 \prod_{j \neq i}\|f_j\|_2.
\end{equation}
The implied constants are absolute.
\end{lemma}

\begin{proof}
We first prove \eqref{eq:quadratic-trilinear-coefficient}. By symmetry we can take $J_3 = J_{\max}$. For $m_1 + m_2 + m_3 = 0$, $m_1m_2m_3 \neq 0$, let $\mathbf{m} = (m_1,m_2,m_3)$ and put
\begin{equation*}
\begin{split}
&\Gamma^3_0(\mathbf{m}) = \{((m_1,n_1),(m_2,n_2),(m_3,n_3)) : n_i \in \Z,\ n_1 + n_2 + n_3 = 0\}, \\
&c_i(m) = \Big(\sum_{n \in \Z}\int_\R f_i((m,n),\tau)^2\,d\tau\Big)^{\frac{1}{2}}, \qquad \|c_i\|_{\ell^2_m} = \|f_i\|_2.
\end{split}
\end{equation*}
For $\mathbf{k}_3 = (m_3,n_3)$ fixed we have $n_2 = -n_1-n_3$ and $2(J_1 + J_2) \leq 4J_{\mathrm{med}}$. By \eqref{eq:quadratic-count} the number of choices in Lemma \ref{lem:cell-cauchy-schwarz}(a) is at most
\begin{equation*}
A = 2 + 2\Big(\frac{8J_{\mathrm{med}}|m_1m_2|}{|m_3|}\Big)^{\frac{1}{2}} \lesssim \Big(\frac{\kappa J_{\mathrm{med}}|m_1m_2|}{|m_3|}\Big)^{\frac{1}{2}}
\end{equation*}
whenever $|m_3| \leq \kappa J_{\mathrm{med}}$, $\kappa \geq 1$, since $|m_1m_2| \geq 1$. Applying \eqref{eq:fixed-third-CS} to $f_i$ restricted to $m = m_i$, we get
\begin{equation}\label{eq:fixed-m-quadratic}
\Lambda_{\Gamma^3_0(\mathbf{m})}(f_1,f_2,f_3) \leq 2(J_{\min}A)^{\frac{1}{2}} \prod_i c_i(m_i) \lesssim \kappa^{\frac{1}{4}} J_{\min}^{\frac{1}{2}} \Big(\frac{J_{\mathrm{med}}|m_1m_2|}{|m_3|}\Big)^{\frac{1}{4}} \prod_i c_i(m_i).
\end{equation}
Notice that so far we have used only the modulation restrictions, $J_3 = J_{\max}$ and $|m_3| \leq \kappa J_{\mathrm{med}}$.

To sum in $\mathbf{m}$ let $2^{k_r} = M$ and denote the other indices by $j,\ell$. Since $c_r$ is supported on at most $2(4M+1) \leq 10M$ integers,
\begin{equation}\label{eq:longitudinal-sum}
\begin{split}
\sum_{m_1+m_2+m_3=0} \prod_i c_i(m_i)
&= \sum_{m_r} c_r(m_r)\sum_{m_j} c_j(m_j)c_\ell(-m_r-m_j) \\
&\leq \|c_r\|_{\ell^1}\|c_j\|_{\ell^2}\|c_\ell\|_{\ell^2} \leq (10M)^{\frac{1}{2}} \prod_i \|f_i\|_2.
\end{split}
\end{equation}
On the three annuli we have
\begin{equation*}
|m_3| \leq 4H \leq 4J_{\mathrm{med}}, \qquad \frac{|m_1m_2|}{|m_3|} \leq \frac{2^{k_1+2}2^{k_2+2}}{2^{k_3-2}} \leq 64\frac{H^2}{M}.
\end{equation*}
Thus by \eqref{eq:fixed-m-quadratic} with $\kappa = 4$ and \eqref{eq:longitudinal-sum},
\begin{equation*}
\begin{split}
\Lambda(f_1,f_2,f_3)
&\lesssim J_{\min}^{\frac{1}{2}}J_{\mathrm{med}}^{\frac{1}{4}} \Big(\frac{H^2}{M}\Big)^{\frac{1}{4}} M^{\frac{1}{2}} \prod_i \|f_i\|_2 \\
&= (J_{\min}J_{\mathrm{med}})^{\frac{1}{2}}(HM)^{\frac{1}{4}} \Big(\frac{H}{J_{\mathrm{med}}}\Big)^{\frac{1}{4}} \prod_i \|f_i\|_2,
\end{split}
\end{equation*}
which proves \eqref{eq:quadratic-trilinear-coefficient} since $H \leq J_{\mathrm{med}}$.

In \eqref{eq:stability-Zhang-34iii} the locations of the modulation intervals play no role. For $q=1,2,3$ set
\begin{equation*}
g_q(m,n) = \| f_q((m,n),\cdot) \|_{L^2_\tau}, \qquad c_q(m) = \| g_q(m,\cdot) \|_{\ell^2_n}.
\end{equation*}
Take $\{h,j,\ell\}=\{1,2,3\}$ with $J_h=J_{\min}$. We estimate $f_h$ in $L^1_\tau$, independently of the position of $p$ in \eqref{eq:stability-Zhang-34iii}. For fixed $\mathbf{k}_1,\mathbf{k}_2,\mathbf{k}_3$ the $\tau_h$ interval has length at most $4J_{\min}$, so by Cauchy--Schwarz first in $\tau_j$ and then in $\tau_h$ we get
\begin{equation*}
\begin{split}
&\int_{\R} f_h(\mathbf{k}_h,\tau_h) \int_{\R} f_j(\mathbf{k}_j,\tau_j)f_\ell(\mathbf{k}_\ell,-\tau_h-\tau_j)\,d\tau_j d\tau_h \\
&\qquad \leq \|f_h(\mathbf{k}_h,\cdot)\|_{L^1_\tau} g_j(\mathbf{k}_j) g_\ell(\mathbf{k}_\ell)
\leq 2J_{\min}^{\frac{1}{2}} \prod_q g_q(\mathbf{k}_q).
\end{split}
\end{equation*}
For $m \neq 0$,
\begin{equation}\label{eq:reciprocal-weight-sum}
\sum_{n \in \Z} p(m,n)^{-2} \leq 1 + 2\int_0^\infty \Big(1 + \frac{r}{|m|(1+|m|)}\Big)^{-2}\,dr = 1 + 2|m|(1+|m|) \lesssim |m|^2.
\end{equation}
Writing $c_i^p(m) = \|(pg_i)(m,\cdot)\|_{\ell^2_n}$, we obtain from \eqref{eq:reciprocal-weight-sum} and $|m_i| \leq 2^{k_i+2}$ that
\begin{equation*}
\|g_i(m_i,\cdot)\|_{\ell^1_n} \leq \Big(\sum_n p(m_i,n)^{-2}\Big)^{\frac{1}{2}} c_i^p(m_i) \lesssim 2^{k_i} c_i^p(m_i).
\end{equation*}
Now sum in the $n_q$ with $n_1+n_2+n_3 = 0$, taking the $\ell^1_n$ norm on $g_i$. If $\{i,r,s\} = \{1,2,3\}$, by Cauchy--Schwarz,
\begin{equation*}
\begin{split}
\sum_{n_1+n_2+n_3=0}\prod_q g_q(m_q,n_q)
&= \sum_{n_i} g_i(m_i,n_i)\sum_{n_r} g_r(m_r,n_r)g_s(m_s,-n_i-n_r) \\
&\leq \|g_i(m_i,\cdot)\|_{\ell^1_n} c_r(m_r)c_s(m_s)
\lesssim 2^{k_i} c_i^p(m_i)c_r(m_r)c_s(m_s).
\end{split}
\end{equation*}
Using \eqref{eq:longitudinal-sum} with $c_i^p$ in place of $c_i$ we conclude that
\begin{equation*}
\begin{split}
\Lambda(f_1,f_2,f_3) &\lesssim 2^{k_i} J_{\min}^{\frac{1}{2}} \sum_{m_1+m_2+m_3=0} c_i^p(m_i)c_r(m_r)c_s(m_s) \\
&\lesssim 2^{k_i}(MJ_{\min})^{\frac{1}{2}}\|pf_i\|_2\|f_r\|_2\|f_s\|_2,
\end{split}
\end{equation*}
since $\|c_i^p\|_{\ell^2_m} = \|pf_i\|_2$.
\end{proof}

\subsection{The estimate over the full range of low frequencies}

When $|m_3|$ and $|\rho m_3|$ are both small compared with $H$, two consecutive values of $n_1$ may give very close values of $\Omega$ in \eqref{eq:transverse-difference}. We count in the opposite order. For fixed $m_1$, consecutive values of $a_1$ are $1/|m_1|$ apart, so a restriction of $a_1$ to an interval of length $H^{-1}$ leaves only $O_\kappa(1)$ choices for $n_1$ if $|m_1| \leq \kappa H$. To count the possible $m_1$ we compare the values of $\Omega$ at fixed $a_1$.

\begin{lemma}\label{lem:lattice-count}
Let $\kappa,H \geq 1$, $H_0 = H/(4\kappa)$, $J > 0$ and fix $\mathbf{k}_3 \in \Gamma$. For every $z \in \R$ and every interval $\mathcal{I}$ of length $H^{-1}$ there are at most
\begin{equation}\label{eq:global-count}
C_\kappa\Big(1 + \frac{J}{H|m_3|}\Big)
\end{equation}
triples $(\mathbf{k}_1,\mathbf{k}_2,\mathbf{k}_3) \in \Gamma^3_0$ with the given $\mathbf{k}_3$, $a_1 \in \mathcal{I}$, $|\Omega - z| \leq J$ and
\begin{equation}\label{eq:convex-strip-restrictions}
|m_1| \leq \kappa H, \qquad |m_2| \geq 3H_0, \qquad \rho \leq 0, \qquad |\rho m_3| \leq H_0, \qquad |m_3| \leq H_0.
\end{equation}
\end{lemma}

\begin{proof}
Put $l = m_3$, $x = m_1$, $\alpha = a_1 - b_3$. By \eqref{eq:slope-identities}, $\alpha = -\theta' m_2 = \theta'(x+l)$. Since $\theta = 2\sqrt{3} + \theta'$, we can write \eqref{eq:phase-d} in the form
\begin{equation}\label{eq:slope-phase}
\begin{split}
\Omega &= lx(x+l)\Big(2\sqrt{3} + \frac{\alpha}{x+l}\Big)\frac{\alpha}{x+l} = 2\sqrt{3}lx\alpha + \frac{lx\alpha^2}{x+l} \\
&= l\alpha(2\sqrt{3}x + \alpha) - \frac{l^2\alpha^2}{x+l} = F(x,\alpha).
\end{split}
\end{equation}
Consider two such triples, with parameters $(x,\alpha)$ and $(y,\beta)$. We have $|\alpha - \beta| \leq H^{-1}$ since $b_3$ is fixed, and $|F(x,\alpha) - F(y,\beta)| \leq 2J$. The advantage of the last expression in \eqref{eq:slope-phase} is that the difference in $x$ factors as
\begin{equation}\label{eq:slope-phase-difference}
F(x,\alpha) - F(y,\alpha) = l\alpha(x-y)\Big(2\sqrt{3} + \frac{l\alpha}{(x+l)(y+l)}\Big).
\end{equation}
Here $F(y,\alpha)$ is defined by \eqref{eq:slope-phase} for any real $\alpha$, whether or not $y(\alpha + b_3 + \sqrt{3}y)$ is an integer. By \eqref{eq:convex-strip-restrictions},
\begin{equation*}
|\alpha| = (\sqrt{3} - \rho)|x+l| \geq 3\sqrt{3}H_0, \qquad
\Big|\frac{l\alpha}{(x+l)(y+l)}\Big| \leq \frac{|\rho l| + \sqrt{3}|l|}{3H_0} \leq \frac{1+\sqrt{3}}{3}.
\end{equation*}
Consequently \eqref{eq:slope-phase-difference} gives $|F(x,\alpha) - F(y,\alpha)| \geq 2|l\alpha||x-y|$, for either sign of $l$ and without any assumption on the relative signs of $x$ and $y$.

On the other hand, using the first line of \eqref{eq:slope-phase} we have
\begin{equation}\label{eq:slope-phase-difference-A}
F(y,\alpha) - F(y,\beta) = ly(\alpha - \beta)\Big(2\sqrt{3} + \frac{\alpha + \beta}{y+l}\Big).
\end{equation}
Since $|y| \leq \kappa H$, $|y+l| \geq 3H_0$ and $|\alpha| \geq 3\sqrt{3}H_0$, it follows from \eqref{eq:slope-phase-difference-A} that
\begin{equation*}
|F(y,\alpha) - F(y,\beta)| \leq \kappa |l|\Big(2\sqrt{3} + \frac{2|\alpha| + H^{-1}}{3H_0}\Big) \lesssim_\kappa \frac{|l\alpha|}{H}.
\end{equation*}
Combining the two differences,
\begin{equation*}
2|l\alpha||x-y| \leq |F(x,\alpha) - F(y,\beta)| + |F(y,\beta) - F(y,\alpha)| \leq 2J + C_\kappa\frac{|l\alpha|}{H},
\end{equation*}
and hence $|x-y| \lesssim_\kappa J/(H|l|) + H^{-1}$. This gives at most $C_\kappa(1+J/(H|l|))$ integers $x$. For each of them $n_1 \in x\mathcal{I} + \sqrt{3}x^2$, an interval of length $|x|/H \leq \kappa$, and $\mathbf{k}_2 = -\mathbf{k}_1-\mathbf{k}_3$ is then determined. This proves \eqref{eq:global-count}.
\end{proof}

We now prove the trilinear estimate needed in Section \ref{sec:transport-energy}. The two bounds in \eqref{eq:all-modulation-trilinear} coincide for $J_{\max} = H^3$. For large $J_{\max}$ we can sum the estimate \eqref{eq:fixed-m-quadratic} directly. It is for the bound by $H^{-1}$ that we shall use Lemma \ref{lem:lattice-count}.

\begin{lemma}\label{lem:low-frequency-trilinear}
Let $\kappa,H \geq 1$ and let $J_{\min} \leq J_{\mathrm{med}} \leq J_{\max}$ be the increasing rearrangement of $J_1,J_2,J_3 \geq 1$. Assume that $J_{\mathrm{med}} \geq H$ and $f_i \in \ell^2_{m,n}L^2_\tau$ are nonnegative, supported in $|\tau - \omega(m,n)| \leq 2J_i$ for $i = 1,2,3$ and in
\begin{equation*}
\frac{H}{\kappa} \leq |m| \leq \kappa H \quad \text{for } f_1,f_2, \qquad
1 \leq |m| \leq \kappa H \quad \text{for } f_3.
\end{equation*}
Then
\begin{equation}\label{eq:all-modulation-trilinear}
\Lambda(f_1,f_2,f_3) \lesssim_\kappa (J_1J_2J_3)^{\frac{1}{2}} \min\Big\{\frac{1}{H},\frac{H^{\frac{1}{2}}}{J_{\max}^{\frac{1}{2}}}\Big\} \prod_{i=1}^3 \|f_i\|_2.
\end{equation}
\end{lemma}

\begin{proof}
We will fix the frequency of a factor with the largest modulation width. By symmetry we may call this factor $f_3$, and we can still choose $f_1$ to be one of the two factors with $|m| \geq H/\kappa$. Thus after relabeling we have
\begin{equation}\label{eq:renamed-hypotheses}
J_3 = J_{\max}, \qquad \max(J_1,J_2) = J_{\mathrm{med}} \geq H, \qquad \min(J_1,J_2) = J_{\min},
\end{equation}
and the only restrictions on the longitudinal frequencies that we use are
\begin{equation*}
\frac{H}{\kappa} \leq |m_1| \leq \kappa H, \qquad 1 \leq |m_2|,|m_3| \leq \kappa H.
\end{equation*}

For the second bound in \eqref{eq:all-modulation-trilinear}, since $|m_3| \leq \kappa J_{\mathrm{med}}$ and $|m_1m_2| \leq \kappa^2 H^2$, \eqref{eq:fixed-m-quadratic} gives
\begin{equation*}
\begin{split}
\Lambda(f_1,f_2,f_3) &= \sum_{\mathbf{m}} \Lambda_{\Gamma^3_0(\mathbf{m})}(f_1,f_2,f_3) \\
&\lesssim_\kappa J_{\min}^{\frac{1}{2}}J_{\mathrm{med}}^{\frac{1}{4}}H^{\frac{1}{2}} \sum_{1 \leq |m_3| \leq \kappa H}\frac{c_3(m_3)}{|m_3|^{\frac{1}{4}}} \sum_{m_1} c_1(m_1)c_2(-m_1-m_3).
\end{split}
\end{equation*}
By Cauchy--Schwarz in $m_1$ the inner sum is bounded by $\|f_1\|_2\|f_2\|_2$, and
\begin{equation*}
\sum_{1 \leq |m_3| \leq \kappa H} \frac{c_3(m_3)}{|m_3|^{\frac{1}{4}}} \leq \Big(\sum_{1 \leq |m_3| \leq \kappa H} |m_3|^{-\frac{1}{2}}\Big)^{\frac{1}{2}} \|c_3\|_{\ell^2} \lesssim_\kappa H^{\frac{1}{4}}\|f_3\|_2.
\end{equation*}
It follows that
\begin{equation*}
\Lambda(f_1,f_2,f_3) \lesssim_\kappa (J_{\min}J_{\mathrm{med}}H)^{\frac{1}{2}}\Big(\frac{H}{J_{\mathrm{med}}}\Big)^{\frac{1}{4}} \prod_i \|f_i\|_2 \leq (J_1J_2J_3)^{\frac{1}{2}}\frac{H^{\frac{1}{2}}}{J_{\max}^{\frac{1}{2}}} \prod_i \|f_i\|_2.
\end{equation*}

For the first bound, let $H_0 = H/(4\kappa)$ and denote by $\mathcal{T}$ the set of triples in $\Gamma^3_0$ satisfying
\begin{equation}\label{eq:main-triples}
|m_1| \geq 4H_0, \qquad |m_i| \leq \kappa H\ (i = 1,2,3), \qquad |\Omega| \leq 6J_{\max}, \qquad \rho \leq 0.
\end{equation}
By \eqref{eq:Omega-size} all the conditions in \eqref{eq:main-triples} except possibly the last hold on the support of the integrand. Since $\mathsf{R}$ changes the sign of $\rho$ and preserves the other three conditions, by \eqref{eq:transverse-reflection},
\begin{equation*}
\Lambda(f_1,f_2,f_3) \leq \Lambda_{\mathcal{T}}(f_1,f_2,f_3) + \Lambda_{\mathcal{T}}(f_1 \circ \mathsf{R}, f_2 \circ \mathsf{R}, f_3 \circ \mathsf{R}).
\end{equation*}
The reflected functions satisfy the same hypotheses and have the same norms, so it remains to show that
\begin{equation}\label{eq:first-term-target}
\Lambda_{\mathcal{T}}(f_1,f_2,f_3) \lesssim_\kappa \frac{(J_1J_2J_3)^{\frac{1}{2}}}{H} \prod_i \|f_i\|_2.
\end{equation}

Fix $\mathbf{k}_3 \in \Gamma$ and $z \in \R$. In view of \eqref{eq:renamed-hypotheses}, $2(J_1+J_2) \leq 4J_{\mathrm{med}}$ and the coefficient in Lemma \ref{lem:cell-cauchy-schwarz} is $O((J_{\min}A)^{1/2})$. Thus to prove \eqref{eq:first-term-target} it suffices to bound the number of triples with $|\Omega - z| \leq 4J_{\mathrm{med}}$ in part (a) or (b) of that lemma by
\begin{equation}\label{eq:count-target}
A = C_\kappa \frac{J_{\max}J_{\mathrm{med}}}{H^2}.
\end{equation}
We distinguish three cases according to the sizes of $|\rho m_3| = |n_1/m_1 - n_2/m_2|$ and $|m_3|$. Throughout $\mathcal{T}$ we have $\theta' = \rho - \sqrt{3} \leq -\sqrt{3}$, so by \eqref{eq:phase-d},
\begin{equation}\label{eq:theta-small}
|\theta| = \frac{|\Omega|}{|\theta'||m_1m_2m_3|} \leq \frac{2\sqrt{3}J_{\max}}{|m_1m_2m_3|}.
\end{equation}

\emph{Case 1. $|\rho m_3| \geq H_0$.}
Here \eqref{eq:transverse-difference} separates the possible $n_1$ for each $m_1$. To restrict $m_1$ we use \eqref{eq:slope-identities} twice. Since $|m_1| \geq H/\kappa$ and $|m_2|,|m_3| \geq 1$, it follows from \eqref{eq:theta-small} that
\begin{equation*}
\begin{split}
&|a_1 - b_2| = |\theta m_3| \leq \frac{2\sqrt{3}J_{\max}}{|m_1m_2|} \leq \frac{2\sqrt{3}\kappa J_{\max}}{H} = W, \\
&|b_1 - a_3| = |\theta m_2| \leq \frac{2\sqrt{3}J_{\max}}{|m_1m_3|} \leq W.
\end{split}
\end{equation*}
For the first inequality we pair $a_1$ with $b_2$ as in Lemma \ref{lem:cell-cauchy-schwarz}(b). The second puts $b_1$ in a fixed interval since $a_3 = a(\mathbf{k}_3)$ is given. Thus for $a_1 \in \mathcal{I}$, $|\mathcal{I}| = W$,
\begin{equation*}
m_1 = \frac{b_1-a_1}{2\sqrt{3}} \in \frac{1}{2\sqrt{3}}(a_3 + [-W,W] - \mathcal{I}),
\end{equation*}
which leaves at most $1 + 3W/(2\sqrt{3}) \leq 2W$ integers $m_1$ since $W \geq 1$.

For two choices $n_1,n_1'$ with the same $m_1$, using $\rho,\rho' \leq 0$ in \eqref{eq:transverse-difference} gives
\begin{equation*}
8J_{\mathrm{med}} \geq |\Omega - \Omega'| = |n_1-n_1'|\big(|\rho m_3|+|\rho' m_3|\big) \geq 2H_0|n_1-n_1'|.
\end{equation*}
Consequently the number of pairs $(m_1,n_1)$ is at most
\begin{equation*}
2W\Big(1 + \frac{4J_{\mathrm{med}}}{H_0}\Big) \lesssim_\kappa \frac{J_{\max}}{H}\frac{J_{\mathrm{med}}}{H},
\end{equation*}
as in \eqref{eq:count-target}.

\emph{Case 2. $|\rho m_3| < H_0 \leq |m_3|$.}
In this case $|\rho| < 1$. In particular the two terms in $3-\rho^2$ cannot cancel and by \eqref{eq:phase-d},
\begin{equation*}
6J_{\max} \geq |\Omega| \geq 2|m_1m_2m_3| \geq 8H_0^2 |m_2|.
\end{equation*}
Since $m_2$ is a nonzero integer we have at most $C_\kappa J_{\max}/H^2$ choices for $m_2$, and each fixes $m_1 = -m_2-m_3$. For fixed $m_1,m_2$ we have $|m_1m_2|/|m_3| \leq \kappa^2 H^2/H_0$, so by \eqref{eq:quadratic-count}
\begin{equation*}
\#\{n_1 \in \Z : |\Omega - z| \leq 4J_{\mathrm{med}}\} \lesssim_\kappa 1 + (HJ_{\mathrm{med}})^{\frac{1}{2}} \lesssim J_{\mathrm{med}}.
\end{equation*}
Multiplication gives \eqref{eq:count-target} for Lemma \ref{lem:cell-cauchy-schwarz}(a).

\emph{Case 3. $|\rho m_3| < H_0$, $|m_3| < H_0$.}
We now have $|m_2| \geq |m_1| - |m_3| \geq 3H_0$. Hence by \eqref{eq:slope-identities} and \eqref{eq:theta-small} the endpoints $a_1,b_2$ of the first two chords in Section \ref{sec:trilinear-form} satisfy
\begin{equation*}
|a_1 - b_2| = |\theta m_3| \leq \frac{2\sqrt{3}J_{\max}}{|m_1m_2|} \leq \frac{2\sqrt{3}J_{\max}}{12H_0^2} = W.
\end{equation*}
To apply Lemma \ref{lem:cell-cauchy-schwarz}(b), fix $\mathcal{I}$ of length $W$. We can cover $\mathcal{I}$ by $\lceil WH\rceil$ intervals of length $H^{-1}$ and on each of them we have the bound \eqref{eq:global-count} for $J = 4J_{\mathrm{med}}$, since $|m_2| \geq 3H_0$ and all the other conditions in \eqref{eq:convex-strip-restrictions} hold. Therefore the number of triples with $a_1 \in \mathcal{I}$ and $|\Omega - z| \leq 4J_{\mathrm{med}}$ is at most
\begin{equation*}
\begin{split}
C_\kappa\lceil WH\rceil \Big(1 + \frac{4J_{\mathrm{med}}}{H|m_3|}\Big)
&\lesssim_\kappa \Big(1 + \frac{J_{\max}}{H}\Big)\Big(1 + \frac{J_{\mathrm{med}}}{H}\Big)
\lesssim \frac{J_{\max}J_{\mathrm{med}}}{H^2},
\end{split}
\end{equation*}
using $|m_3| \geq 1$ and $J_{\max} \geq J_{\mathrm{med}} \geq H$. The partition in Lemma \ref{lem:cell-cauchy-schwarz}(b) is at scale $W$, while the finer subdivision enters only in this count.

Adding the estimates from the three cases, we obtain
\begin{equation*}
\Lambda_{\mathcal{T}}(f_1,f_2,f_3) \lesssim_\kappa \Big(J_{\min}\frac{J_{\max}J_{\mathrm{med}}}{H^2}\Big)^{\frac{1}{2}} \prod_i \|f_i\|_2 = \frac{(J_1J_2J_3)^{\frac{1}{2}}}{H} \prod_i \|f_i\|_2.
\end{equation*}
This proves \eqref{eq:first-term-target}. We have made no dyadic subdivision in either $m_2$ or $m_3$. Thus, undoing the permutation in \eqref{eq:renamed-hypotheses}, we have a single $\ell^2_{m,n}L^2_\tau$ norm of the original third factor in \eqref{eq:all-modulation-trilinear}.
\end{proof}

\begin{remark}[Sharpness of \eqref{eq:all-modulation-trilinear} at $J_i = H$]\label{rem:sharpness-H-inverse}
Even if we prescribe the value of $m_3$, the factor $H^{-1}$ in \eqref{eq:all-modulation-trilinear} cannot in general be improved. Let $\kappa = 2$, let $H \geq 2$, $1 \leq M \leq H/2$ be integers and take
\begin{equation*}
\mathbf{k}_1 = (H,n_1), \qquad \mathbf{k}_2 = (-H-M,-n_1), \qquad \mathbf{k}_3 = (M,0).
\end{equation*}
Choose $n_1$ to be a nearest integer to $-\sqrt{3}H(H+M)$. Then
\begin{equation*}
n_1 = -\sqrt{3}H(H+M) + e, \qquad |e| \leq \frac{1}{2}, \qquad \rho = \frac{n_1}{H(H+M)} = -\sqrt{3} + \frac{e}{H(H+M)},
\end{equation*}
so the error in the resonance function is at most of order $M$. More precisely, by \eqref{eq:phase-d},
\begin{equation*}
|\Omega| = M\Big|-2\sqrt{3}e + \frac{e^2}{H(H+M)}\Big| \leq M\Big(\sqrt{3} + \frac{1}{4H(H+M)}\Big) \leq 2M \leq H.
\end{equation*}
Set $J_1 = J_2 = J_3 = H$ and $f_i(\mathbf{k},\tau) = \mathbf{1}_{\mathbf{k} = \mathbf{k}_i}\mathbf{1}_{|\tau-\omega(\mathbf{k}_i)| \leq H}$. Writing $\lambda_i = \tau_i - \omega(\mathbf{k}_i)$ we have $\lambda_3 = -\lambda_1-\lambda_2-\Omega$. Thus $\Lambda(f_1,f_2,f_3)$ equals the area of
\begin{equation*}
\{(\lambda_1,\lambda_2) \in \R^2 : |\lambda_1|,|\lambda_2|,|\lambda_1+\lambda_2+\Omega| \leq H\}.
\end{equation*}
This set contains the square $|\lambda_i + \Omega/2| \leq H/4$, $i = 1,2$, since on the square $|\lambda_i| \leq 3H/4$ and $|\lambda_1+\lambda_2+\Omega| \leq H/2$. Consequently, using $\|f_i\|_2 = (2H)^{1/2}$, we get
\begin{equation*}
\frac{\Lambda(f_1,f_2,f_3)}{(J_1J_2J_3)^{\frac{1}{2}} \prod_i \|f_i\|_2} \geq \frac{H^2}{4H^{\frac{3}{2}}(2H)^{\frac{3}{2}}} = \frac{1}{8\sqrt{2}H}.
\end{equation*}
In particular the additional gain $M^{-1/2}$ in the estimate on $\R^2$ of Ionescu, Kenig and Tataru \cite[Lemma 5.1(a)]{IKT}, with dyadic scales $H,H,M$ and $J_{\max} = H \leq 2^{-20}H^2M$, fails on $\T^2$. Indeed, take $H = 2^k$, $M = 2^{k-1}$ and let $k \geq 11$ tend to infinity. Notice also that $p(M,0) = 1$.

For $H = 2^k$, let $B_{k,\ell}/H$ be the best upper bound for the quotient above under the hypotheses of Lemma \ref{lem:low-frequency-trilinear} with $\kappa = 2$, $J_i = H$ and the additional restriction $2^\ell \leq |m_3| < 2^{\ell+1}$. Taking $M = 2^\ell$ gives
\begin{equation*}
B_{k,\ell} \geq \frac{1}{8\sqrt{2}}, \qquad 0 \leq \ell < k, \qquad
\Big(\sum_{\ell=0}^{k-1} B_{k,\ell}^2\Big)^{\frac{1}{2}} \geq \frac{\sqrt{k}}{8\sqrt{2}}.
\end{equation*}
This explains the loss if one sums the separate estimates by Cauchy--Schwarz in $\ell$. The high frequencies in the example depend on $M$, so the example does not give a single pair $f_1,f_2$ attaining these bounds for all $\ell$.
\end{remark}

\begin{corollary}\label{cor:fixed-annulus-all-modulations}
Under the hypotheses of Lemma \ref{lem:dyadic-trilinear},
\begin{equation}\label{eq:stability-Zhang-34i}
\Lambda(f_1,f_2,f_3) \lesssim (J_1J_2J_3)^{\frac{1}{2}} \min\Big\{\frac{1}{H},\frac{(HM)^{\frac{1}{4}}}{J_{\max}^{\frac{1}{2}}}\Big\} \prod_i \|f_i\|_2.
\end{equation}
\end{corollary}

\begin{proof}
In view of \eqref{eq:quadratic-trilinear-coefficient} it suffices to prove the first bound. Suppose $k_1 \geq k_2 \geq k_3$ after permuting the factors. If the three annuli admit a triple in $\Gamma^3_0$, then
\begin{equation*}
\frac{H}{4} = 2^{k_1-2} \leq |m_1| \leq |m_2| + |m_3| \leq 2^{k_2+2} + 2^{k_3+2} \leq 8 \cdot 2^{k_2}.
\end{equation*}
Hence $2^{k_2} \geq H/32$, so both $f_1$ and $f_2$ are supported in $H/128 \leq |m| \leq 4H$. Since $1 \leq |m| \leq 4H$ on the support of $f_3$, we can apply \eqref{eq:all-modulation-trilinear} with $\kappa = 128$. If there is no such triple then $\Lambda(f_1,f_2,f_3) = 0$.
\end{proof}

On sharp dyadic annuli, Zhang \cite[Proposition 3.4(i)--(iii), (3.27)--(3.29)]{Zhang} gives the weighted bound \eqref{eq:stability-Zhang-34iii} and the bound with coefficient $H^{-1}$ in \eqref{eq:stability-Zhang-34i} when the largest modulation occurs above the lowest frequency scale or $M \gtrsim H$. We have stated Lemma \ref{lem:dyadic-trilinear} and Corollary \ref{cor:fixed-annulus-all-modulations} for $2^{k-2} \leq |m| \leq 2^{k+2}$ to allow for the smooth projections in Section \ref{sec:bilinear-estimates}.

\section{Short-time norms and the linear estimate}\label{sec:stability-spaces}

The conservation laws give \eqref{eq:smooth-E1-bound}, a bound on the $\mathbf E^1$ norm of the solution at any one time. To use this bound in the proof of Proposition \ref{prop:classical-bounds} we modify the short-time norms of Ionescu, Kenig and Tataru \cite[Section 2]{IKT} and Zhang \cite[Section 2]{Zhang}. In both papers one takes a supremum over time centers separately at each frequency scale. Here we use intervals of length $6\delta 2^{-k}$ at frequency $2^k$, $\delta \in (0,1]$, with the same center $t_0$ for all $k$. We can then sum the squares of the initial terms in Duhamel's formula at $t_0$ before taking the supremum.

\subsection{The equation and products in Fourier variables}\label{sec:fourier-products}

In Sections \ref{sec:stability-spaces}--\ref{sec:smooth-stability} a \emph{trajectory} is a function $u \in C(\R;L^2(\T^2))$ of zero $x$-mean. A \emph{forcing term} $f$ is given by its spatial Fourier coefficients $\widehat{f}(t,\mathbf{k})$, measurable and locally bounded in $t$ for each $\mathbf{k} = (m,n) \in \Gamma$. For instance, if $u,v$ are trajectories and $I'$ is any interval, then $uv \in C(\R;L^1(\T^2))$ and $f = \mathbf{1}_{I'}\partial_x(uv)$ is a forcing term since
\begin{equation*}
|\widehat{f}(t,\mathbf{k})| \leq |m|\|u(t)\|_{L^2}\|v(t)\|_{L^2}.
\end{equation*}

Recall that $\mathcal{L} = \partial_x^3 - \partial_x^{-1}\partial_y^2$ has symbol $-i\omega$ on $\Gamma$, where $\omega = \omega(\mathbf{k})$ is given by \eqref{eq:dispersion}. By $(\partial_t + \mathcal{L})u = f$ we mean that for all $\mathbf{k} \in \Gamma$ and $t,t' \in \R$,
\begin{equation}\label{eq:mode-duhamel}
e^{-it\omega}\widehat{u}(t,\mathbf{k}) - e^{-it'\omega}\widehat{u}(t',\mathbf{k}) = \int_{t'}^t e^{-i\varsigma\omega}\widehat{f}(\varsigma,\mathbf{k})\,d\varsigma.
\end{equation}
Equivalently, for each $\mathbf{k}$ the function $e^{-it\omega}\widehat{u}(t, \mathbf{k})$ is locally absolutely continuous with derivative $e^{-it\omega}\widehat{f}(t, \mathbf{k})$ almost everywhere.

Suppose that $h \in C(I;L^2(\T^2))$ has zero $x$-mean, where $I=[t_1, t_2]$. We extend $h$ by the free evolution from each endpoint, i.e., $h^I=h$ on $I$ and
\begin{equation}\label{eq:free-extension}
h^I(t)=e^{i(t-t_1)\omega(D)}h(t_1) \quad (t < t_1), \qquad h^I(t)=e^{i(t-t_2)\omega(D)}h(t_2) \quad (t > t_2).
\end{equation}
By strong continuity $h^I$ is a trajectory. Extension commutes coefficientwise with spatial multipliers. If \eqref{eq:mode-duhamel} holds on $I$, then
\begin{equation*}
\partial_t\big(e^{-it\omega}\widehat{u^I}\big)=\mathbf 1_I e^{-it\omega}\widehat f
\end{equation*}
since the profile is continuous and constant on either side of $I$. Thus by \eqref{eq:FourierKP} a classical solution of zero $x$-mean satisfies
\begin{equation*}
(\partial_t+\mathcal{L})u^I=-\frac{1}{2}\mathbf{1}_I\partial_x\big((u^I)^2\big) \quad\text{on }\R\times\T^2.
\end{equation*}

We take Fourier transforms in $t$ with the normalization
\begin{align*}
\widehat{g}(\tau)&=\int_\R e^{-it\tau}g(t)\,dt,\\
\mathcal{F}u(\mathbf k,\tau)&=\int_\R e^{-it\tau} \widehat{u}(t,\mathbf k)\,dt,
\end{align*}
in the usual $L^2$ sense. For $g, h\in L^2(\R)$ we have $gh\in L^1(\R)$. At every $\tau\in\R$ Parseval applied to $g$ and $t\mapsto e^{it\tau}\overline{h(t)}$ gives
\begin{equation*}
\widehat{gh}(\tau)=\frac{1}{2\pi}(\widehat g*\widehat h)(\tau)=\frac{1}{2\pi}\int_\R \widehat g(\tau-\lambda)\widehat h(\lambda)\,d\lambda.
\end{equation*}
For $u, v\in L^2(\R\times\T^2)$, $a\in\ell^\infty(\Gamma\times\Gamma)$ and $\mathbf k\in\Z^2$ set
\begin{equation*}
\widehat w(t,\mathbf{k})=\sum_{\mathbf{k}_1 + \mathbf{k}_2=\mathbf{k}} a(\mathbf{k}_1,\mathbf{k}_2)\widehat u(t,\mathbf{k}_1)\widehat v(t,\mathbf{k}_2),
\end{equation*}
where the sum is over $\mathbf{k}_1, \mathbf{k}_2\in \Gamma$. By Cauchy--Schwarz in $(\mathbf{k}_1, t)$,
\begin{equation*}
\sum_{\mathbf{k}_1 + \mathbf{k}_2=\mathbf{k}} \int_\R |\widehat u(t,\mathbf{k}_1)\widehat v(t,\mathbf{k}_2)|\,dt \leq \|u\|_{L^2}\|v\|_{L^2}.
\end{equation*}
We may therefore take the Fourier transform of this absolutely convergent series in $L^1_t$ term by term. By Fubini's theorem and the scalar product formula,
\begin{equation*}
\mathcal{F}w(\mathbf{k},\tau) = \frac{1}{2\pi}\sum_{\mathbf{k}_1 + \mathbf{k}_2 = \mathbf{k}} a(\mathbf{k}_1,\mathbf{k}_2) \int_\R \mathcal{F}u(\mathbf{k}_1,\tau_1)\mathcal{F}v(\mathbf{k}_2,\tau-\tau_1)\,d\tau_1.
\end{equation*}
As in Section \ref{sec:low-frequency-sum}, we restrict $\mathcal{F}u,\mathcal{F}v$ to $\Gamma \times \R$ and extend by zero at $m = 0$. Thus
\begin{equation}\label{eq:localized-Fourier-integrability}
|\mathcal{F}w(\mathbf{k},\tau)| \leq \frac{1}{2\pi}\|a\|_\infty \big(|\mathcal{F}u| * |\mathcal{F}v|\big)(\mathbf{k},\tau) \qquad \text{for all } (\mathbf{k},\tau) \in \Z^2 \times \R.
\end{equation}
By Cauchy--Schwarz and Plancherel the convolution is bounded by $\|\mathcal{F}u\|_2\|\mathcal{F}v\|_2 \leq 2\pi\|u\|_{L^2}\|v\|_{L^2}$.

\subsection{Short-time solution and forcing norms}

We fix $\varepsilon = \frac{1}{16}$, $s = \frac{1}{2} + \varepsilon$ and suppress the dependence of the norms on $\delta$. Constants may depend on $\varepsilon$ and are independent of $\delta$.

Choose an even nonnegative smooth partition of unity $\{\chi_k\}_{k \geq 0}$ on $\R \setminus \{0\}$ such that
\begin{equation*}
\begin{split}
&\sum_{k \geq 0} \chi_k(\xi) = 1 \quad (\xi \neq 0), \qquad |\partial_\xi^r \chi_k(\xi)| \leq C_r 2^{-kr}, \\
&\supp \chi_0 \subset \{|\xi| \leq 2\}, \qquad \supp \chi_k \subset \{2^{k-1} \leq |\xi| \leq 2^{k+1}\} \quad (k \geq 1).
\end{split}
\end{equation*}
For $(m,n) \in \Gamma$ let
\begin{equation*}
\widehat{P_k f}(m,n) = \chi_k(m)\widehat{f}(m,n), \qquad Q_k = \frac{2^k}{\delta}, \qquad Q_k^{-1} = \delta 2^{-k}.
\end{equation*}
We set $\widehat{P_k f}(0,n) = 0$. At the time scale $Q_k^{-1}$ we group together the modulations $|\tau - \omega| \leq Q_k$. Since we shall also localize $P_k u$ on shorter intervals, we define for any $Q > 0$
\begin{equation}\label{eq:stability-X}
\|f\|_{X(Q)} = Q^{\frac{1}{2}}\Big\|\Big\langle \frac{\tau - \omega}{Q}\Big\rangle^s f\Big\|_2, \qquad \|f\|_{X_k} = \|f\|_{X(Q_k)}.
\end{equation}
Here $f$ is a function on $\Gamma \times \R$, $\|f\|_2 = \|f\|_{\ell^2(\Gamma)L^2(\R)}$ and $\langle\lambda\rangle = (1+\lambda^2)^{1/2}$.

Let $\{\rho_j\}_{j \geq 0}$ be an even nonnegative smooth partition of unity on $\R$ with the same support and derivative bounds as $\{\chi_k\}_{k \geq 0}$. For $\lambda = (\tau - \omega)/Q$ put
\begin{equation*}
J = 2^j Q, \qquad \Delta_J^{(Q)}f(m,n,\tau) = \rho_j(\lambda) f(m,n,\tau), \qquad j \geq 0.
\end{equation*}
Sums over $J \geq Q$ run over these values of $J$. By finite overlap $\sum_j |\rho_j(\lambda)|^2 \sim 1$, and on $\supp \rho_j$ we have $\langle\lambda\rangle \sim J/Q$. Since $Q(J/Q)^{2s} = J(J/Q)^{2\varepsilon}$, it follows that
\begin{equation}\label{eq:X-dyadic}
\|f\|_{X(Q)} \sim \Big(\sum_{J \geq Q} \Big(\frac{J}{Q}\Big)^{2\varepsilon} J\|\Delta_J^{(Q)} f\|_2^2\Big)^{\frac{1}{2}}.
\end{equation}
In the trilinear estimates of Section \ref{sec:low-frequency-sum} each modulation width $J$ contributes a factor $\sqrt{J}$. The extra weight $(J/Q)^\varepsilon$ in \eqref{eq:X-dyadic} allows us to sum these contributions absolutely, as in the $\ell^1$ modulation norms of Ionescu, Kenig and Tataru and of Zhang. In fact, by Cauchy--Schwarz,
\begin{equation}\label{eq:modulation-summation}
\sum_{J\geq Q}J^{\frac{1}{2}}\|\Delta_J^{(Q)}f\|_2 \lesssim \Big(\sum_{j=0}^\infty 2^{-2\varepsilon j}\Big)^{\frac{1}{2}}\|f\|_{X(Q)}\lesssim \|f\|_{X(Q)}.
\end{equation}

To write \eqref{eq:stability-X} as a Sobolev norm in the time variable we remove the free evolution. Let $r\in\R$, $R>0$ and write
\begin{equation*}
\theta=R(t-r), \qquad V_{R,r}h(\theta)=e^{-i(r+\frac{\theta}{R})\omega(D)} h\Big(r+\frac{\theta}{R}\Big).
\end{equation*}
If $\widehat{g}(\cdot,\mathbf{k}) \in L^2(\R)$ for each $\mathbf{k} \in \Gamma$, we write, for $a \in \R$,
\begin{equation*}
\|g\|_{H^a} = \big\|\langle\lambda\rangle^a \mathcal{F}_\theta\widehat{g}(\mathbf{k},\lambda)\big\|_{\ell^2(\Gamma)L^2_\lambda}, \qquad \mathcal{F}_\theta\widehat{g}(\mathbf{k},\lambda) = \int_\R e^{-i\theta\lambda}\widehat{g}(\theta,\mathbf{k})\,d\theta.
\end{equation*}
At each spatial frequency, the substitution $t = r + \theta/R$ gives, first for integrable coefficients and then by density in $L^2(\R)$,
\begin{equation*}
\mathcal{F}_\theta\widehat{V_{R,r}h}(\mathbf{k},\lambda) = R e^{irR\lambda} \mathcal{F}h(\mathbf{k},\omega + R\lambda).
\end{equation*}
Taking $R = Q$ and substituting $\tau = \omega + Q\lambda$ gives, for any weight $W \geq 0$ on $\Gamma$,
\begin{equation*}
\|W(D)V_{Q,r}h\|_{H^a}^2 = Q\sum_{\mathbf{k} \in \Gamma} W(\mathbf{k})^2 \int_\R \Big\langle \frac{\tau - \omega}{Q}\Big\rangle^{2a} |\mathcal{F}h(\mathbf{k},\tau)|^2\,d\tau.
\end{equation*}
In particular, since $|\tau - \omega + iQ| = Q\langle\lambda\rangle$,
\begin{equation}\label{eq:rescaled-norms}
\|W\mathcal{F}h\|_{X(Q)} = \|W(D)V_{Q,r}h\|_{H^s}, \qquad \Big\|\frac{W\mathcal{F}h}{\tau - \omega + iQ}\Big\|_{X(Q)} = Q^{-1}\|W(D)V_{Q,r}h\|_{H^{s-1}}.
\end{equation}
Both norms are independent of $r$. For a time cutoff $\psi$ we shall use the identities
\begin{equation}\label{eq:time-rescaling-modulation}
V_{R,r}\big[\psi(R(\cdot-r))h\big](\theta) = \psi(\theta)V_{R,r}h(\theta), \qquad V_{R,r}h(\theta) = (V_{Q,r}h)\Big(\frac{Q}{R}\theta\Big).
\end{equation}

For $k \geq 0$ and $t_0 \in \R$ let
\begin{equation*}
c_0 = 3, \qquad I = I_{k,t_0} = \Big[t_0 - \frac{c_0}{Q_k}, t_0 + \frac{c_0}{Q_k}\Big], \qquad \theta = Q_k(t-t_0).
\end{equation*}
Choose an even $\eta_0 \in C_c^\infty(\R)$ equal to one on $[-c_0,c_0]$ and supported in $[-2c_0,2c_0] = [-6,6]$. The interval $I$ corresponds to $|\theta| \leq c_0$. If \eqref{eq:mode-duhamel} holds on $I$, the free extension $u^I$ in \eqref{eq:free-extension} has forcing term $\mathbf{1}_I f$. We multiply $u^I$ by $\eta_0(\theta)$ to get square integrable time coefficients without introducing jumps at the endpoints of $I$. Thus for a trajectory $u$ and a forcing term $f$ we define, using \eqref{eq:rescaled-norms},
\begin{equation}\label{eq:stability-restriction}
\begin{split}
\|u\|_{F_k(I)} &= \|p\,\mathcal{F}[\eta_0(Q_k(t-t_0))u^I]\|_{X_k} = \|\eta_0\,p(D)V_{Q_k,t_0}u^I\|_{H^s}, \\
\|f\|_{N_k(I)} &= \|p(\tau - \omega + iQ_k)^{-1}\mathcal{F}[\mathbf{1}_I f]\|_{X_k} = Q_k^{-1}\|p(D)V_{Q_k,t_0}(\mathbf{1}_I f)\|_{H^{s-1}}.
\end{split}
\end{equation}
We define $\overline{F}_k(I)$ and $\overline{N}_k(I)$ by replacing $p$ by $1$ in \eqref{eq:stability-restriction}. Only the values of $u$ and $f$ on $I$ enter these definitions. For the forcing norms it suffices to assume that $\widehat{f}(\cdot,\mathbf{k})$ is locally square integrable for each $\mathbf{k} \in \Gamma$.

For example, if $\phi \in \mathbf E^1$ has zero $x$-mean and $u(t) = e^{i(t-t_0)\omega(D)}\phi$, then $u^I = u$ and $V_{Q_k,t_0}u^I(\theta) = e^{-it_0\omega(D)}\phi$. The normalization $Q_k^{1/2}$ in \eqref{eq:stability-X} cancels the dependence on the length of $I$, giving
\begin{equation*}
\|P_k u\|_{F_k(I_{k,t_0})} = \|\eta_0\|_{H^s(\R)}\|p(D)P_k\phi\|_{L^2}, \qquad \|P_k u\|_{\overline{F}_k(I_{k,t_0})} = \|\eta_0\|_{H^s(\R)}\|P_k\phi\|_{L^2}.
\end{equation*}

For a general trajectory $u$ we have, for every $k \geq 0$,
\begin{equation*}
\big[V_{Q_k,t_0}(P_k u)^{I_{k,t_0}}\big](0) = e^{-it_0\omega(D)}P_k u(t_0).
\end{equation*}
To sum the initial terms at this same $t_0$ we define, for integers $\sigma \geq 1$,
\begin{equation}\label{eq:stability-FN}
\|u\|_{F^\sigma} = \sup_{t_0 \in \R}\Big(\sum_{k \geq 0} 2^{2\sigma k}\|P_k u\|_{F_k(I_{k,t_0})}^2\Big)^{\frac{1}{2}}, \qquad
\|f\|_{N^\sigma} = \sup_{t_0 \in \R}\Big(\sum_{k \geq 0} 2^{2\sigma k}\|P_k f\|_{N_k(I_{k,t_0})}^2\Big)^{\frac{1}{2}}.
\end{equation}
For the difference of two solutions we use
\begin{equation}\label{eq:stability-barFN}
\|w\|_{\overline{F}^0} = \sup_{t_0 \in \R}\Big(\sum_{k \geq 0} \|P_k w\|_{\overline{F}_k(I_{k,t_0})}^2\Big)^{\frac{1}{2}}, \qquad
\|g\|_{\overline{N}^0} = \sup_{t_0 \in \R}\Big(\sum_{k \geq 0} \|P_k g\|_{\overline{N}_k(I_{k,t_0})}^2\Big)^{\frac{1}{2}}.
\end{equation}

For $m \neq 0$ we have $2^k \sim 1+|m|$ on $\supp \chi_k$, so by finite overlap $\sum_k 2^{2\sigma k}|\chi_k(m)|^2 \sim_\sigma (1+|m|)^{2\sigma}$. Thus for $u$ of zero $x$-mean, by \eqref{eq:Enorm},
\begin{equation}\label{eq:energy-dyadic-equivalence}
\Big(\sum_{k \geq 0} 2^{2\sigma k}\|p\,\widehat{P_k u}(t)\|_{\ell^2(\Gamma)}^2\Big)^{\frac{1}{2}} \sim_\sigma \|u(t)\|_{\mathbf E^\sigma}.
\end{equation}
Similarly $\sum_k \|P_k w(t)\|_{L^2}^2 \sim \|w(t)\|_{L^2}^2$. If we allowed the center to vary with $k$, using \eqref{eq:energy-dyadic-equivalence} on each term separately at $\sigma = 1$ would give only
\begin{equation*}
\Big(\sum_{k = 0}^L 2^{2k}\sup_{t_k \in \R}\|p\,\widehat{P_k u}(t_k)\|_{\ell^2(\Gamma)}^2\Big)^{\frac{1}{2}} \lesssim \sqrt{L+1}\sup_{t \in \R}\|u(t)\|_{\mathbf E^1}.
\end{equation*}

All norms may take the value $\infty$ and each estimate asserts finiteness when its right-hand side is finite. We use Tonelli's theorem for nonnegative sums and integrals. For pointwise limits of localized Fourier transforms we apply Fatou's lemma to the weighted square sums and integrals at fixed $t_0$, before taking the supremum in \eqref{eq:stability-FN} or \eqref{eq:stability-barFN}.

\subsection{Sobolev estimates in the time variable}

At the two exponents $s$ and $s-1$ of \eqref{eq:stability-restriction} we need different estimates. The trace and smooth cutoff bounds use $s>1/2$, and for multiplication by the characteristic function of an interval we use $|s-1|<1/2$. For a scalar function $v$ put
\begin{equation*}
\widehat v(\lambda)=\int_\R e^{-i\theta\lambda}v(\theta)\,d\theta,\quad \|v\|_{H^a}=\|\langle\lambda\rangle^a\widehat v\|_{L^2_\lambda}.
\end{equation*}

\begin{lemma}\label{lem:time-localization}
Fix $\eta\in C_c^\infty(\R)$. The constants are independent of $\alpha, I$.
\begin{enumerate}[label=(\roman*),leftmargin=*]
\item For $v \in H^s$ we have
\begin{equation}\label{eq:time-sobolev-trace}
\|\widehat{v}\|_{L^1} \leq C\|v\|_{H^s}
\end{equation}
and for all $\alpha \in (0,1]$,
\begin{equation}\label{eq:time-smooth-cutoff}
\|\eta(\cdot)v(\alpha\cdot)\|_{H^s} \leq C_\eta\|v\|_{H^s}.
\end{equation}
\item For $f \in L^2(\R)$ and any bounded interval $I$,
\begin{equation}\label{eq:time-interval-cutoff}
\|\mathbf{1}_I f\|_{H^{s-1}} \leq C\|f\|_{H^{s-1}}.
\end{equation}
\item For $f \in L^2(\R)$, $c \in \mathbb{C}$ and $v(\theta) = c + \int_0^\theta f(\theta')\,d\theta'$,
\begin{equation}\label{eq:time-primitive}
\|\eta v\|_{H^s} \leq C_\eta\big(|c| + \|f\|_{H^{s-1}}\big).
\end{equation}
\end{enumerate}
\end{lemma}

\begin{proof}
By the Cauchy--Schwarz inequality $\|\widehat{v}\|_{L^1} \leq \|\langle\lambda\rangle^{-s}\|_{L^2_\lambda}\|v\|_{H^s}$, which gives \eqref{eq:time-sobolev-trace} since $s > 1/2$. For $w(\theta) = v(\alpha\theta)$ the norm $\|w\|_{L^2} = \alpha^{-1/2}\|v\|_{L^2}$ need not be bounded as $\alpha \to 0$. We use $\|\widehat{w}\|_{L^1}$ for the low frequencies, since $\widehat{w}(\lambda) = \alpha^{-1}\widehat{v}(\lambda/\alpha)$ gives
\begin{equation*}
\|\widehat{w}\|_{L^1} = \|\widehat{v}\|_{L^1}, \qquad \||\lambda|^s\widehat{w}\|_{L^2} = \alpha^{s-\frac{1}{2}}\||\lambda|^s\widehat{v}\|_{L^2}.
\end{equation*}
Since $0 < s < 1$, $\langle\xi\rangle^s \leq (\langle\xi-\lambda\rangle + |\lambda|)^s \leq \langle\xi-\lambda\rangle^s + |\lambda|^s$. Using this in $2\pi\widehat{\eta w} = \widehat{\eta} * \widehat{w}$ and applying Young's inequality to the two terms, we obtain
\begin{equation}\label{eq:time-cutoff-convolution}
2\pi\|\eta w\|_{H^s} \leq \|\langle\cdot\rangle^s\widehat{\eta}\|_{L^2}\|\widehat{w}\|_{L^1} + \|\widehat{\eta}\|_{L^1}\||\lambda|^s\widehat{w}\|_{L^2}.
\end{equation}
Substituting the two bounds for $\widehat{w}$ into \eqref{eq:time-cutoff-convolution} gives \eqref{eq:time-smooth-cutoff} since $\alpha^{s-1/2} = \alpha^\varepsilon \leq 1$.

For \eqref{eq:time-interval-cutoff} put $S_j = \supp \rho_j$ and $\widehat{f_j} = \rho_j\widehat{f}$, so $f = \sum_{j \geq 0} f_j$ in $L^2$. As $\langle\lambda\rangle \sim 2^j$ on $S_j$ and $\sum_j |\rho_j(\lambda)|^2 \sim 1$, for $|a| \leq 1$ we have
\begin{equation}\label{eq:time-dyadic-sobolev}
\|g\|_{H^a}^2 \sim \sum_{j \geq 0} 2^{2aj}\|\rho_j\widehat{g}\|_{L^2}^2.
\end{equation}
Suppose $|j-j'| \geq 3$ and set $M = \max(j,j')$. Then $|\tau - \lambda| \gtrsim 2^M$ for $(\tau,\lambda) \in S_j \times S_{j'}$. Since $|\widehat{\mathbf{1}_I}(\xi)| \leq 2/|\xi|$ for $\xi \neq 0$, the Cauchy--Schwarz inequality gives, for $\tau \in S_j$,
\begin{equation*}
|\widehat{\mathbf{1}_I f_{j'}}(\tau)| \leq \frac{1}{2\pi}\int_{S_{j'}} |\widehat{\mathbf{1}_I}(\tau-\lambda)|\,|\widehat{f_{j'}}(\lambda)|\,d\lambda \lesssim 2^{-M+\frac{j'}{2}}\|\widehat{f_{j'}}\|_{L^2}.
\end{equation*}
Taking the $L^2$ norm over $S_j$ and using $|S_j| \lesssim 2^j$ gives
\begin{equation}\label{eq:interval-modulation-blocks}
\|\rho_j\widehat{\mathbf{1}_I f_{j'}}\|_{L^2} \leq C2^{\frac{j+j'}{2}-M}\|\widehat{f_{j'}}\|_{L^2} = C2^{-\frac{|j-j'|}{2}}\|\widehat{f_{j'}}\|_{L^2}.
\end{equation}
If $|j-j'|\le 2$, we have
\begin{equation*}
\|\rho_j\widehat{\mathbf 1_I f_{j'}}\|_{L^2}\le\|\rho_j\|_\infty\|\mathbf 1_I\|_\infty\|\widehat{f_{j'}}\|_{L^2}
\end{equation*}
by Plancherel. Let $a=s-1=-1/2+\varepsilon$. In \eqref{eq:interval-modulation-blocks} the weight on the left is $2^{aj}$ and the weight on $f_{j'}$ is $2^{aj'}$. Thus we need to sum the coefficients
\begin{equation*}
2^{aj-aj'}2^{-\frac{|j-j'|}{2}}\leq 2^{-\varepsilon |j-j'|},\quad |a|=\frac{1}{2}-\varepsilon.
\end{equation*}
Let $K_\ell=2^{-\varepsilon|\ell|}$, $b_{j'}=2^{aj'}\|\widehat{f_{j'}}\|_{L^2}$ extended by zero for $j'<0$. Since $\mathbf 1_I f=\sum_{j'\geq 0}\mathbf 1_I f_{j'}$ in $L^2$, by \eqref{eq:interval-modulation-blocks},
\begin{equation*}
2^{aj}\|\rho_j\widehat{\mathbf 1_I f}\|_{L^2}\lesssim\sum_{j'\geq 0}K_{j - j'}b_{j'}.
\end{equation*}
By \eqref{eq:time-dyadic-sobolev} and Young,
\begin{equation*}
\|\mathbf 1_I f\|_{H^a}\lesssim\|K*b\|_{\ell^2}\leq\|K\|_{\ell^1}\|b\|_{\ell^2}\lesssim\Big(\sum_{j'\geq0} 2^{2aj'}\|\widehat{f_{j'}}\|_{L^2}^2\Big)^{\frac{1}{2}}\lesssim\|f\|_{H^a}.
\end{equation*}

To prove \eqref{eq:time-primitive} let $\widehat h(\lambda)=\widehat f(\lambda)/(1+i\lambda)$. Then $h\in H^1$, $h'+h=f$ and $\|h\|_{H^s}=\|f\|_{H^{s-1}}$. Using the locally absolutely continuous representative of $h$ in the integral of $f=h+h'$ we find
\begin{equation*}
v(\theta)=c+h(\theta)-h(0)+\int_0^\theta h(r)\,dr.
\end{equation*}
By Fourier inversion, \eqref{eq:time-sobolev-trace} and \eqref{eq:time-smooth-cutoff} with $\alpha=1$,
\begin{equation*}
|h(0)|+\|\eta h\|_{H^s}\lesssim_\eta\|h\|_{H^s}.
\end{equation*} For $z(\theta) = \eta(\theta)\int_0^\theta h(r)\,dr$ we have
\begin{equation*}
z'(\theta) = \eta'(\theta)\int_0^\theta h(r)\,dr + \eta(\theta)h(\theta), \qquad \Big|\int_0^\theta h(r)\,dr\Big| \leq |\theta|^{\frac{1}{2}}\|h\|_{L^2}.
\end{equation*}
Since $\eta$ has compact support, it follows that
\begin{equation*}
\|z\|_{H^s} \leq \|z\|_{H^1} \lesssim \|z\|_{L^2} + \|z'\|_{L^2} \lesssim_\eta \|h\|_{L^2}.
\end{equation*}
Together these estimates give \eqref{eq:time-primitive}.
\end{proof}

To pass to functions on $\R\times\T^2$ take the $\ell^2(\Gamma)$ norm with weight $W(\mathbf k)\geq0$ after applying Lemma~\ref{lem:time-localization} for each $\mathbf k$. For instance, for $\widehat f(\cdot, \mathbf k)\in L^2(\R)$, \eqref{eq:time-primitive} and the triangle inequality give
\begin{equation*}
\begin{split}
&\widehat v(\theta, \mathbf k)=c_{\mathbf k}+\int_0^\theta\widehat f(\lambda, \mathbf k) \,d\lambda\quad(\mathbf k\in\Gamma)\\
&\qquad\Longrightarrow\quad\|W(D)(\eta v)\|_{H^s}\lesssim_\eta\|Wc\|_{\ell^2(\Gamma)}+\|W(D)f\|_{H^{s-1}}.
\end{split}
\end{equation*}

\subsection{Time localization and forcing estimates}

Let $k\geq0$, $R\geq Q_k$ and $W:\Gamma\to[0,\infty)$. We localize frequency $2^k$ to time scale $R^{-1}$, summing modulations from $R$. For $h\in L^2(\R\times\T^2)$, $r\in\R$ and $\eta\in C^\infty_c(\R)$ put
\begin{equation*}
h_R(t)=\eta(R(t-r))h(t), \qquad q=W(D)V_{Q_k, r}h, \qquad \alpha=\frac{Q_k}{R} \leq 1.
\end{equation*}
Since $Q_k(t-r)=\alpha R(t-r)$, \eqref{eq:time-rescaling-modulation} reads $W(D)V_{R, r}h_R(\theta)=\eta(\theta)q(\alpha\theta)$. By \eqref{eq:rescaled-norms} and \eqref{eq:time-smooth-cutoff},
\begin{equation*}
\|W\mathcal{F}h_R\|_{X(R)}=\|\eta(\cdot)q(\alpha\cdot)\|_{H^s} \leq C_\eta\|q\|_{H^s}=C_\eta\|W\mathcal{F}h\|_{X_k}.
\end{equation*}
In particular, by \eqref{eq:X-dyadic} with $J=2^j R$,
\begin{equation}\label{eq:change-modulation-scale}
\Big(\sum_{J \geq R} \Big(\frac{J}{R}\Big)^{2\varepsilon} J \big\| W\Delta_J^{(R)}\mathcal{F}[\eta(R(t-r))h]\big\|_{\ell^2_{m, n} L^2_\tau}^2\Big)^{\frac{1}{2}} \leq C_\eta\|W\mathcal{F}h\|_{X_k}.
\end{equation}

For a trajectory $u$ take $I=I_{k, t_0}$ and $h=\eta_0(Q_k(t-t_0))(P_k u)^I$. By \eqref{eq:stability-restriction}, $\|p\,\mathcal F h\|_{X_k}=\|P_k u\|_{F_k(I)}$. If $\supp\eta(R(\cdot-r))\subset I$ then
\begin{equation*}
\eta(R(t-r))h(t)=\eta(R(t-r))P_k u(t)
\end{equation*}
since $\eta_0(Q_k(t-t_0))=1$ throughout $I$. We may thus take $W=p$ in \eqref{eq:change-modulation-scale} to obtain
\begin{equation}\label{eq:restriction-localization}
\Big(\sum_{J \geq R} \Big(\frac{J}{R}\Big)^{2\varepsilon} J \big\| p\Delta_J^{(R)}\mathcal{F}[\eta(R(t-r))P_k u]\big\|_{\ell^2_{m, n} L^2_\tau}^2\Big)^{\frac{1}{2}} \leq C_\eta\|P_k u\|_{F_k(I_{k, t_0})}.
\end{equation}
For the unweighted estimate take $W=1$, omit $p$ and replace $F_k$ by $\overline F_k$. If $r=t_0$ and $\supp\eta\subset[-3, 3]$, the support restriction holds since $|t-t_0|\leq 3/R\leq 3/Q_k$ on this support.

For the forcing term we cut off to a bounded interval $I'$. The scale stays fixed at $Q=Q_k$. Set $\mathcal J=Q(I'-t_0)$. Since $t\in I'$ if and only if $Q(t-t_0)\in\mathcal J$,
\begin{equation*}
V_{Q, t_0}(\mathbf{1}_{I'}g)(\theta)=\mathbf{1}_{\mathcal{J}}(\theta)V_{Q, t_0}g(\theta).
\end{equation*}
If $\widehat g(\cdot, \mathbf k)\in L^2(\R)$ for every $\mathbf k\in\Gamma$, \eqref{eq:rescaled-norms} and \eqref{eq:time-interval-cutoff} now imply for any $W\geq0$
\begin{equation*}
\Big\|\frac{W\mathcal{F}[\mathbf{1}_{I'}g]}{\tau - \omega + iQ}\Big\|_{X_k}=Q^{-1}\|\mathbf{1}_{\mathcal{J}}W(D)V_{Q, t_0}g\|_{H^{s-1}} \leq C Q^{-1}\|W(D)V_{Q, t_0}g\|_{H^{s-1}}.
\end{equation*}
Using \eqref{eq:rescaled-norms} again we obtain, uniformly in $I'$,
\begin{equation}\label{eq:N-smooth-majorant}
\Big\|\frac{W\mathcal{F}[\mathbf{1}_{I'}g]}{\tau - \omega + iQ_k}\Big\|_{X_k} \leq C\Big\|\frac{W\mathcal{F}g}{\tau - \omega + iQ_k}\Big\|_{X_k}.
\end{equation}
If $\eta \in C_c^\infty(\R)$ equals one on $I'$ and $f$ is a forcing term, then $\mathbf{1}_{I'} f = \mathbf{1}_{I'} \eta f$. Thus \eqref{eq:N-smooth-majorant} with $g = \eta f$ reduces the estimate on $I'$ to one with a smooth cutoff, as we shall use in Section \ref{sec:bilinear-estimates}.

We may also restrict $f$ to $I'$ in the $N^\sigma$ norm. For $I = I_{k,t_0}$ set $h = \mathbf{1}_I f$. Since $\widehat{h}(\cdot,\mathbf{k}) \in L^2(\R)$ and $\mathbf{1}_I(\mathbf{1}_{I'} f) = \mathbf{1}_{I'}h$, \eqref{eq:stability-restriction} and \eqref{eq:N-smooth-majorant} give
\begin{equation*}
\|\mathbf{1}_{I'} f\|_{N_k(I)} = \Big\|\frac{p\,\mathcal{F}[\mathbf{1}_{I'}h]}{\tau - \omega + iQ_k}\Big\|_{X_k} \leq C\Big\|\frac{p\,\mathcal{F}h}{\tau - \omega + iQ_k}\Big\|_{X_k} = C\|f\|_{N_k(I)}.
\end{equation*}
Since $P_k$ commutes with $\mathbf{1}_{I'}$, we can apply this to $P_k f$, take the weighted square sum at $t_0$ and then the supremum over $t_0$. Doing the same with both weights omitted gives, for every integer $\sigma \geq 1$,
\begin{equation}\label{eq:stability-interval-N}
\|\mathbf{1}_{I'} f\|_{N^\sigma} \leq C\|f\|_{N^\sigma}, \qquad \|\mathbf{1}_{I'} g\|_{\overline{N}^0} \leq C\|g\|_{\overline{N}^0}.
\end{equation}

In Section \ref{sec:smooth-stability} we vary the right endpoint of the interval from which we extend the solution. For the difference of the two forcing terms we use an $L^2$ estimate in time. Let $g \in L^2_t\mathbf E^\sigma$, fix $t_0 \in \R$ and set $I=I_{k, t_0}$. With $t=t_0 + \theta/Q_k$, put
\begin{equation*}
z(\theta) = p(D)V_{Q_k,t_0}(\mathbf{1}_I P_k g)(\theta) = \mathbf{1}_I(t)e^{-it\omega(D)}p(D)P_k g(t).
\end{equation*}
Since $s-1 < 0$, by Plancherel's identity in $\theta$ and unitarity of the free group,
\begin{equation*}
\|P_k g\|_{N_k(I)}^2 = Q_k^{-2}\|z\|_{H^{s-1}}^2 \leq 2\pi Q_k^{-2}\int_\R \|z(\theta)\|_{L^2}^2\,d\theta = \frac{2\pi}{Q_k}\int_I \|p(D)P_k g(t)\|_{L^2}^2\,dt.
\end{equation*}
We enlarge $I_{k, t_0}$ to $\R$ in each integral and use $Q_k^{-1}=\delta 2^{-k} \leq \delta$. By Tonelli's theorem and \eqref{eq:energy-dyadic-equivalence} applied to the modes in $\Gamma$,
\begin{equation*}
\begin{split}
\sum_{k \geq 0} 2^{2\sigma k}\|P_k g\|_{N_k(I_{k,t_0})}^2 &\leq 2\pi\delta\int_\R \sum_{k \geq 0} 2^{2\sigma k}\|p(D)P_k g(t)\|_{L^2}^2\,dt \\
&\lesssim_\sigma \delta\int_\R \|g(t)\|_{\mathbf E^\sigma}^2\,dt.
\end{split}
\end{equation*}
For $g \in L^2_{t,x,y}$ we omit both weights and use $\sum_k |\chi_k(m)|^2 \lesssim 1$ for $m \neq 0$. Taking square roots and the supremum over $t_0$ gives
\begin{equation}\label{eq:forcing-L2-bound}
\|g\|_{N^\sigma} \leq C_\sigma\sqrt{\delta}\|g\|_{L^2_t\mathbf E^\sigma}, \qquad \|g\|_{\overline{N}^0} \leq C\sqrt{\delta}\|g\|_{L^2_{t,x,y}}.
\end{equation}

\subsection{The linear estimate}

We prove the following analogue of \cite[Proposition 3.2]{IKT} for the norms \eqref{eq:stability-FN} and \eqref{eq:stability-barFN}.

\begin{proposition}\label{prop:stability-linear}
Let $u,w$ be trajectories and $f,g$ forcing terms such that $(\partial_t + \mathcal{L})u = f$ and $(\partial_t + \mathcal{L})w = g$ on $\R \times \T^2$ in the sense of \eqref{eq:mode-duhamel}. Then for every integer $\sigma \geq 1$ and every $\delta \in (0,1]$,
\begin{equation}\label{eq:stability-linear}
\|u\|_{F^\sigma} \leq C_\sigma\Big(\sup_{t \in \R}\|u(t)\|_{\mathbf E^\sigma} + \|f\|_{N^\sigma}\Big), \qquad
\|w\|_{\overline{F}^0} \leq C\Big(\sup_{t \in \R}\|w(t)\|_{L^2} + \|g\|_{\overline{N}^0}\Big).
\end{equation}
\end{proposition}

\begin{proof}
Fix $t_0 \in \R$. For each $k \geq 0$ put $Q = Q_k$, $I = I_{k,t_0}$ and
\begin{equation*}
v = p(D)V_{Q,t_0}(P_k u)^I, \qquad \zeta = Q^{-1}p(D)V_{Q,t_0}(\mathbf{1}_I P_k f).
\end{equation*}
Take $t'=t_0$ and $t=t_0 + \theta/Q$ in \eqref{eq:mode-duhamel} for $(P_k u)^I$. Substituting $\varsigma=t_0 + \theta'/Q$ gives, for $\theta\in\R$, $\mathbf k\in\Gamma$,
\begin{equation*}
\begin{split}
\widehat{v}(\theta, \mathbf k) - \widehat{v}(0, \mathbf k) &= p(\mathbf k)\int_{t_0}^t e^{-i\varsigma \omega(\mathbf k)} \mathbf 1_I(\varsigma) \widehat{P_k f}(\varsigma, \mathbf k)\,d\varsigma \\
&= \int_0^\theta \widehat{\zeta}(\theta', \mathbf k)\,d \theta'.
\end{split}
\end{equation*}
Each $\widehat\zeta(\cdot, \mathbf k)$ is bounded and supported in $[-c_0, c_0]$. Applying \eqref{eq:time-primitive} and taking the $\ell^2(\Gamma)$ norm gives
\begin{equation*}
\|\eta_0 v\|_{H^s} \lesssim \|\widehat{v}(0,\cdot)\|_{\ell^2(\Gamma)} + \|\zeta\|_{H^{s-1}}.
\end{equation*}
Since $\widehat{v}(0,\mathbf{k}) = p(\mathbf{k})e^{-it_0\omega(\mathbf{k})}\widehat{P_k u}(t_0,\mathbf{k})$ and $\|\zeta\|_{H^{s-1}} = \|P_k f\|_{N_k(I)}$ by \eqref{eq:stability-restriction}, we obtain
\begin{equation}\label{eq:dyadic-linear-estimate}
\|P_k u\|_{F_k(I_{k,t_0})} = \|\eta_0 v\|_{H^s} \leq C\big(\|p\,\widehat{P_k u}(t_0)\|_{\ell^2(\Gamma)} + \|P_k f\|_{N_k(I_{k,t_0})}\big).
\end{equation}
Squaring \eqref{eq:dyadic-linear-estimate} and summing in $k$ at fixed $t_0$, we obtain by \eqref{eq:energy-dyadic-equivalence} and \eqref{eq:stability-FN}
\begin{equation*}
\begin{split}
\sum_{k \geq 0} 2^{2\sigma k}\|P_k u\|_{F_k(I_{k,t_0})}^2 &\lesssim \sum_{k \geq 0} 2^{2\sigma k}\|p\,\widehat{P_k u}(t_0)\|_{\ell^2(\Gamma)}^2 + \sum_{k \geq 0} 2^{2\sigma k}\|P_k f\|_{N_k(I_{k,t_0})}^2 \\
&\lesssim_\sigma \|u(t_0)\|_{\mathbf E^\sigma}^2 + \|f\|_{N^\sigma}^2.
\end{split}
\end{equation*}
For $(w,g)$ we omit $p$ and $2^{\sigma k}$ and use $\sum_k \|P_k w(t_0)\|_{L^2}^2 \sim \|w(t_0)\|_{L^2}^2$. Taking square roots and then the supremum over $t_0 \in \R$ proves \eqref{eq:stability-linear}.
\end{proof}

\section{Bilinear estimates}\label{sec:bilinear-estimates}

For the difference $w = u_1 - u_2$ we have to estimate $\partial_x(zw)$ in \eqref{eq:difference-equation} with no spatial weight on $w$, where $z = (u_1 + u_2)/2$. For \eqref{eq:KP} we need a bound for $\partial_x(u^2)$ in $N^\sigma$ with one factor estimated in $F^\sigma$ and the other in $F^1$. By \eqref{eq:stability-interval-N} it suffices in both cases to estimate the differentiated product before multiplication by the characteristic function of the time interval.

\begin{proposition}\label{prop:stability-bilinear}
Let $u,v$ be trajectories and $\delta \in (0,1]$. Then
\begin{equation}\label{eq:stability-bilinear-zero}
\|\partial_x(uv)\|_{\overline{N}^0} \leq C\delta^{\frac{1}{4}}\|u\|_{F^1}\|v\|_{\overline{F}^0}.
\end{equation}
Moreover, for every integer $\sigma \geq 1$,
\begin{equation}\label{eq:stability-bilinear-higher}
\|\partial_x(uv)\|_{N^\sigma} \leq C_\sigma\delta^{\frac{1}{4}}\big(\|u\|_{F^1}\|v\|_{F^\sigma} + \|u\|_{F^\sigma}\|v\|_{F^1}\big).
\end{equation}
\end{proposition}

Commuting $P_k$ past a low frequency factor in $P_k(uv)$ gives a difference of cutoffs. To allow for this multiplier we consider, for $a$ bounded on $\Gamma \times \Gamma$,
\begin{equation*}
\widehat{T_a(f,g)}(\mathbf{k}) = \sum_{\substack{\mathbf{k}_1 + \mathbf{k}_2 = \mathbf{k} \\ \mathbf{k}_1,\mathbf{k}_2 \in \Gamma}} a(\mathbf{k}_1,\mathbf{k}_2)\widehat{f}(\mathbf{k}_1)\widehat{g}(\mathbf{k}_2), \qquad \mathbf{k} \in \Z^2.
\end{equation*}
Thus $T_1(f,g) = fg$ for $f,g$ of zero $x$-mean. We write $\mathbf{k}_i = (m_i,n_i)$ and $p_i = p(m_i,n_i)$.

\subsection{A weighted dyadic bilinear estimate}

Suppose the largest of the three longitudinal frequency scales is $H$ and the frequency of the product is of size $N_3$. We localize both factors to intervals of length comparable to $\delta/H$, whereas the forcing norm is taken on an interval of length $2c_0\delta/N_3$. For $N_3 \ll H$ we have to add up $O(H/N_3)$ estimates. We shall therefore need a power of $N_3/H$ strictly larger than one in the following lemma.

\begin{lemma}\label{lem:dyadic-bilinear}
Let $k_1,k_2,k_3 \geq 0$ be integers, $N_i = 2^{k_i}$, $H = \max_i N_i$, $M = \min_i N_i$, and $\mu = N_3/H$, so that
\begin{equation*}
Q_{\max} = \max_{1 \leq i \leq 3} Q_{k_i} = \frac{H}{\delta}, \qquad Q_{k_3} = \frac{N_3}{\delta}, \qquad \frac{Q_{k_3}}{Q_{\max}} = \mu.
\end{equation*}
Let $u_{k_1},v_{k_2}$ be trajectories with compact time support and longitudinal Fourier supports in $\supp \chi_{k_1},\supp \chi_{k_2}$, respectively. Suppose $a : \Gamma \times \Gamma \to \mathbb{C}$ is bounded and vanishes unless $2^{k_3-2} \leq |m_1 + m_2| \leq 2^{k_3+2}$, and let $w = T_a(u_{k_1},v_{k_2})$. Then for all $\eta \in C^\infty_c(\R)$, $r \in \R$ and either choice of weights
\begin{equation*}
(W_1,W_2,W_3) = (N_1p,1,1) \qquad \text{or} \qquad (W_1,W_2,W_3) = (N_1p,N_2p,N_3p)
\end{equation*}
we have
\begin{equation}\label{eq:dyadic-bilinear-local-weighted}
\left\|\frac{W_3\mathcal{F}[\eta(Q_{\max}(t-r))\partial_x w]}{\tau - \omega + iQ_{k_3}}\right\|_{X_{k_3}}
\leq C_\eta\|a\|_\infty\,\delta^{\frac{1}{4}} M^{-\frac{1}{2}}\mu^{\frac{5}{4}}\|W_1\mathcal{F}u_{k_1}\|_{X_{k_1}}\|W_2\mathcal{F}v_{k_2}\|_{X_{k_2}}.
\end{equation}
\end{lemma}

\begin{proof}
By homogeneity we may assume $\|a\|_\infty \leq 1$. For each pair contributing to $w$ set $\mathbf{k}_3 = -\mathbf{k}_1 - \mathbf{k}_2$. Since $N_i/4 \leq |m_i| \leq 4N_i$ and $m_1 + m_2 + m_3 = 0$, at least two of the $|m_i|$ are $\geq H/8$. Thus the two largest $N_i$ are comparable and
\begin{equation*}
N_1N_2N_3 \sim H^2M, \qquad \frac{N_3}{N_1N_2} \sim \frac{\mu^2}{M}.
\end{equation*}

Let $f_1 = u_{k_1}$, $f_2 = v_{k_2}$, $\eta_2 = \eta$ and choose $\eta_1\in C^\infty_c(\R)$ equal to one on $\supp \eta$. With $\gamma_i(t) = \eta_i(Q_{\max}(t - r))$ we have $\gamma_2 w = T_a(\gamma_1 f_1,\gamma_2 f_2)$. We decompose the two factors in modulation starting at $Q_{\max}$. For $i = 1,2$ and $J_i = 2^{j_i}Q_{\max}$, $j_i\ge 0$, put
\begin{equation*}
g_{i,J_i} = W_i \big|\Delta_{J_i}^{(Q_{\max})} \mathcal{F}[\gamma_i f_i]\big|.
\end{equation*}
Then $g_{i,J_i}$ is supported where $m_i\in \supp \chi_{k_i}$ and $|\tau_i - \omega(\mathbf{k}_i)|\le 2J_i$. Since $Q_{\max} \geq Q_{k_i}$, by \eqref{eq:change-modulation-scale} and \eqref{eq:modulation-summation},
\begin{equation*}
\sum_{J_i \geq Q_{\max}}\sqrt{J_i}\,\|g_{i,J_i}\|_2 \lesssim_\eta \|W_i\mathcal{F} f_i\|_{X_{k_i}}.
\end{equation*}

For the product we have to start at $Q_{k_3}$. Let $J_3 = 2^{j_3}Q_{k_3}$, $j_3 \geq 0$, and $B_{J_3} = \Delta_{J_3}^{(Q_{k_3})} W_3\mathcal{F}[\gamma_2\partial_x w]$. By the product formula of Section \ref{sec:fourier-products}, for $\mathbf{k} = (m,n)$,
\begin{equation*}
\begin{split}
B_{J_3}(\mathbf{k},\tau)
&= \rho_{j_3}\Big(\frac{\tau - \omega(\mathbf{k})}{Q_{k_3}}\Big)\frac{imW_3(\mathbf{k})}{2\pi}
\sum_{\mathbf{k}_1 + \mathbf{k}_2 = \mathbf{k}} a(\mathbf{k}_1,\mathbf{k}_2) \\
&\qquad \times \int_\R \mathcal{F}[\gamma_1 f_1](\mathbf{k}_1,\tau_1)\mathcal{F}[\gamma_2 f_2](\mathbf{k}_2,\tau - \tau_1)\,d\tau_1.
\end{split}
\end{equation*}
On this support $|\tau - \omega + iQ_{k_3}| \sim J_3$, the imaginary part giving the lower bound for $j_3 = 0$. Thus by \eqref{eq:X-dyadic} the left-hand side $\mathcal{N}$ of \eqref{eq:dyadic-bilinear-local-weighted} satisfies
\begin{equation*}
\mathcal{N} \sim \Big(\sum_{J_3 \geq Q_{k_3}}\Big(\frac{J_3}{Q_{k_3}}\Big)^{2\varepsilon}\frac{\|B_{J_3}\|_2^2}{J_3}\Big)^{\frac{1}{2}}
\leq \sum_{J_3 \geq Q_{k_3}}\Big(\frac{J_3}{Q_{k_3}}\Big)^\varepsilon J_3^{-\frac{1}{2}}\|B_{J_3}\|_2.
\end{equation*}

To estimate $\|B_{J_3}\|_2$ by duality we may first restrict to finitely many spatial modes, since \eqref{eq:localized-Fourier-integrability} and the modulation cutoff give $B_{J_3}(\mathbf{k},\cdot) \in L^2(\R)$ at each mode. We then recover the full norm by monotone convergence. In the duality argument we can take $\| h \|_2=1$ with $N_3/4\leq |m|\leq 4N_3$ and $|\tau-\omega|\leq 2J_3$ on its support. The reflection $h_3(\mathbf k,\tau)=|h(-\mathbf k,-\tau)|$ satisfies the same restrictions by oddness of $\omega$. Since $m=-m_3$ in the pairing and $W_3$ is even, we use the weight
\begin{equation*}
\mathfrak{w}=\frac{|m_3| W_3(\mathbf{k}_3)}{W_1(\mathbf{k}_1)W_2(\mathbf{k}_2)}.
\end{equation*}
For $g_i=g_{i,J_i}$ and $J_i\geq Q_{\max}$, $i=1,2$, the trilinear expression of Section~\ref{sec:trilinear-form} is
\begin{equation*}
\Lambda_{\mathfrak{w}}(g_1,g_2,h_3)=\sum_{(\mathbf{k}_1,\mathbf{k}_2,\mathbf{k}_3) \in \Gamma^3_0}\mathfrak{w}\int_{\R^2} g_1(\mathbf{k}_1,\tau_1)g_2(\mathbf{k}_2,\tau_2)h_3(\mathbf{k}_3,-\tau_1-\tau_2)\,d\tau_1\,d\tau_2.
\end{equation*}
Since $|a|\leq1$ and $|\rho_{j_3}|\lesssim1$, we can estimate the pairing by taking absolute values in $B_{J_3}$ and using
\begin{equation*}
W_i|\mathcal F[\gamma_i f_i]|\le\sum_{J_i\ge Q_{\max}}g_{i,J_i},\qquad i=1,2.
\end{equation*}
By Tonelli with $\tau_3=-\tau_1 - \tau_2$,
\begin{equation*}
|\langle B_{J_3},h\rangle|\lesssim\sum_{J_1,J_2\ge Q_{\max}}\Lambda_{\mathfrak w}(g_{1,J_1},g_{2,J_2},h_3).
\end{equation*}

The factor $J_3^{-1/2}$ in the estimate of $\mathcal{N}$ cancels $\sqrt{J_3}$ in the trilinear estimates. In fact, if for all such $h_3$ we have
\begin{equation*}
\frac{\Lambda_{\mathfrak{w}}(g_1,g_2,h_3)}{\sqrt{J_1J_2J_3}} \leq b(J_1,J_2,J_3)\|g_1\|_2\|g_2\|_2,
\end{equation*}
then by duality and a change of order of summation,
\begin{equation*}
\mathcal{N} \lesssim \sum_{J_1,J_2 \geq Q_{\max}}
\big(\sqrt{J_1}\|g_{1,J_1}\|_2\big)\big(\sqrt{J_2}\|g_{2,J_2}\|_2\big)
\sum_{J_3 \geq Q_{k_3}}\Big(\frac{J_3}{Q_{k_3}}\Big)^\varepsilon b(J_1,J_2,J_3).
\end{equation*}
In view of the estimates for the two factors it suffices to bound the inner sum by $C\delta^{1/4} M^{-1/2}\mu^{5/4}$, uniformly in $J_1,J_2$.

Let $J_{\min} \leq J_{\mathrm{med}} \leq J_{\max}$ be the increasing rearrangement of $J_1,J_2,J_3$. We claim that for both choices of the weights we have on the support of the integrand
\begin{align}
\mathfrak{w} &\lesssim \frac{\mu^2}{M}\Big(H + \sqrt{\frac{J_{\max}}{N_3}}\Big), \label{eq:bilinear-symbol-resonant}\\
\mathfrak{w} &\lesssim H\Big(\frac{1}{N_1p_1} + \frac{1}{N_2p_2}\Big). \label{eq:bilinear-symbol-weighted}
\end{align}
For $(W_1,W_2,W_3) = (N_1p,1,1)$, $\mathfrak{w} \lesssim N_3/(N_1p_1)$. Both estimates follow since $N_3 \leq H$ and $N_3/N_1 \sim \mu^2 N_2/M$.

Consider now $(W_1,W_2,W_3) = (N_1p,N_2p,N_3p)$. We have
\begin{equation*}
|m_3|N_3p_3 = N_3|m_3| + \frac{N_3|n_3|}{1+|m_3|} \lesssim N_3^2 + |n_3|, \qquad
\mathfrak{w} \lesssim \frac{N_3^2 + |n_3|}{N_1N_2p_1p_2}.
\end{equation*}
Using $N_3\lesssim\max(N_1,N_2)$, $p_i\geq1$ and $|n_i|\lesssim N_i^2p_i$ we have
\begin{equation*}
N_3^2 + |n_3|\le N_3^2 + |n_1| + |n_2|\lesssim N_1^2p_1 + N_2^2p_2,
\end{equation*}
which proves \eqref{eq:bilinear-symbol-weighted}.

The resonance identity is particularly useful for estimating the frequency $n_3$ when $N_3\ll H$. To prove \eqref{eq:bilinear-symbol-resonant} for all $N_3$, we take $N_1\ge N_2$ by symmetry. With $d=n_1/m_1 - n_2/m_2=\rho m_3$, the identities $m_1 + m_2 + m_3=0$, $n_1 + n_2 + n_3=0$ and \eqref{eq:phase-d} give
\begin{equation*}
n_3=m_3\frac{n_1}{m_1} + m_2d, \qquad d^2=3m_3^2 - \frac{m_3\Omega}{m_1m_2}.
\end{equation*}
In the term containing $\Omega$ only the ratio $|m_2|/|m_1| \lesssim 1$ occurs after multiplying by $m_2^2$. Thus $|\Omega| \leq 6J_{\max}$ gives
\begin{equation*}
|m_2d|^2 \leq 3m_2^2m_3^2 + \frac{|m_2|}{|m_1|}|m_3|\,|\Omega| \lesssim N_2^2N_3^2 + N_3J_{\max}.
\end{equation*}
Since $|n_1/m_1| = (1+|m_1|)(p_1-1) \lesssim Hp_1$, it follows that
\begin{equation*}
N_3^2 + |n_3| \leq N_3^2 + |m_3|\Big|\frac{n_1}{m_1}\Big| + |m_2d| \lesssim HN_3p_1 + \sqrt{N_3J_{\max}}.
\end{equation*}
This proves \eqref{eq:bilinear-symbol-resonant}, since
\begin{equation*}
\mathfrak{w} \lesssim \frac{N_3}{N_1N_2}\Big(\frac{H}{p_2} + \frac{1}{p_1p_2}\sqrt{\frac{J_{\max}}{N_3}}\Big)
\lesssim \frac{\mu^2}{M}\Big(H + \sqrt{\frac{J_{\max}}{N_3}}\Big).
\end{equation*}

Since $J_1,J_2 \geq Q_{\max} = H/\delta \geq H$, we have $J_{\mathrm{med}} \geq H$ and Corollary \ref{cor:fixed-annulus-all-modulations} applies on the three enlarged annuli. In \eqref{eq:bilinear-symbol-resonant} we use the first bound of \eqref{eq:stability-Zhang-34i} for $H$ and the second to cancel $\sqrt{J_{\max}}$. Using $M \leq N_3$ and $\mu \leq 1$, we get the coefficient
\begin{equation*}
\frac{C\mu^2}{M}\Big(H\frac{1}{H} + \sqrt{\frac{J_{\max}}{N_3}}\frac{(HM)^{\frac{1}{4}}}{\sqrt{J_{\max}}}\Big)
= \frac{C\mu^2}{M}\Big(1 + \mu^{-\frac{1}{4}}\Big(\frac{M}{N_3}\Big)^{\frac{1}{4}}\Big)
\lesssim \frac{\mu^{\frac{7}{4}}}{M}.
\end{equation*}

To sum in $J_3$ we also need decay in $J_{\max}$. In \eqref{eq:stability-Zhang-34iii} we are free to put the weight on $g_1/p_1$. For the first term of \eqref{eq:bilinear-symbol-weighted} we obtain
\begin{equation*}
\begin{split}
\frac{H}{N_1}\Lambda\Big(\frac{g_1}{p_1},g_2,h_3\Big)
&\lesssim \frac{H}{N_1}N_1\sqrt{MJ_{\min}}\,\Big\|p_1\frac{g_1}{p_1}\Big\|_2\|g_2\|_2\|h_3\|_2 \\
&= H\sqrt{MJ_{\min}}\,\|g_1\|_2\|g_2\|_2\|h_3\|_2.
\end{split}
\end{equation*}
Interchanging $1$ and $2$ gives the identical bound for the other term. Letting $D = \sqrt{J_{\mathrm{med}}J_{\max}}$, we have $\sqrt{J_{\min}}/\sqrt{J_1J_2J_3} = 1/D$. Taking the smaller bound we get
\begin{equation}\label{eq:bilinear-dual-weighted}
\frac{\Lambda_{\mathfrak{w}}(g_1,g_2,h_3)}{\sqrt{J_1J_2J_3}}
\lesssim \min\Big\{\frac{\mu^{\frac{7}{4}}}{M},\frac{H\sqrt{M}}{D}\Big\}\|g_1\|_2\|g_2\|_2\|h_3\|_2.
\end{equation}

Take $b$ equal to a constant times the minimum in \eqref{eq:bilinear-dual-weighted}. Since $J_1, J_2 \geq Q_{\max}$,
\begin{equation*}
D \geq Q_{\max}\max\Big(1,\frac{J_3}{Q_{\max}}\Big)^{\frac{1}{2}}, \qquad \frac{H}{D} \leq \delta\max\Big(1,\frac{J_3}{Q_{\max}}\Big)^{-\frac{1}{2}}.
\end{equation*}
In \eqref{eq:bilinear-dual-weighted} we take the second bound to the power $\alpha \in (0,1)$ and the first to the power $1-\alpha$. This gives $\delta^\alpha$ and decay of order $\alpha/2$ for $J_3 > Q_{\max}$. Since the weight in the sum is $(J_3/Q_{k_3})^\varepsilon = \mu^{-\varepsilon}(J_3/Q_{\max})^\varepsilon$, to sum in $J_3$ and still have a power of $\mu$ greater than one we need
\begin{equation*}
\frac{\alpha}{2} > \varepsilon, \qquad \frac{7}{4}(1-\alpha) - \varepsilon > 1.
\end{equation*}
For $\varepsilon = 1/16$ we can take $\alpha = 1/4$, which also gives $M^{-3/4+1/8} = M^{-5/8}$. Thus
\begin{equation*}
b(J_1,J_2,J_3) \lesssim \Big(\frac{\mu^{\frac{7}{4}}}{M}\Big)^{\frac{3}{4}}\Big(\frac{H\sqrt{M}}{D}\Big)^{\frac{1}{4}}
\leq \delta^{\frac{1}{4}} M^{-\frac{5}{8}}\mu^{\frac{21}{16}}\max\Big(1,\frac{J_3}{Q_{\max}}\Big)^{-\frac{1}{8}}.
\end{equation*}
Writing $J_3 = 2^\ell Q_{\max}$, we have $\ell \in \Z$ with $2^\ell \geq \mu$, so in particular $\ell$ can be negative. We get
\begin{equation*}
\sum_{J_3 \geq Q_{k_3}}\Big(\frac{J_3}{Q_{k_3}}\Big)^\varepsilon
\max\Big(1,\frac{J_3}{Q_{\max}}\Big)^{-\frac{1}{8}}
= \mu^{-\frac{1}{16}}\sum_{2^\ell \geq \mu}2^{-\frac{|\ell|}{16}}
\lesssim \Big(\frac{Q_{\max}}{Q_{k_3}}\Big)^\varepsilon = \mu^{-\frac{1}{16}}.
\end{equation*}
Hence for $J_1, J_2\ge Q_{\max}$,
\begin{equation*}
\sum_{J_3\ge Q_{k_3}}\Big(\frac{J_3}{Q_{k_3}}\Big)^\varepsilon b(J_1, J_2, J_3)
\lesssim\delta^{\frac{1}{4}} M^{-\frac{5}{8}}\mu^{\frac{21}{16}}\mu^{-\frac{1}{16}}
\le\delta^{\frac{1}{4}} M^{-\frac{1}{2}}\mu^{\frac{5}{4}}.
\end{equation*}
Thus $\mathcal N$ is bounded from above by
\begin{equation*}
C\delta^{\frac{1}{4}} M^{-\frac{1}{2}}\mu^{\frac{5}{4}}\prod_{i=1}^2\sum_{J_i\geq Q_{\max}}\sqrt{J_i}\|g_{i,J_i}\|_2.
\end{equation*}
By \eqref{eq:change-modulation-scale} and \eqref{eq:modulation-summation} the $i$-th sum here is $\lesssim_\eta\|W_i\mathcal F f_i\|_{X_{k_i}}$, proving \eqref{eq:dyadic-bilinear-local-weighted} after multiplying by $\|a\|_\infty$.
\end{proof}

\subsection{Dyadic summation at a common time center}

\begin{proof}[Proof of Proposition~\ref{prop:stability-bilinear}]
Let $u_j=P_j u$, $v_j=P_j v$. We take $\chi_j(0)=\lim_{\xi\to0}\chi_j(\xi)$. Put $I=I_{k,t_0}$. For each $\mathbf k=(m,n)$,
\begin{equation*}
\begin{split}
\sum_{j,\ell\geq0}\|\widehat{u_jv_\ell}(\cdot,\mathbf k)\|_{L^1(I)}
&\lesssim\int_I\sum_{\mathbf k_1+\mathbf k_2=\mathbf k}|\widehat u(t,\mathbf k_1)|\,|\widehat v(t,\mathbf k_2)|\,dt\\
&\le\int_I\|u(t)\|_{L^2}\|v(t)\|_{L^2}\,dt<\infty
\end{split}
\end{equation*}
by finite overlap ($\sup_{m\ne 0}\sum_j|\chi_j(m)|<\infty$), Cauchy--Schwarz and continuity of $u,v$ in $L^2$. For $\partial_x P_k(uv)$ insert $im\chi_k(m)e^{-it\tau}$ and integrate on $I$ term by term. Apply the triangle inequality for finite sums and then Fatou's lemma for the weighted squares in the forcing norm.

We prove \eqref{eq:stability-bilinear-zero} and \eqref{eq:stability-bilinear-higher} for $\sigma = 1$ together. In both estimates let
\begin{equation*}
U_j(r) = 2^j\|u_j\|_{F_j(I_{j,r})}, \qquad U = \sup_{r \in \R}\Big(\sum_{j \geq 0} U_j(r)^2\Big)^{\frac{1}{2}} = \|u\|_{F^1}.
\end{equation*}
Let $I = I_{k,t_0}$. For \eqref{eq:stability-bilinear-zero} we set
\begin{equation*}
V_j(r) = \|v_j\|_{\overline{F}_j(I_{j,r})}, \qquad \|f\|_{k,t_0} = \|f\|_{\overline{N}_k(I)},
\end{equation*}
and for \eqref{eq:stability-bilinear-higher}
\begin{equation*}
V_j(r) = 2^j\|v_j\|_{F_j(I_{j,r})}, \qquad \|f\|_{k,t_0} = 2^k\|f\|_{N_k(I)}.
\end{equation*}
Then $V = \sup_r\big(\sum_{j \geq 0} V_j(r)^2\big)^{1/2}$ is $\|v\|_{\overline{F}^0}$ or $\|v\|_{F^1}$, respectively. In this notation we have to prove
\begin{equation*}
\sup_{t_0 \in \R}\Big(\sum_{k \geq 0}\|\partial_x P_k(uv)\|_{k,t_0}^2\Big)^{\frac{1}{2}} \lesssim \delta^{\frac{1}{4}} UV.
\end{equation*}

In applying Lemma \ref{lem:dyadic-bilinear} to an individual term we can always bound $U_j(r)$ by $U$. In summing over $j$, however, we only have
\begin{equation*}
U = \sup_r\Big(\sum_j U_j(r)^2\Big)^{\frac{1}{2}} \leq \Big(\sum_j \sup_r U_j(r)^2\Big)^{\frac{1}{2}}.
\end{equation*}
For general sequences the reverse bound fails. For instance, for $L$ nonnegative functions of maximum one with disjoint supports the two sides are $1$ and $\sqrt{L}$, respectively.

Consider $P_k(u_\ell v)$ with $\ell \leq k-4$. Suppose we decompose $v$ and consider $P_k(u_\ell v_{k+1})$. We control $v_{k+1}$ on $I_{k+1,t_0}$, only half as long as $I_{k,t_0}$. Covering $I_{k,t_0}$ by two intervals of this shorter length gives centers $t_0 \pm c_0/Q_{k+1}$ which depend on $k$. The factor $2^{-\ell/2}$ in Lemma \ref{lem:dyadic-bilinear} gives no decay in $k$ for fixed $\ell$. We commute $P_k$ past $u_\ell$ before decomposing $v$, so that the high frequency factor in the principal term is $v_k$ and its interval is exactly $I_{k,t_0}$.

We first derive two estimates from Lemma \ref{lem:dyadic-bilinear}. Let $k_3=k$, take $a$ as in the lemma and put $F=\partial_x T_a(u_{k_1},v_{k_2})$,
\begin{equation*}
h=\max(k_1, k_2, k), \quad H=2^h, \quad M=\min(2^{k_1}, 2^{k_2}, 2^k), \quad Q_{\max}=\frac{H}{\delta}, \quad \mu=\frac{Q_k}{Q_{\max}}=2^{k-h}.
\end{equation*}
For every $t_0 \in \R$ we claim that
\begin{align}
\|F\|_{k, t_0} &\lesssim \delta^{\frac{1}{4}}\|a\|_\infty M^{-\frac{1}{2}} U_{k_1}(t_0)V_{k_2}(t_0) && (k_1, k_2 \leq k), \label{eq:bilinear-centered-block}\\
\|F\|_{k, t_0} &\lesssim \delta^{\frac{1}{4}}\|a\|_\infty M^{-\frac{1}{2}}\mu^{\frac{1}{4}} \sup_r U_{k_1}(r)\sup_r V_{k_2}(r) && (\text{all } k_1, k_2). \label{eq:bilinear-remainder-kernel}
\end{align}
For $r \in \R$ let $I_i = I_{k_i,r}$, $i = 1,2$. We extend each factor by the free flow from its own interval and set
\begin{equation*}
\widetilde{u}_r(t) = \eta_0(Q_{k_1}(t-r))(u_{k_1})^{I_1}(t), \qquad \widetilde{v}_r(t) = \eta_0(Q_{k_2}(t-r))(v_{k_2})^{I_2}(t).
\end{equation*}
These trajectories have compact time support and longitudinal Fourier supports in $\supp \chi_{k_1}$ and $\supp \chi_{k_2}$, respectively. We have $\widetilde{u}_r = u_{k_1}$ on $I_1$ and $\widetilde{v}_r = v_{k_2}$ on $I_2$. Take $(W_1,W_2,W_3) = (2^{k_1}p,1,1)$ for \eqref{eq:stability-bilinear-zero} and $(2^{k_1}p,2^{k_2}p,2^kp)$ for \eqref{eq:stability-bilinear-higher}. Then by \eqref{eq:stability-restriction},
\begin{equation*}
\|W_1\mathcal{F}\widetilde{u}_r\|_{X_{k_1}} = U_{k_1}(r), \qquad \|W_2\mathcal{F}\widetilde{v}_r\|_{X_{k_2}} = V_{k_2}(r).
\end{equation*}

If $k_1,k_2 \leq k$, take $r = t_0$. Then $I \subseteq I_1 \cap I_2$, $Q_{\max} = Q_k$ and $\mu = 1$. Since $\eta_0 = 1$ on $[-c_0,c_0]$, we have $\mathbf{1}_I F = \mathbf{1}_I G$ for
\begin{equation*}
G = \eta_0(Q_k(t-t_0))\partial_x T_a(\widetilde{u}_{t_0},\widetilde{v}_{t_0}).
\end{equation*}
Applying \eqref{eq:N-smooth-majorant} and Lemma \ref{lem:dyadic-bilinear} we obtain \eqref{eq:bilinear-centered-block},
\begin{equation*}
\|F\|_{k,t_0} = \left\|\frac{W_3\mathcal{F}[\mathbf{1}_I G]}{\tau - \omega + iQ_k}\right\|_{X_k}
\lesssim \left\|\frac{W_3\mathcal{F}G}{\tau - \omega + iQ_k}\right\|_{X_k}
\lesssim \delta^{\frac{1}{4}}\|a\|_\infty M^{-\frac{1}{2}} U_{k_1}(t_0)V_{k_2}(t_0).
\end{equation*}

For arbitrary $k_1,k_2$, choose $\eta \in C^\infty_c((-c_0,c_0))$ with $\sum_{\nu \in \Z} \eta(s-\nu) = 1$, by dividing a nonnegative bump positive on $[-1,1]$ by the sum of its integer translates. Set
\begin{equation*}
r_\nu = t_0 + \frac{\nu}{Q_{\max}}, \qquad G_\nu = \eta(Q_{\max}(t-r_\nu))F.
\end{equation*}
Since $Q_{\max} \geq Q_{k_i}$, the support of the cutoff is contained in $I_{k_1,r_\nu} \cap I_{k_2,r_\nu}$. It follows that
\begin{equation*}
G_\nu = \eta(Q_{\max}(t-r_\nu))\partial_x T_a(\widetilde{u}_{r_\nu},\widetilde{v}_{r_\nu}),
\end{equation*}
so by Lemma \ref{lem:dyadic-bilinear}
\begin{equation*}
\left\|\frac{W_3\mathcal{F}G_\nu}{\tau - \omega + iQ_k}\right\|_{X_k}
\lesssim \delta^{\frac{1}{4}}\|a\|_\infty M^{-\frac{1}{2}}\mu^{\frac{5}{4}} U_{k_1}(r_\nu)V_{k_2}(r_\nu).
\end{equation*}
Let $\mathcal{A}$ be the set of $\nu$ for which the cutoff meets $I$. Then
\begin{equation*}
\frac{|\nu|}{Q_{\max}} = |r_\nu - t_0| \leq \frac{c_0}{Q_{\max}} + \frac{c_0}{Q_k}, \qquad \#\mathcal{A} \lesssim \mu^{-1}.
\end{equation*}
Using \eqref{eq:N-smooth-majorant} for each $G_\nu$ in $\mathbf 1_I F=\sum_{\nu\in\mathcal A}\mathbf 1_I G_\nu$ we obtain
\begin{equation*}
\|F\|_{k,t_0}\lesssim \sum_{\nu\in \mathcal{A}} \left\|\frac{W_3\mathcal{F}G_\nu}{\tau - \omega + iQ_k}\right\|_{X_k}
\lesssim \delta^{\frac{1}{4}}\|a\|_\infty M^{-\frac{1}{2}}\mu^{\frac{5}{4}}\sum_{\nu\in \mathcal{A}} U_{k_1}(r_\nu)V_{k_2}(r_\nu).
\end{equation*}
Take the two suprema in $r$ separately. Since $\mu^{5/4}\#\mathcal A\lesssim \mu^{1/4}$, this proves \eqref{eq:bilinear-remainder-kernel}. Thus the interpolation in \eqref{eq:bilinear-dual-weighted}, the sum in $J_3$ and the covering of $I$ give, respectively, the three factors in
\begin{equation*}
\mu^{\frac{21}{16}}\mu^{-\frac{1}{16}}\mu^{-1} = \mu^{\frac{1}{4}}.
\end{equation*}

Fix $k,t_0$ and let $u_{\leq k-4} = \sum_{0 \leq \ell \leq k-4} u_\ell$, $u_{\geq k-3} = u - u_{\leq k-4}$, and similarly for $v$, with an empty sum equal to zero. For two factors of indices at most $k-4$ we have $|m_1 + m_2| \leq 2^{k-2}$, so $P_k(u_{\leq k-4}v_{\leq k-4}) = 0$. Thus, writing $[P_k,f]g = P_k(fg) - fP_k g$, we get
\begin{equation}\label{eq:bilinear-paraproduct}
P_k(uv) = u_{\leq k-4}v_k + u_k v_{\leq k-4} + [P_k,u_{\leq k-4}]v + [P_k,v_{\leq k-4}]u + P_k(u_{\geq k-3}v_{\geq k-3}).
\end{equation}
We use \eqref{eq:bilinear-centered-block} for the first two products. For the other three terms we can afford to take separate suprema in \eqref{eq:bilinear-remainder-kernel}, since we shall gain $2^{-k/2}$.

Let $\ell \leq k-4$ and $m_1 \in \supp \chi_\ell$. Then $|m_1| \leq 2^{k-3}$ and if either $m_2$ or $m_1 + m_2$ belongs to $\supp \chi_k$ we have
\begin{equation*}
3\cdot 2^{k-3} \leq |m_2|,\ |m_1 + m_2| \leq 17\cdot 2^{k-3}.
\end{equation*}
In particular $m_2 \in \supp \chi_{k_2}$ requires $|k_2 - k| \leq 2$, and the frequency of the product lies in the enlarged annulus $2^{k-2} \leq |m_1 + m_2| \leq 2^{k+2}$. Taking the indicator of this annulus for $a$ in \eqref{eq:bilinear-centered-block}, and keeping $u$ as the first factor in both estimates, we get
\begin{equation*}
\begin{split}
\|\partial_x(u_\ell v_k)\|_{k,t_0} &\lesssim \delta^{\frac{1}{4}} 2^{-\frac{\ell}{2}} U_\ell(t_0)V_k(t_0), \\
\|\partial_x(u_k v_\ell)\|_{k,t_0} &\lesssim \delta^{\frac{1}{4}} 2^{-\frac{\ell}{2}} U_k(t_0)V_\ell(t_0).
\end{split}
\end{equation*}
By the Cauchy--Schwarz inequality $\sum_{\ell \leq k-4} 2^{-\ell/2} U_\ell(t_0) \leq \big(\sum_{\ell \geq 0} 2^{-\ell}\big)^{1/2} U$, and similarly for $V$. Hence
\begin{equation*}
\|\partial_x(u_{\leq k-4}v_k)\|_{k,t_0} + \|\partial_x(u_k v_{\leq k-4})\|_{k,t_0}
\lesssim \delta^{\frac{1}{4}}\big(UV_k(t_0) + U_k(t_0)V\big).
\end{equation*}

For $[P_k,u_\ell]v$, the symbol acting on $u_\ell,v$ can be taken to be
\begin{equation*}
a(\mathbf{k}_1,\mathbf{k}_2) = \mathbf{1}_{\supp \chi_\ell}(m_1)\big[\chi_k(m_1 + m_2) - \chi_k(m_2)\big].
\end{equation*}
The two cutoffs come from $P_k(u_\ell v)$ and $u_\ell P_k v$, respectively. Inserting the indicator does not change the operator on $u_\ell,v$ and gives by the mean value theorem
\begin{equation*}
\|a\|_\infty \leq \sup_{m_1 \in \supp \chi_\ell}|m_1|\,\|\chi_k'\|_\infty \lesssim 2^{\ell-k}.
\end{equation*}
Whenever either cutoff is nonzero and $m_1 \in \supp \chi_\ell$, the support calculation above puts $m_1 + m_2$ in the enlarged annulus and gives
\begin{equation*}
[P_k,u_\ell]v = \sum_{|k_2 - k| \leq 2} [P_k,u_\ell]v_{k_2}.
\end{equation*}
Here $M = 2^\ell$. By \eqref{eq:bilinear-remainder-kernel} and $\mu \leq 1$,
\begin{equation*}
\|\partial_x [P_k,u_\ell]v_{k_2}\|_{k,t_0}
\lesssim \delta^{\frac{1}{4}} 2^{\ell-k} 2^{-\frac{\ell}{2}}\mu^{\frac{1}{4}} \sup_r U_\ell(r)\sup_r V_{k_2}(r)
\lesssim \delta^{\frac{1}{4}} 2^{\ell-k} 2^{-\frac{\ell}{2}} UV.
\end{equation*}
Summing first in $k_2$ and then in $\ell$, we obtain
\begin{equation*}
\sum_{\ell \leq k-4}\|\partial_x [P_k,u_\ell]v\|_{k,t_0}
\lesssim \delta^{\frac{1}{4}} UV\,2^{-k}\sum_{\ell \leq k-4} 2^{\frac{\ell}{2}}
\lesssim \delta^{\frac{1}{4}} 2^{-\frac{k}{2}} UV.
\end{equation*}
For $[P_k,v_\ell]u$ we get the same bound using the symbol $\mathbf{1}_{\supp \chi_\ell}(m_2)[\chi_k(m_1 + m_2) - \chi_k(m_1)]$ on $u_{k_1},v_\ell$.

In the last term of \eqref{eq:bilinear-paraproduct} both $k_1,k_2 \geq k-3$. Apply \eqref{eq:bilinear-remainder-kernel} with $a(\mathbf{k}_1,\mathbf{k}_2) = \mathbf{1}_{\{m_1 + m_2 \neq 0\}}\chi_k(m_1 + m_2)$. The derivative annihilates the mode $m_1 + m_2 = 0$, so this gives $\partial_x P_k(u_{k_1}v_{k_2})$ also for $k = 0$. Since $M \geq 2^{k-3}$ and $\mu = 2^{k-h}$,
\begin{equation*}
\|\partial_x P_k(u_{k_1}v_{k_2})\|_{k,t_0} \lesssim \delta^{\frac{1}{4}} M^{-\frac{1}{2}}\mu^{\frac{1}{4}} UV
\lesssim \delta^{\frac{1}{4}} 2^{-\frac{k}{2}} 2^{-\frac{h-k}{4}} UV.
\end{equation*}
For fixed $h = \max(k_1,k_2,k)$ only a bounded number of pairs contribute. If $h \leq k+2$, both indices lie in $[k-3,k+2]$. If $h \geq k+3$, one of the indices is $h$ and the other factor has longitudinal frequency of magnitude at least $2^{h-1} - 2^{k+1} \geq 2^{h-2}$, so both indices lie in $[h-3,h]$. It follows that
\begin{equation*}
\|\partial_x P_k(u_{\geq k-3}v_{\geq k-3})\|_{k,t_0} \lesssim \delta^{\frac{1}{4}} 2^{-\frac{k}{2}} UV\sum_{h \geq k} 2^{-\frac{h-k}{4}} \lesssim \delta^{\frac{1}{4}} 2^{-\frac{k}{2}} UV.
\end{equation*}

Combining the estimates in \eqref{eq:bilinear-paraproduct} we obtain
\begin{equation}\label{eq:bilinear-common-estimate}
\|\partial_x P_k(uv)\|_{k,t_0} \lesssim \delta^{\frac{1}{4}}\big(UV_k(t_0) + U_k(t_0)V + 2^{-\frac{k}{2}} UV\big).
\end{equation}
Since the two terms without decay in $k$ have the same center $t_0$ for every $k$, we get
\begin{equation*}
\Big(\sum_{k \geq 0}\|\partial_x P_k(uv)\|_{k,t_0}^2\Big)^{\frac{1}{2}}
\lesssim \delta^{\frac{1}{4}}\Big(U\|(V_k(t_0))_k\|_{\ell^2} + V\|(U_k(t_0))_k\|_{\ell^2} + UV\Big(\sum_{k \geq 0} 2^{-k}\Big)^{\frac{1}{2}}\Big).
\end{equation*}
Taking the supremum in $t_0$ proves \eqref{eq:stability-bilinear-zero} and \eqref{eq:stability-bilinear-higher} for $\sigma = 1$.

It remains to prove \eqref{eq:stability-bilinear-higher} for integers $\sigma > 1$. In the weighted case
\begin{equation*}
2^{\sigma k}\|P_k f\|_{N_k(I_{k,t_0})} = 2^{(\sigma-1)k}\|P_k f\|_{k,t_0}, \qquad
\sup_r\Big(\sum_j [2^{(\sigma-1)j} U_j(r)]^2\Big)^{\frac{1}{2}} = \|u\|_{F^\sigma},
\end{equation*}
and similarly for $V_j$ and $v$. In \eqref{eq:bilinear-common-estimate} put $2^{(\sigma-1)k}$ on $v_k$ and $u_k$, respectively. Then
\begin{equation*}
\big\| (2^{(\sigma - 1)k}[UV_k(t_0) + U_k(t_0)V])_k \big \|_{\ell^2}\leq U\| v \|_{F^\sigma} + V\| u \|_{F^\sigma}.
\end{equation*}
In the commutators $|k-\max(k_1,k_2)|\leq 2$, and the last sum in \eqref{eq:bilinear-paraproduct} has $\min(k_1,k_2)\geq k-3$. In either case
\begin{equation*}
k\leq \max(k_1,k_2) + 3, \qquad 2^{(\sigma - 1)k}\leq 2^{3(\sigma - 1)}2^{(\sigma - 1) \max(k_1,k_2)}.
\end{equation*}
For $k_1 \geq k_2$ this gives
\begin{equation*}
2^{(\sigma - 1)k}\sup_r U_{k_1}(r)\sup_r V_{k_2}(r)
\lesssim_\sigma \sup_r \big(2^{(\sigma - 1)k_1} U_{k_1}(r) \big)\sup_r V_{k_2}(r)
\leq \| u \|_{F^\sigma}\| v \|_{F^1},
\end{equation*}
and for $k_2 > k_1$ we get the bound $C_\sigma\| u \|_{F^1}\| v \|_{F^\sigma}$. The sums in $\ell$ and $h$ above still give the factor $2^{-k/2}$. Taking the square sum in $k$ and then the supremum in $t_0$ proves
\begin{equation*}
\| \partial_x(uv) \|_{N^\sigma}\leq C_\sigma \delta^{\frac{1}{4}} \big(\| u \|_{F^1}\| v \|_{F^\sigma} + \| u \|_{F^\sigma}\| v \|_{F^1} \big). \qedhere
\end{equation*}
\end{proof}

\section{Short-time energy estimates}\label{sec:transport-energy}

For the difference $w$ in \eqref{eq:difference-equation} we have to estimate the space-time integral of $(\partial_x z)w^2$. Similar cubic integrals occur when we differentiate \eqref{eq:KP} and integrate by parts in $x$. Following Ionescu--Kenig--Tataru \cite{IKT} and Zhang \cite{Zhang}, we use the short-time norms to estimate these integrals.

In this section and the next we consider only classical solutions of zero $x$-mean, in particular the solutions $S_0^\infty(\cdot)\phi$, $\phi \in \mathcal{D}_0$, of Section \ref{sec:smooth-flow}. We write $h^I$ for the free extension in \eqref{eq:free-extension}.

\begin{proposition}\label{prop:transport-energy}
Let $\delta \in (0,1]$ and $I = [t_1,t_1 + T]$, $T > 0$. Let $u,b$ be real-valued functions of zero $x$-mean in $C^1(I;H^r(\T^2))$ for every $r \geq 0$. Suppose that
\begin{equation}\label{eq:transport-equation}
\partial_t b + \mathcal{L}b + \partial_x(ub) = 0.
\end{equation}
If $\|u^I\|_{F^1}$ and $\|b^I\|_{\overline{F}^0}$ are finite, then
\begin{equation}\label{eq:transport-energy-bound}
\|b\|_{L^\infty(I;L^2)}^2 \leq \|b(t_1)\|_{L^2}^2 + C\Big(\frac{T}{\delta} + \sqrt{\delta}\Big)\|u^I\|_{F^1}\|b^I\|_{\overline{F}^0}^2.
\end{equation}
Moreover, for every integer $\sigma \geq 2$ and every classical solution $u$ of \eqref{eq:KP} on $I$ with $\|u^I\|_{F^\sigma} < \infty$,
\begin{equation}\label{eq:smooth-higher-energy}
\|u\|_{L^\infty(I;\mathbf E^\sigma)}^2 \leq C_\sigma\|u(t_1)\|_{\mathbf E^\sigma}^2 + C_\sigma\Big(\frac{T}{\delta} + \sqrt{\delta}\Big)\|u^I\|_{F^1}\|u^I\|_{F^\sigma}^2.
\end{equation}
The constants are independent of $\delta$, $t_1$, $T$ and the functions.
\end{proposition}

\subsection{The trilinear integral}

Recall that $\Gamma^3_0$ consists of the triples $\mathbf{k}_1 + \mathbf{k}_2 + \mathbf{k}_3 = 0$, $\mathbf{k}_i \in \Gamma$. We allow a bounded multiplier $a$ on these triples in order to place the two $F^\sigma$ norms in \eqref{eq:smooth-higher-energy} on the factors with the two largest $|m_i|$.

\begin{lemma}\label{lem:integrated-trilinear}
Let $u_1,u_2,u_3 \in C(\R;H^2(\T^2))$ be trajectories with finite $\overline{F}^0$ norms, and let $a$ be a complex-valued function on $\Gamma^3_0$ with $|a| \leq 1$. For every $t \geq 0$,
\begin{equation}\label{eq:integrated-trilinear}
\Big|\int_0^t \sum_{\Gamma^3_0} a(\mathbf{k}_1,\mathbf{k}_2,\mathbf{k}_3)\prod_{i=1}^3 \widehat{u}_i(s,\mathbf{k}_i)\,ds\Big| \leq C\Big(\frac{t}{\delta} + \sqrt{\delta}\Big)\prod_{i=1}^3 \|u_i\|_{\overline{F}^0}.
\end{equation}
\end{lemma}

\begin{proof}
Suppose $t > 0$. We expand $u_i = \sum_{k \geq 0} P_k u_i$ in \eqref{eq:integrated-trilinear}. We may integrate the series termwise and it depends continuously on $s$. Indeed, $\sum_k|\chi_k(m)|\lesssim 1$ and at fixed $s$
\begin{equation*}
\sum_{\Gamma^3_0} \prod_{i=1}^3 |\widehat u_i(s,\mathbf{k}_i)| \leq \| u_1(s) \|_{L^2}\| u_2(s) \|_{L^2}\| \widehat u_3(s) \|_{\ell^1} \lesssim \prod_{i=1}^3 \| u_i(s) \|_{H^2}.
\end{equation*}
Here we used Cauchy--Schwarz twice and $\sum_{\mathbf k}\langle \mathbf k\rangle^{-4}<\infty$.

Order the terms by the position of the first occurrence of $\min(k_1,k_2,k_3)$. Permute the functions and the arguments of $a$ together so that the third factor has this minimum index $\ell$. Thus $\ell \leq k_1,k_2$, with strict inequality for each index preceding $\ell$ in the original order. For fixed $k_1,k_2$ we have $0 \leq \ell \leq \ell_* = \ell_*(k_1,k_2) \leq \min(k_1,k_2)$, with $\ell_* = -1$ for an empty sum. Put
\begin{equation*}
G_{k_1,k_2}(s) = \sum_{\Gamma^3_0} a(\mathbf{k}_1,\mathbf{k}_2,\mathbf{k}_3)\widehat{P_{k_1}u_1}(s,\mathbf{k}_1)\widehat{P_{k_2}u_2}(s,\mathbf{k}_2)\sum_{\ell=0}^{\ell_*} \widehat{P_\ell u_3}(s,\mathbf{k}_3).
\end{equation*}
If $k_1 \geq k_2$, a nonzero summand requires
\begin{equation*}
2^{k_1-1} \leq |m_1| \leq |m_2| + |m_3| \leq 2^{k_2+1} + 2^{\ell+1} \leq 2^{k_2+2}.
\end{equation*}
By symmetry $G_{k_1,k_2} = 0$ if $|k_1 - k_2| > 3$. We estimate $\big|\sum_{|k_1-k_2| \leq 3}\int_0^t G_{k_1,k_2}(s)\,ds\big|$.

For $c \in \R$ set
\begin{equation*}
A_{i,k}(c) = \|P_k u_i\|_{\overline{F}_k(I_{k,c})}, \qquad B_{k_1,k_2}(c) = A_{1,k_1}(c) A_{2,k_2}(c)\Big(\sum_{\ell \geq 0} A_{3,\ell}(c)^2\Big)^{\frac{1}{2}}.
\end{equation*}
These functions are measurable, since by \eqref{eq:free-extension} the localized Fourier transforms in \eqref{eq:stability-restriction} are continuous in $(c,\tau)$ at each spatial frequency. By \eqref{eq:stability-barFN}, $\|u_i\|_{\overline{F}^0} = \sup_{c \in \R}\big(\sum_{k \geq 0} A_{i,k}(c)^2\big)^{1/2}$. Hence, applying the Cauchy--Schwarz inequality for each of the seven values of $k_1 - k_2$, we have
\begin{equation}\label{eq:energy-high-frequency-sum}
\sum_{|k_1-k_2| \leq 3} B_{k_1,k_2}(c) \leq 7\prod_{i=1}^3 \Big(\sum_{k \geq 0} A_{i,k}(c)^2\Big)^{\frac{1}{2}} \leq 7\prod_{i=1}^3 \|u_i\|_{\overline{F}^0}.
\end{equation}
Here we need the same $c$ for all pairs. Taking the supremum in $c$ separately for each frequency would require a bound on $\sum_k \sup_c A_{i,k}(c)^2$.

Fix $k_1,k_2$ with $|k_1 - k_2| \leq 3$ and put $H = 2^{\max(k_1,k_2)}$. We first show that for $c \in \R$, $R \geq H/\delta$ and $\psi \in C^\infty_c((-2,2))$,
\begin{equation}\label{eq:energy-interior-localized}
\mathcal{I} = \int_{\R} \psi(R(s-c))G_{k_1,k_2}(s)\,ds, \qquad
|\mathcal{I}| \leq C_\psi \min\Big\{\frac{1}{H},\Big(\frac{H}{R}\Big)^{\frac{1}{2}}\Big\} B_{k_1,k_2}(c).
\end{equation}
Choose $\widetilde{\psi} \in C^\infty_c((-3,3))$ equal to one on $[-2,2]$ and let
\begin{equation*}
\begin{split}
w_1(s) &= \psi(R(s-c))P_{k_1}u_1(s), \qquad w_2(s) = \widetilde{\psi}(R(s-c))P_{k_2}u_2(s), \\
w_3(s) &= \sum_{\ell=0}^{\ell_*} w_{3,\ell}(s), \qquad w_{3,\ell}(s) = \widetilde{\psi}(R(s-c))P_\ell u_3(s).
\end{split}
\end{equation*}
Since $\psi\widetilde{\psi}^2 = \psi$, the integrand in $\mathcal{I}$ is $\sum_{\Gamma^3_0} a(\mathbf{k}_1,\mathbf{k}_2,\mathbf{k}_3)\prod_{i=1}^3 \widehat{w}_i(s,\mathbf{k}_i)$. For every $k$ occurring in the three factors, $R \geq H/\delta \geq Q_k$. Thus both cutoffs are supported in $[c-3/R,c+3/R] \subset I_{k,c}$, since $c_0=3$. By \eqref{eq:X-dyadic} and \eqref{eq:restriction-localization} with $p$ omitted and $r=t_0=c$,
\begin{equation*}
\|\mathcal{F}w_i\|_{X(R)} \lesssim_\psi A_{i, k_i}(c) \quad (i=1, 2), \qquad \|\mathcal{F}w_{3, \ell}\|_{X(R)} \lesssim A_{3, \ell}(c).
\end{equation*}
For fixed $m$, $\chi_\ell(m)$ is nonzero for only a bounded number of indices $\ell$. Taking the weighted $L^2$ norm in \eqref{eq:stability-X} gives
\begin{equation*}
\|\mathcal{F}w_3\|_{X(R)}^2 \lesssim \sum_{\ell=0}^{\ell_*}\|\mathcal{F}w_{3, \ell}\|_{X(R)}^2 \lesssim \sum_{\ell \geq 0} A_{3, \ell}(c)^2.
\end{equation*}
We can now sum in modulation for $w_3$ with all the low frequencies together. For $J = 2^j R$, $j \geq 0$, let $f_{i,J} = |\Delta_J^{(R)}\mathcal{F}w_i|$, $i = 1,2,3$. By \eqref{eq:modulation-summation},
\begin{equation}\label{eq:transport-common-center-norms}
\begin{split}
\sum_{J \geq R} \sqrt{J}\,\|f_{i,J}\|_2 &\lesssim_\psi A_{i,k_i}(c) \qquad (i = 1,2), \\
\sum_{J \geq R} \sqrt{J}\,\|f_{3,J}\|_2 &\lesssim \Big(\sum_{\ell \geq 0} A_{3,\ell}(c)^2\Big)^{\frac{1}{2}}.
\end{split}
\end{equation}

For each $\mathbf{k} \in \Gamma$ the change of variables $\lambda = (\tau - \omega(\mathbf{k}))/R$ and the Cauchy--Schwarz inequality give
\begin{equation*}
\|\mathcal{F}w_i(\mathbf{k},\cdot)\|_{L^1_\tau} \leq \|\langle\lambda\rangle^{-\frac{1}{2}-\varepsilon}\|_{L^2_\lambda}\|\mathcal{F}w_i\|_{X(R)}.
\end{equation*}
We invert the time Fourier transforms of the first two factors in $\mathcal{I}$ for each triple in $\Gamma^3_0$. Since $\widehat{w}_3(\cdot,\mathbf{k}_3)$ is continuous with compact support, Fubini's theorem gives $\mathcal{F}w_3(\mathbf{k}_3,-\tau_1-\tau_2)$ upon integration in $s$. Taking absolute values, using $|a| \leq 1$ and summing the modulation partition by Tonelli's theorem, we obtain
\begin{equation*}
|\mathcal{I}| \leq \frac{1}{(2\pi)^2}\Lambda(|\mathcal{F}w_1|,|\mathcal{F}w_2|,|\mathcal{F}w_3|) \leq \frac{1}{(2\pi)^2}\sum_{J_1,J_2,J_3 \geq R}\Lambda(f_{1,J_1},f_{2,J_2},f_{3,J_3}).
\end{equation*}
For $i = 1,2$ we have $H/8 \leq 2^{k_i} \leq H$. Thus on the supports of $f_{i,J_i}$, $i = 1,2,3$,
\begin{equation*}
\frac{H}{16} \leq |m_1|,|m_2| \leq 2H, \qquad 1 \leq |m_3| \leq 2^{\ell_*+1} \leq 2H, \qquad |\tau_i - \omega(\mathbf{k}_i)| \leq 2J_i.
\end{equation*}
Since $J_i\geq R\geq H/\delta\geq H$, we may apply Lemma \ref{lem:low-frequency-trilinear} with $\kappa = 16$ to the whole sum defining $w_3$. By \eqref{eq:all-modulation-trilinear},
\begin{equation*}
\Lambda(f_{1,J_1},f_{2,J_2},f_{3,J_3})\lesssim
\min\Big\{\frac{1}{H},\Big(\frac{H}{J_{\max}}\Big)^{\frac{1}{2}}\Big\}\prod_{i=1}^3 \big(\sqrt{J_i}\,\|f_{i,J_i}\|_2\big).
\end{equation*}
Using $J_{\max} \geq R$ and \eqref{eq:transport-common-center-norms}, we get
\begin{equation*}
\begin{split}
|\mathcal{I}| &\lesssim \min\Big\{\frac{1}{H},\Big(\frac{H}{R}\Big)^{\frac{1}{2}}\Big\}\sum_{J_1,J_2,J_3 \geq R} \prod_{i=1}^3 \big(\sqrt{J_i}\,\|f_{i,J_i}\|_2\big) \\
&= \min\Big\{\frac{1}{H},\Big(\frac{H}{R}\Big)^{\frac{1}{2}}\Big\}\prod_{i=1}^3 \Big(\sum_{J_i \geq R} \sqrt{J_i}\,\|f_{i,J_i}\|_2\Big) \\
&\lesssim_\psi \min\Big\{\frac{1}{H},\Big(\frac{H}{R}\Big)^{\frac{1}{2}}\Big\}B_{k_1,k_2}(c),
\end{split}
\end{equation*}
which proves \eqref{eq:energy-interior-localized}.

A partition of $[0,t]$ into intervals of length $\delta/H$ would give different centers for different $H$. To sum in $k_1,k_2$ at fixed $c$ as in \eqref{eq:energy-high-frequency-sum}, we integrate the cutoff in \eqref{eq:energy-interior-localized} over the same range $0 \leq c \leq t$ for every pair. This gives a smooth approximation to $\mathbf{1}_{[0,t]}$ at scale $\delta/H$.

Let $0 \leq \gamma \in C^\infty_c((-1,1))$, $\int_{\R} \gamma = 1$, and $\Phi(\theta) = \int_{-\infty}^{\theta} \gamma(v)\,dv$. For $Q > 0$, putting $v = Q(s-c)$ gives
\begin{equation}\label{eq:transport-continuous-partition}
S_Q(s) = \Phi(Qs) - \Phi(Q(s-t)) = \int_{Q(s-t)}^{Qs} \gamma(v)\,dv = Q\int_0^t \gamma(Q(s-c))\,dc.
\end{equation}
Since $\Phi = 0$ on $(-\infty,-1]$ and $\Phi = 1$ on $[1,\infty)$,
\begin{equation*}
0 \leq S_Q \leq 1, \qquad \supp S_Q \subset \Big[-\frac{1}{Q},t + \frac{1}{Q}\Big], \qquad S_Q(s) \longrightarrow \mathbf{1}_{[0,t]}(s) \quad (Q \to \infty,\ s \neq 0,t).
\end{equation*}
To recover the two jumps of $\mathbf{1}_{[0,t]}$ put $\beta(\theta) = \Phi(2\theta) - \Phi(\theta)$. Then $\beta \in C^\infty_c((-1,1))$ and
\begin{equation*}
\begin{split}
S_{2Q}(s) - S_Q(s) &= \beta(Qs) - \beta(Q(s-t)), \\
S_{2^n Q}(s) &= S_Q(s) + \sum_{j=0}^{n-1}\big[\beta(2^j Qs) - \beta(2^j Q(s-t))\big].
\end{split}
\end{equation*}
Letting $n \to \infty$ and using \eqref{eq:transport-continuous-partition} we get, for $s \neq 0,t$,
\begin{equation}\label{eq:sharp-interval-decomposition}
\mathbf{1}_{[0,t]}(s) = Q\int_0^t \gamma(Q(s-c))\,dc + \sum_{j \geq 0}\big[\beta(2^j Qs) - \beta(2^j Q(s-t))\big].
\end{equation}
This holds also for $t < 2/Q$. Since $G_{k_1,k_2}$ is continuous and $|S_{2^n Q} G_{k_1,k_2}| \leq \mathbf{1}_{[-1/Q,t+1/Q]}|G_{k_1,k_2}|$, dominated convergence allows us to integrate against $G_{k_1,k_2}$.

Take $Q = H/\delta$. For the interior term in \eqref{eq:sharp-interval-decomposition} we use Fubini's theorem and \eqref{eq:energy-interior-localized} with $\psi = \gamma$, $R = Q$. For the integral over the centers use the bound $1/H$ in \eqref{eq:all-modulation-trilinear},
\begin{equation*}
\Big|Q\int_0^t\int_{\R} \gamma(Q(s-c))G_{k_1, k_2}(s)\,ds\,dc\Big| \lesssim \frac{Q}{H}\int_0^t B_{k_1, k_2}(c)\,dc=\frac{1}{\delta}\int_0^t B_{k_1, k_2}(c)\,dc.
\end{equation*}
At $c\in\{0, t\}$ apply \eqref{eq:energy-interior-localized} with $\psi=\beta$, $R=2^j Q$. Since $J_{\max}\geq R$, the second estimate of \eqref{eq:all-modulation-trilinear} gives
\begin{equation*}
\Big|\int_{\R} \beta(2^j Q(s-c))G_{k_1, k_2}(s)\,ds\Big| \lesssim \Big(\frac{H}{2^j Q}\Big)^{\frac{1}{2}} B_{k_1, k_2}(c)=2^{-\frac{j}{2}}\sqrt{\delta}\, B_{k_1, k_2}(c).
\end{equation*}
Summing the geometric series $\sum_{j\geq 0}2^{-j/2}$ we obtain
\begin{equation*}
\Big|\int_0^t G_{k_1, k_2}(s)\,ds\Big| \lesssim \frac{1}{\delta}\int_0^t B_{k_1, k_2}(c)\,dc+\sqrt{\delta}\big[B_{k_1, k_2}(0)+B_{k_1, k_2}(t)\big].
\end{equation*}
All the $B_{k_1, k_2}$ are nonnegative. By Tonelli and \eqref{eq:energy-high-frequency-sum} for every $0\leq c\leq t$, in particular at $c=0, t$,
\begin{equation*}
\begin{split}
\Big|\sum_{|k_1-k_2| \leq 3}\int_0^t G_{k_1, k_2}(s)\,ds\Big| &\lesssim \frac{1}{\delta}\int_0^t \sum_{|k_1-k_2| \leq 3} B_{k_1, k_2}(c)\,dc \\
&\quad+\sqrt{\delta}\sum_{|k_1-k_2| \leq 3}\big[B_{k_1, k_2}(0)+B_{k_1, k_2}(t)\big] \\
&\lesssim \Big(\frac{t}{\delta}+\sqrt{\delta}\Big)\prod_{i=1}^3 \|u_i\|_{\overline F^0}.
\end{split}
\end{equation*}
Summing these bounds over the three choices for the position of the first minimum proves \eqref{eq:integrated-trilinear}.
\end{proof}

\subsection{Energy estimates for differences and higher derivatives}\label{sec:higher-derivatives}

\begin{proof}[Proof of Proposition \ref{prop:transport-energy}]
Write $\widetilde u(s)=u(t_1+s)$, $\widetilde b(s)=b(t_1+s)$. To reduce to $t_1=0$ we use \eqref{eq:free-extension} and the time translation formula for compactly supported $h\in L^2(\R\times\T^2)$,
\begin{equation*}
\widetilde{u}^{[0, T]}(s)=u^I(s+t_1), \quad \mathcal{F}[h(\cdot+t_1)](\mathbf{k}, \tau)=e^{it_1\tau}\mathcal{F}h(\mathbf{k}, \tau).
\end{equation*}
Since $I_{k,t_0} + t_1 = I_{k,t_0+t_1}$ and the phase preserves the $X_k$ norm, \eqref{eq:stability-restriction} and \eqref{eq:stability-FN} give
\begin{equation*}
\|P_k \widetilde{u}^{[0,T]}\|_{F_k(I_{k,t_0})} = \|P_k u^I\|_{F_k(I_{k,t_0+t_1})}, \qquad \|\widetilde{u}^{[0,T]}\|_{F^\sigma} = \|u^I\|_{F^\sigma},
\end{equation*}
where in the second identity we sum the weighted squares and take the supremum in $t_0$. The same argument applies to $b$ in \eqref{eq:stability-barFN}. We drop the tildes and let $I = [0,T]$.

For integers $d \geq 1$ let $|D_x|^d$ denote the multiplier with symbol $|m|^d$ on $\Gamma$. For the functions $h$ below we have
\begin{equation}\label{eq:energy-weighted-function}
\big\||D_x|^d p(D)h\big\|_{\overline{F}^0} \leq 2^d \|h\|_{F^d}.
\end{equation}
In fact, the multiplier with symbol $|m|^d p(m,n)$ commutes with $P_k$, free extension and multiplication by time cutoffs. Since $|m| \leq 2^{k+1}$ on $\supp \chi_k$,
\begin{equation*}
\|P_k |D_x|^d p(D)h\|_{\overline{F}_k(I_{k,t_0})} \leq 2^d 2^{dk}\|P_k h\|_{F_k(I_{k,t_0})}.
\end{equation*}
Taking the $\ell^2_k$ norm and then the supremum in $t_0$ proves \eqref{eq:energy-weighted-function}. In particular, as $p \geq 1$,
\begin{equation*}
\|\partial_x h\|_{\overline{F}^0} \leq \big\||D_x|p(D)h\big\|_{\overline{F}^0} \leq 2\|h\|_{F^1}.
\end{equation*}

To prove \eqref{eq:transport-energy-bound} we multiply \eqref{eq:transport-equation} by $2b$. Skew-adjointness of $\mathcal{L}$ and integration by parts in $x$ give
\begin{equation}\label{eq:transport-full-energy-identity}
\frac{d}{dt}\|b(t)\|_{L^2}^2 = -2\int_{\T^2} b\,\partial_x(ub)\,d\mu = -\int_{\T^2} (\partial_x u)b^2\,d\mu.
\end{equation}
Integrating \eqref{eq:transport-full-energy-identity} from $0$ to $t$, $0 \leq t \leq T$, we get
\begin{equation*}
\|b(t)\|_{L^2}^2 \leq \|b(0)\|_{L^2}^2 + \Big|\int_0^t \int_{\T^2} (\partial_x u)b^2\,d\mu\,ds\Big|.
\end{equation*}
On $[0,t]$ we have $u^I = u$, $b^I = b$, so
\begin{equation*}
\begin{split}
\int_0^t \int_{\T^2} (\partial_x u)b^2\,d\mu\,ds &= \int_0^t \int_{\T^2} (\partial_x u^I)(b^I)^2\,d\mu\,ds \\
&= \int_0^t \sum_{\Gamma^3_0} \widehat{\partial_x u^I}(s,\mathbf{k}_1)\widehat{b^I}(s,\mathbf{k}_2)\widehat{b^I}(s,\mathbf{k}_3)\,ds.
\end{split}
\end{equation*}
The free group is strongly continuous on every $H^r$ and preserves its norm. Hence $\partial_x u^I,b^I \in C(\R;H^2)$ are trajectories with finite $\overline{F}^0$ norms by the hypotheses and \eqref{eq:energy-weighted-function}. Lemma \ref{lem:integrated-trilinear} with $a = 1$ gives
\begin{equation*}
\Big|\int_0^t \int_{\T^2} (\partial_x u)b^2\,d\mu\,ds\Big| \leq C\Big(\frac{t}{\delta} + \sqrt{\delta}\Big)\|\partial_x u^I\|_{\overline{F}^0}\|b^I\|_{\overline{F}^0}^2.
\end{equation*}
Using $\|\partial_x u^I\|_{\overline{F}^0} \leq 2\|u^I\|_{F^1}$ and taking the supremum over $t \in [0,T]$ proves \eqref{eq:transport-energy-bound}.

For \eqref{eq:smooth-higher-energy} let $u$ be a classical solution on $I$ and fix an integer $\sigma \geq 2$. Since $u$ has zero $x$-mean and $|m| \geq 1$ on $\Gamma$, by \eqref{eq:energy-weight} and \eqref{eq:Enorm},
\begin{equation*}
\begin{split}
\|u\|_{\mathbf E^\sigma}^2 &= \sum_{(m,n) \in \Gamma} (1+|m|)^{2\sigma} p(m,n)^2|\widehat{u}(m,n)|^2, \\
(1+|m|)^\sigma p(m,n) &= (1+|m|)^\sigma + \frac{(1+|m|)^{\sigma-1}}{|m|}|n| \sim_\sigma |m|^\sigma + |m|^{\sigma-2}|n|.
\end{split}
\end{equation*}
Squaring and applying Plancherel's identity gives
\begin{equation}\label{eq:higher-energy-equivalence}
\|u\|_{\mathbf E^\sigma}^2 \sim_\sigma \|\partial_x^\sigma u\|_{L^2}^2 + \|\partial_x^{\sigma-2}\partial_y u\|_{L^2}^2.
\end{equation}

For $\alpha = (\sigma,0)$ or $(\sigma-2,1)$ write $D^\alpha = \partial_x^{\alpha_x}\partial_y^{\alpha_y}$. The only term with $\partial_x D^\alpha u$ in the Leibniz formula is the first one in
\begin{equation*}
D^\alpha(u\partial_x u) = u\,\partial_x D^\alpha u + \sum_{\substack{\beta \leq \alpha \\ |\beta| > 0}} \binom{\alpha}{\beta}(D^\beta u)(\partial_x D^{\alpha-\beta}u).
\end{equation*}
Here $\beta \leq \alpha$ means componentwise, $|\beta| = \beta_x + \beta_y$ and $\binom{\alpha}{\beta} = \binom{\alpha_x}{\beta_x}\binom{\alpha_y}{\beta_y}$. We apply $D^\alpha$ to \eqref{eq:KP} and multiply by $2D^\alpha u$. By skew-adjointness of $\mathcal{L}$ and integration by parts in $-2\int_{\T^2} u(D^\alpha u)\partial_x D^\alpha u\,d\mu$ we obtain
\begin{equation}\label{eq:higher-quadratic-energy-identity}
\begin{split}
\frac{d}{dt}\|D^\alpha u\|_{L^2}^2 &= \int_{\T^2} (\partial_x u)(D^\alpha u)^2\,d\mu \\
&\quad - 2\sum_{\substack{\beta \leq \alpha \\ |\beta| > 0}} \binom{\alpha}{\beta}\int_{\T^2} (D^\alpha u)(D^\beta u)(\partial_x D^{\alpha-\beta}u)\,d\mu.
\end{split}
\end{equation}

We count $\partial_x$ as one derivative and $\partial_y$ as two. The three orders in the first integral are $(1,\sigma,\sigma)$ and in each term of the sum they are $(\sigma,d,\sigma + 1 - d)$ with $d = \beta_x + 2\beta_y$. As $\beta \leq \alpha$ and $\beta \neq 0$, we have $1 \leq d \leq \sigma$. In particular, after integration by parts the orders $d_i$ in every integral satisfy
\begin{equation*}
1 \leq d_i \leq \sigma, \quad d_1 + d_2 + d_3 = 2\sigma + 1.
\end{equation*}
Each factor has at most one $y$ derivative. Writing $p_i = p(m_i, n_i)$, we have $p_i\geq 1$ and $|n_i|=|m_i|(1+|m_i|)(p_i - 1)\leq 2|m_i|^2 p_i$, so the two possible symbols are bounded by
\begin{equation*}
|m_i|^{d_i} \leq 2|m_i|^{d_i}p_i, \quad |m_i|^{d_i-2}|n_i| \leq 2|m_i|^{d_i}p_i.
\end{equation*}
Let $\Theta$ be the product of the three derivative symbols, excluding the Leibniz coefficient. Each spatial integral at time $s$ in \eqref{eq:higher-quadratic-energy-identity} has the form
\begin{equation*}
\sum_{\Gamma^3_0} \Theta(\mathbf{k}_1, \mathbf{k}_2, \mathbf{k}_3)\prod_{i=1}^3 \widehat{u}(s, \mathbf{k}_i), \quad |\Theta| \leq 8\prod_{i=1}^3 \big(|m_i|^{d_i}p_i\big).
\end{equation*}

Partition $\Gamma^3_0$ into the sets $\mathcal T_i$ where $i$ is the first index attaining $\min_j |m_j|$. On $\mathcal T_3$ we need orders $\sigma, \sigma, 1$ to use two $F^\sigma$ norms and one $F^1$ norm. As $|m_3|\leq\min(|m_1|,|m_2|)$, we may move the remaining $d_3-1$ powers to the other two factors. Indeed,
\begin{equation*}
\begin{split}
d_3 - 1 &= (\sigma - d_1) + (\sigma - d_2), \\
|m_3|^{d_3} &= |m_3|\,|m_3|^{\sigma-d_1}|m_3|^{\sigma-d_2} \leq |m_3|\,|m_1|^{\sigma-d_1}|m_2|^{\sigma-d_2},
\end{split}
\end{equation*}
since both exponents $\sigma - d_1,\sigma - d_2$ are nonnegative. It follows that
\begin{equation}\label{eq:higher-energy-symbol-bound}
|\Theta| \leq 8|m_1|^\sigma |m_2|^\sigma |m_3|p_1p_2p_3 \qquad \text{on } \mathcal{T}_3.
\end{equation}
Set
\begin{equation*}
a(\mathbf{k}_1,\mathbf{k}_2,\mathbf{k}_3) = \mathbf{1}_{\mathcal{T}_3}\frac{\Theta(\mathbf{k}_1,\mathbf{k}_2,\mathbf{k}_3)}{8|m_1|^\sigma |m_2|^\sigma |m_3|p_1p_2p_3}, \qquad (\mathbf{k}_1,\mathbf{k}_2,\mathbf{k}_3) \in \Gamma^3_0.
\end{equation*}
The denominator is positive and $|a| \leq 1$ by \eqref{eq:higher-energy-symbol-bound}. With
\begin{equation*}
u_1 = u_2 = |D_x|^\sigma p(D)u^I, \qquad u_3 = |D_x|p(D)u^I,
\end{equation*}
we have for $0 \leq s \leq t \leq T$,
\begin{equation*}
\mathbf{1}_{\mathcal{T}_3}\Theta\prod_{i=1}^3 \widehat{u}(s,\mathbf{k}_i) = 8a\prod_{i=1}^3 \widehat{u}_i(s,\mathbf{k}_i).
\end{equation*}
By \eqref{eq:free-extension} we have $u^I \in C(\R;H^r)$ for every $r \geq 0$, and for $d = 1,\sigma$,
\begin{equation*}
\begin{split}
|m|^d p(m,n) &= |m|^d + \frac{|m|^{d-1}|n|}{1+|m|} \leq 2\langle\mathbf{k}\rangle^d, \\
\big\||D_x|^d p(D)u^I(s)\big\|_{H^2} &\leq 2\|u^I(s)\|_{H^{d+2}}.
\end{split}
\end{equation*}
Hence $u_1,u_2,u_3$ are trajectories in $C(\R;H^2)$. Their $\overline{F}^0$ norms are finite by \eqref{eq:energy-weighted-function} and $\|u^I\|_{F^1} \leq \|u^I\|_{F^\sigma}$. In particular, by Lemma~\ref{lem:integrated-trilinear},
\begin{equation*}
\begin{split}
\Big|\int_0^t\sum_{\mathcal T_3}\Theta\prod_{i=1}^3\widehat u(s,\mathbf k_i)\,ds\Big|
&\leq 8C\Big( \frac{t}{\delta} + \sqrt{\delta} \Big)
\big\||D_x|p(D)u^I\big\|_{\overline F^0}
\big\||D_x|^\sigma p(D)u^I\big\|_{\overline F^0}^2\\
&\lesssim_\sigma\Big( \frac{T}{\delta} + \sqrt{\delta} \Big)\|u^I\|_{F^1}\|u^I\|_{F^\sigma}^2
\end{split}
\end{equation*}
by \eqref{eq:energy-weighted-function}. Since $\mathcal T_1,\mathcal T_2$ give the same bound after permutation, we can sum over the three choices for the position of the minimum and over the finitely many Leibniz terms in \eqref{eq:higher-quadratic-energy-identity} and integrate on $[0,t]$. Thus for $\alpha=(\sigma,0)$ or $(\sigma - 2,1)$,
\begin{equation}\label{eq:derivative-increment}
\| D^\alpha u(t) \|_{L^2}^2 \leq \| D^\alpha u(0) \|_{L^2}^2+C_\sigma\Big( \frac{T}{\delta}+\sqrt{\delta} \Big) \| u^I \|_{F^1} \| u^I \|_{F^\sigma}^2.
\end{equation}
We shall need \eqref{eq:derivative-increment} in Section~\ref{sec:persistence} before replacing this last sum by the square of an equivalent norm, since the coefficient at $t=0$ must be one. For \eqref{eq:smooth-higher-energy} add the inequalities, use \eqref{eq:higher-energy-equivalence} at both times, take the supremum for $0\leq t\leq T$ and translate back to $I$.
\end{proof}

\section{A priori estimates and stability for classical solutions}\label{sec:smooth-stability}

For $t=|I|=\delta^{3/2}$ the interior term $t/\delta$ in \eqref{eq:integrated-trilinear} equals the endpoint term $\sqrt{\delta}$. For Proposition \ref{prop:classical-bounds} we can fix $\delta$ and iterate on intervals of length at most $\delta^{3/2}$. To apply \eqref{eq:derivative-increment} in Section \ref{sec:persistence} we need uniform bounds as $\delta=|I|^{2/3}$ tends to zero.

\begin{proposition}\label{prop:smooth-stability}
For every $R>0$ and every integer $\sigma \geq 2$ there exist $\delta_0 \in (0, 1]$ and $C \geq 1$, depending only on $R$ and $\sigma$, with the following property. For any $0<\delta \leq \delta_0$ define the short-time norms with this $\delta$ and set $T_0=\delta^{3/2}$. On $I = [t_1,t_2]$, $0 < t_2 - t_1 \leq T_0$, let $u_1,u_2$ be classical solutions of \eqref{eq:KP} with zero $x$-mean and $\sup_{t \in I}\|u_i(t)\|_{\mathbf E^1} \leq R$ for $i = 1,2$. Then
\begin{equation}\label{eq:closure-persistence-v2}
\|u_1^I\|_{F^\sigma} + \|u_1\|_{L^\infty(I;\mathbf E^\sigma)} \leq C\|u_1(t_1)\|_{\mathbf E^\sigma},
\end{equation}
and for $w = u_1 - u_2$ we have
\begin{equation}\label{eq:closure-difference-v2}
\|w^I\|_{\overline{F}^0} + \|w\|_{L^\infty(I;L^2)} \leq C\|w(t_1)\|_{L^2}.
\end{equation}
\end{proposition}

\begin{proof}
Let $\sigma' \in \{1,\sigma\}$. For any bounded interval $I'$ and any two trajectories $u,v$, \eqref{eq:stability-interval-N} and Proposition \ref{prop:stability-bilinear} give
\begin{equation}\label{eq:smooth-bilinear-cutoff}
\begin{split}
\|\mathbf{1}_{I'}\partial_x(uv)\|_{N^{\sigma'}} &\leq A\delta^{\frac{1}{4}}\big(\|u\|_{F^1}\|v\|_{F^{\sigma'}} + \|u\|_{F^{\sigma'}}\|v\|_{F^1}\big), \\
\|\mathbf{1}_{I'}\partial_x(uv)\|_{\overline{N}^0} &\leq A\delta^{\frac{1}{4}}\|u\|_{F^1}\|v\|_{\overline{F}^0}.
\end{split}
\end{equation}
In \eqref{eq:stability-linear} for both exponents, \eqref{eq:transport-energy-bound}, \eqref{eq:smooth-higher-energy} and \eqref{eq:smooth-bilinear-cutoff} we may take the same constant $A = A(\sigma) \geq 1$, independent of $R$, $\delta$, the intervals and the solutions. Fix
\begin{equation*}
0 < \delta \leq \delta_0 = \min\{1,(8A^3 R)^{-4},(32A^4 R)^{-2}\}, \qquad T_0 = \delta^{\frac{3}{2}},
\end{equation*}
so that
\begin{equation}\label{eq:smooth-delta-choice}
8A^3 R\delta^{\frac{1}{4}} \leq 1, \qquad 32A^4 R\sqrt{\delta} \leq 1.
\end{equation}

Let $u$ be either $u_1$ or $u_2$. We first estimate $\|u^I\|_{F^1}$ by varying the right endpoint of $I$, keeping $\delta$ fixed. For $0 \leq r \leq t_2 - t_1$ let $u^{(r)} = u^{[t_1,t_1+r]}$ be the free extension in \eqref{eq:free-extension}. Thus $u^{(r)} = u$ on $[t_1,t_1+r]$ and, writing $U(t) = e^{it\omega(D)}$,
\begin{equation*}
u^{(r)}(t) = U(t-t_1)u(t_1) \quad (t < t_1), \qquad u^{(r)}(t) = U(t-t_1-r)u(t_1+r) \quad (t > t_1+r).
\end{equation*}
In particular $u^{(0)}(t) = U(t-t_1)u(t_1)$ and $u^{(t_2-t_1)} = u^I$. Multiplying $u$ by $\mathbf{1}_{[t_1,t_1+r]}$ would in general give jumps, incompatible with the $H^s$ regularity in \eqref{eq:stability-restriction} since $s = \frac{1}{2} + \varepsilon > \frac{1}{2}$. The profile of $u^{(r)}$ is continuous at the endpoints and constant on either side of the interval. Thus there are no point masses in the time derivative, and by \eqref{eq:KP}, \eqref{eq:mode-duhamel} and unitarity of $U(t)$,
\begin{equation}\label{eq:classical-extension-equation}
\begin{split}
(\partial_t + \mathcal{L})u^{(r)} &= -\frac{1}{2}\mathbf{1}_{[t_1,t_1+r]}\partial_x\big((u^{(r)})^2\big), \\
\sup_{t \in \R}\|u^{(r)}(t)\|_{\mathbf E^{\sigma'}} &= \sup_{t \in [t_1,t_1+r]}\|u(t)\|_{\mathbf E^{\sigma'}}.
\end{split}
\end{equation}

To see that $u^{(r)}$ depends continuously on $r$ in $F^{\sigma'}$, put $f = -\frac{1}{2}\partial_x(u^2)$ on $I$ and $M_{\sigma'} = \sup_{t \in I}\|f(t)\|_{\mathbf E^{\sigma'}}$. We have $M_{\sigma'} < \infty$ since $u$ is classical and
\begin{equation*}
\|f(t)\|_{\mathbf E^{\sigma'}} \lesssim_{\sigma'} \|f(t)\|_{H^{\sigma'+1}} \lesssim_{\sigma'} \|u(t)^2\|_{H^{\sigma'+2}} \lesssim_{\sigma'} \|u(t)\|_{H^{\sigma'+2}}^2.
\end{equation*}
For $0 \leq r < r+h \leq t_2-t_1$ let $v = u^{(r+h)} - u^{(r)}$. The extensions agree for $t \leq t_1+r$ and both equal $u$ on $[t_1,t_1+r]$. Subtracting the equations in \eqref{eq:classical-extension-equation} for the two extensions and applying Duhamel's formula gives
\begin{equation*}
\begin{split}
(\partial_t + \mathcal{L})v &= \big(\mathbf{1}_{[t_1,t_1+r+h]} - \mathbf{1}_{[t_1,t_1+r]}\big)f = \mathbf{1}_{(t_1+r,t_1+r+h]}f, \\
v(t) &= \int_{t_1+r}^{\min(t,t_1+r+h)} U(t-s)f(s)\,ds, \qquad t \geq t_1+r.
\end{split}
\end{equation*}
Hence by unitarity and \eqref{eq:forcing-L2-bound},
\begin{equation*}
\begin{split}
\sup_{t \in \R}\|v(t)\|_{\mathbf E^{\sigma'}} &\leq h M_{\sigma'}, \\
\|\mathbf{1}_{(t_1+r,t_1+r+h]}f\|_{N^{\sigma'}} &\leq C_{\sigma'}\sqrt{\delta}\Big(\int_{t_1+r}^{t_1+r+h} \|f(s)\|_{\mathbf E^{\sigma'}}^2\,ds\Big)^{\frac{1}{2}} \leq C_{\sigma'}\sqrt{\delta h}\,M_{\sigma'}.
\end{split}
\end{equation*}
Applying \eqref{eq:stability-linear} to $v$ and using $\delta \leq 1$ gives
\begin{equation}\label{eq:smooth-extension-continuity}
\|u^{(r+h)} - u^{(r)}\|_{F^{\sigma'}} \leq C_\sigma(h + \sqrt{h})M_{\sigma'}.
\end{equation}
For $u^{(0)}$ the forcing term vanishes, so by \eqref{eq:stability-linear} and \eqref{eq:smooth-extension-continuity},
\begin{equation*}
\|u^{(r)}\|_{F^{\sigma'}} \leq \|u^{(0)}\|_{F^{\sigma'}} + \|u^{(r)} - u^{(0)}\|_{F^{\sigma'}} \leq A\|u(t_1)\|_{\mathbf E^{\sigma'}} + C_\sigma(r + \sqrt{r})M_{\sigma'} < \infty.
\end{equation*}
The reverse triangle inequality now gives continuity of $r \mapsto \|u^{(r)}\|_{F^{\sigma'}}$ on $[0,t_2-t_1]$. We need no bound on $M_{\sigma'}$ uniform in $u$.

Put $x(r) = \|u^{(r)}\|_{F^1}$. For $\sigma' = 1$ the supremum in \eqref{eq:classical-extension-equation} is at most $R$ for every $r$. By \eqref{eq:stability-linear} and \eqref{eq:smooth-bilinear-cutoff} with both factors equal to $u^{(r)}$,
\begin{equation}\label{eq:smooth-linear-one}
\begin{split}
x(0) &\leq A\|u(t_1)\|_{\mathbf E^1}\leq AR, \\
x(r) &\leq A\Big(R + \frac{1}{2}\|\mathbf{1}_{[t_1, t_1+r]}\partial_x\big((u^{(r)})^2\big)\|_{N^1}\Big) \\
&\leq A\Big(R + \frac{1}{2}A\delta^{\frac{1}{4}}\cdot 2x(r)^2\Big) = AR + A^2\delta^{\frac{1}{4}}x(r)^2.
\end{split}
\end{equation}
The quadratic inequality in \eqref{eq:smooth-linear-one} allows arbitrarily large values of $x(r)$. It excludes $x(r) = 2AR$, since by \eqref{eq:smooth-delta-choice} this would imply
\begin{equation*}
2AR \leq AR + A^2\delta^{\frac{1}{4}}(2AR)^2 = AR\big(1 + 4A^3 R\delta^{\frac{1}{4}}\big) \leq \frac{3}{2}AR.
\end{equation*}
Since $x(0) < 2AR$, continuity gives $x(r) < 2AR$ throughout $[0,t_2-t_1]$. Taking $r = t_2-t_1$ for each solution we obtain
\begin{equation}\label{eq:smooth-F1-bound}
\|u_i^I\|_{F^1} \leq K_1 := 2AR, \qquad i = 1,2.
\end{equation}

Put $z=(u_1 + u_2)/2$, $w=u_1 - u_2$. By linearity in \eqref{eq:free-extension} and \eqref{eq:smooth-F1-bound},
\begin{equation*}
z^I=\frac{u_1^I + u_2^I}{2},\qquad \|z^I\|_{F^1}\leq\frac{1}{2}\Big( \|u_1^I\|_{F^1} + \|u_2^I\|_{F^1} \Big)\leq K_1.
\end{equation*}
Since $(u_1^I)^2 - (u_2^I)^2=2z^I w^I$, we obtain from \eqref{eq:classical-extension-equation} on $\R\times\T^2$,
\begin{equation*}
\begin{split}
(\partial_t + \mathcal L)w^I&=-\mathbf 1_I\partial_x(z^I w^I),\\
(\partial_t + \mathcal L)u_1^I&=-\frac{1}{2}\mathbf 1_I\partial_x\big( (u_1^I)^2 \big).
\end{split}
\end{equation*}
Thus in either product the first factor has $F^1$ norm bounded by $K_1$.

For the difference write
\begin{equation*}
X=\| w^I \|_{\overline{F}^0}, \qquad Y=\sup_{t \in I}\| w(t) \|_{L^2}, \qquad D=\| w(t_1) \|_{L^2}.
\end{equation*}
As $p\geq1$ we have $X\leq\|u_1^I\|_{F^1} + \|u_2^I\|_{F^1}\leq 2K_1$ by \eqref{eq:smooth-F1-bound}. By unitarity $Y = \sup_{t \in \R}\|w^I(t)\|_{L^2}$, so \eqref{eq:stability-linear} and \eqref{eq:smooth-bilinear-cutoff} give
\begin{equation*}
\begin{split}
X &\leq A\big(Y + \|\mathbf{1}_I\partial_x(z^I w^I)\|_{\overline{N}^0}\big) \\
&\leq A\big(Y + A\delta^{\frac{1}{4}}\|z^I\|_{F^1}\|w^I\|_{\overline{F}^0}\big) \leq A\big(Y + A\delta^{\frac{1}{4}} K_1 X\big).
\end{split}
\end{equation*}
To estimate $u_1$ in $\mathbf E^\sigma$ take instead
\begin{equation*}
X = \|u_1^I\|_{F^\sigma}, \qquad Y = \sup_{t \in I}\|u_1(t)\|_{\mathbf E^\sigma}, \qquad D = \|u_1(t_1)\|_{\mathbf E^\sigma}.
\end{equation*}
We have $X<\infty$ by \eqref{eq:smooth-extension-continuity} and the free estimate. Also $Y = \sup_{t\in \R}\|u_1^I(t)\|_{\mathbf E^\sigma}$ by \eqref{eq:classical-extension-equation}. With both factors equal to $u_1^I$, the two terms in \eqref{eq:smooth-bilinear-cutoff} for $N^\sigma$ agree, so
\begin{equation*}
\begin{split}
X &\leq A\Big(Y + \frac{1}{2}\|\mathbf{1}_I\partial_x \big((u_1^I)^2 \big)\|_{N^\sigma} \Big) \\
&\leq A\big(Y + A\delta^{\frac{1}{4}}\|u_1^I\|_{F^1}\|u_1^I\|_{F^\sigma} \big) \leq A\big(Y + A\delta^{\frac{1}{4}} K_1 X\big).
\end{split}
\end{equation*}

In both cases $Y$ is finite by classical regularity. Applying \eqref{eq:transport-energy-bound} with $b = w$, $u = z$ in the first case and \eqref{eq:smooth-higher-energy} with $u = u_1$ in the second, we get
\begin{equation*}
Y^2 \leq AD^2 + A\Big(\frac{|I|}{\delta} + \sqrt{\delta}\Big)K_1 X^2.
\end{equation*}
For $|I| \leq T_0 = \delta^{3/2}$ we have $|I|/\delta + \sqrt{\delta} \leq 2\sqrt{\delta}$. Thus the two estimates become
\begin{equation}\label{eq:smooth-difference-linear}
\begin{split}
X &\leq A\big(Y + A\delta^{\frac{1}{4}} K_1 X\big), \\
Y^2 &\leq A\big(D^2 + 2\sqrt{\delta} K_1 X^2\big).
\end{split}
\end{equation}
By \eqref{eq:smooth-delta-choice}, $A^2\delta^{1/4} K_1 = 2A^3 R\delta^{1/4} \leq \frac{1}{4}$, hence $X \leq 2AY$. Substituting in the second inequality in \eqref{eq:smooth-difference-linear} and using \eqref{eq:smooth-delta-choice} again gives
\begin{equation*}
Y^2 \leq AD^2 + 2A\sqrt{\delta} K_1(2AY)^2 = AD^2 + 16A^4 R\sqrt{\delta}\,Y^2 \leq AD^2 + \frac{1}{2}Y^2.
\end{equation*}
Thus $X + Y \leq (2A+1)\sqrt{2A}\,D$ for all $0 < \delta \leq \delta_0$, proving \eqref{eq:closure-persistence-v2} and \eqref{eq:closure-difference-v2}.
\end{proof}

\begin{proof}[Proof of Proposition \ref{prop:classical-bounds}]
By \eqref{eq:smooth-E1-bound}, for every $\phi \in \mathcal{D}_0$ with $\| \phi \|_{\mathbf E^1} \le R$,
\begin{equation*}
\sup_{t \in \R} \| S_0^\infty(t) \phi \|_{\mathbf E^1} \le C(1+R^2) \| \phi \|_{\mathbf E^1} \le C(R+R^3) =: R_1.
\end{equation*}
This proves \eqref{eq:classical-persistence-target} for $\sigma=1$. In Proposition \ref{prop:smooth-stability} we may use the radius $R_1$ at any starting time.

Fix an integer $\sigma \ge 2$ for the proof of \eqref{eq:classical-persistence-target}, and take $\sigma=2$ for \eqref{eq:classical-stability-target}. In each case set $\delta=\delta_0(R_1, \sigma)$, $T_0=\delta_0^{3/2}$. Divide $[0, T]$ into $N=\lceil T/T_0 \rceil$ equal intervals $I_j=[t_{j-1}, t_j]$. We apply \eqref{eq:closure-persistence-v2} with $u_2=0$ and \eqref{eq:closure-difference-v2}, respectively, to
\begin{equation*}
Y(t)=\| S_0^\infty(t)\phi \|_{\mathbf E^\sigma}, \qquad Y(t)=\| S_0^\infty(t)\phi-S_0^\infty(t)\psi \|_{L^2}.
\end{equation*}
In the latter case we take $\phi, \psi\in\mathcal D_0$ with $\|\phi\|_{\mathbf E^1}+\|\psi\|_{\mathbf E^1}\le R$. Since $t_j-t_{j-1}=T/N\le T_0$, it follows successively for $j=1, \ldots, N$ that
\begin{equation*}
\sup_{t\in I_j} Y(t)\le CY(t_{j-1})\le C^jY(0).
\end{equation*}
Thus $\sup_{0\le t\le T} Y(t)\le C^N Y(0)$ since $C\geq1$. Here $C$ and $N$ depend only on $R, T, \sigma$ for \eqref{eq:classical-persistence-target} and on $R, T$ for \eqref{eq:classical-stability-target}.

For negative times we use the reflection $\mathcal R f(x, y)=f(-x, -y)$. Since $p(-m,-n)=p(m,n)$ this preserves the norms in $L^2$ and $\mathbf E^\sigma$. As $\omega(-m,-n)=-\omega(m,n)$,
\begin{equation*}
\mathcal L\mathcal R=-\mathcal R\mathcal L,\qquad \partial_x\mathcal R=-\mathcal R\partial_x.
\end{equation*}
For $u(t)=S_0^\infty(t)\phi$, $\mathcal R u(-t)$ solves \eqref{eq:KP} with datum $\mathcal R\phi\in\mathcal D_0$. By uniqueness,
\begin{equation*}
S_0^\infty(-t)\phi=\mathcal R S_0^\infty(t)\mathcal R\phi,
\end{equation*}
giving both bounds on $[-T,0]$.
\end{proof}

\section{Proof of the main theorem}\label{sec:extension}

\subsection{The classical flow for data of constant \texorpdfstring{$x$}{x}-mean}\label{sec:classical-flow}

Each $\phi\in\mathcal D=\R+\mathcal D_0$ is written uniquely as $\phi=c+f$, $c=\widehat\phi(0,0)$, $f\in\mathcal D_0$. The Galilean transformation of $S_0^\infty(t)f$ defines the classical flow on $\mathcal D$ for all $t\in\R$ by
\begin{equation}\label{eq:constant-mode-flow}
S_{\mathrm{cl}}(t)(c+f)=c+\tau_{ct}S_0^\infty(t)f, \qquad (\tau_a h)(x, y)=h(x-a, y).
\end{equation}
In fact, if $v(t) = S_0^\infty(t)f$ and $u(t) = c + \tau_{ct}v(t)$, then $u(0) = \phi$ and by \eqref{eq:KP} for $v$,
\begin{equation*}
\partial_t u + \mathcal{L}u + u\partial_x u = \tau_{ct}\big(\partial_t v - c\partial_x v + \mathcal{L}v + c\partial_x v + v\partial_x v\big) = 0.
\end{equation*}
Thus $u$ is a classical solution and \eqref{eq:smooth-conservation} gives conservation of the mean, mass and Hamiltonian. Since the mean stays equal to $c$ and $S_0^\infty(t)$ commutes with translations, we have
\begin{equation*}
S_{\mathrm{cl}}(t)S_{\mathrm{cl}}(s)\phi = c + \tau_{ct}S_0^\infty(t)\big(\tau_{cs}S_0^\infty(s)f\big) = c + \tau_{c(t+s)}S_0^\infty(t+s)f = S_{\mathrm{cl}}(t+s)\phi,
\end{equation*}
so $S_{\mathrm{cl}}(t)^{-1} = S_{\mathrm{cl}}(-t)$.

As $\widehat{\tau_a h}(m,n) = e^{-ima}\widehat{h}(m,n)$, translations preserve the $L^2$ and $\mathbf E^\sigma$ norms. In particular $\|S_{\mathrm{cl}}(t)\phi\|_{\mathbf E^\sigma}^2 = |c|^2 + \|S_0^\infty(t)f\|_{\mathbf E^\sigma}^2$. If $\|\phi\|_{\mathbf E^1} \leq R$, it follows from \eqref{eq:smooth-E1-bound} and \eqref{eq:classical-persistence-target} that for $T > 0$ and integers $\sigma \geq 1$,
\begin{equation*}
\sup_{t \in \R}\|S_{\mathrm{cl}}(t)\phi\|_{\mathbf E^1} \lesssim \|\phi\|_{\mathbf E^1} + \|\phi\|_{\mathbf E^1}^3, \qquad \sup_{|t| \leq T}\|S_{\mathrm{cl}}(t)\phi\|_{\mathbf E^\sigma} \leq C_{R,T,\sigma}\|\phi\|_{\mathbf E^\sigma}.
\end{equation*}

When the means differ, we have to compare two translations in \eqref{eq:constant-mode-flow}. Let $\psi = d + g$ with $d \in \R$, $g \in \mathcal{D}_0$ and suppose $\|\phi\|_{\mathbf E^1} + \|\psi\|_{\mathbf E^1} \leq R$. Adding and subtracting $\tau_{ct}S_0^\infty(t)g$ gives
\begin{equation*}
\begin{split}
\|S_{\mathrm{cl}}(t)\phi - S_{\mathrm{cl}}(t)\psi\|_{L^2} &\leq |c-d| + \|S_0^\infty(t)f - S_0^\infty(t)g\|_{L^2} \\
&\quad + \|\tau_{ct}S_0^\infty(t)g - \tau_{dt}S_0^\infty(t)g\|_{L^2}.
\end{split}
\end{equation*}
By the fundamental theorem of calculus $\|\tau_a v - v\|_{L^2} \leq |a|\|\partial_x v\|_{L^2}$. Thus by \eqref{eq:smooth-E1-bound}, for $|t| \leq T$,
\begin{equation*}
\|\tau_{ct}S_0^\infty(t)g - \tau_{dt}S_0^\infty(t)g\|_{L^2} \leq |c-d|\,|t|\|\partial_x S_0^\infty(t)g\|_{L^2} \leq C_R T|c-d|.
\end{equation*}
Since $\|f\|_{\mathbf E^1} + \|g\|_{\mathbf E^1} \leq \|\phi\|_{\mathbf E^1} + \|\psi\|_{\mathbf E^1} \leq R$ and $\|\phi - \psi\|_{L^2}^2 = |c-d|^2 + \|f-g\|_{L^2}^2$, we get by \eqref{eq:classical-stability-target}, with a larger constant in the last inequality,
\begin{equation}\label{eq:full-classical-stability}
\begin{split}
\sup_{|t| \leq T}\|S_{\mathrm{cl}}(t)\phi - S_{\mathrm{cl}}(t)\psi\|_{L^2} &\leq (1 + C_R T)|c-d| + C_{R,T}\|f-g\|_{L^2} \\
&\leq C_{R,T}\|\phi - \psi\|_{L^2}.
\end{split}
\end{equation}

\subsection{Continuous extension to \texorpdfstring{$\mathbf E^1$}{E\string^1} and conservation laws}\label{sec:continuous-extension}

For $\phi \in \mathbf E^1$ set
\begin{equation*}
\phi_L(x,y) = \sum_{|m|,|n| \leq L}\widehat{\phi}(m,n)e^{i(mx+ny)}, \qquad u_L(t) = S_{\mathrm{cl}}(t)\phi_L.
\end{equation*}
Then $\phi_L \in \mathcal{D}$, $\|\phi_L\|_{\mathbf E^1} \leq \|\phi\|_{\mathbf E^1}$ and $\phi_L \to \phi$ in $\mathbf E^1$ by \eqref{eq:Enorm}. For any $T > 0$ we can take $R > 0$ with $R \geq 2\|\phi\|_{\mathbf E^1}$ in \eqref{eq:full-classical-stability} to get
\begin{equation*}
\sup_{|t| \leq T}\|u_L(t) - u_M(t)\|_{L^2} \leq C_{R,T}\|\phi_L - \phi_M\|_{L^2} \to 0 \qquad (L,M \to \infty).
\end{equation*}
Denote the limit in $C([-T,T];L^2)$ by $u = S(\cdot)\phi$. These limits agree on common intervals, so $u \in C(\R;L^2)$ and $S(0)\phi = \phi$.

The same $L^2$ limit is obtained for any sequence $\phi_j \in \mathcal{D}$ bounded in $\mathbf E^1$ with $\phi_j \to \phi$ in $L^2$. Indeed, take $R$ large enough that $\|\phi_j\|_{\mathbf E^1} + \|\phi_L\|_{\mathbf E^1} \leq R$ for all $j,L$. Comparing the data $\phi_j,\phi_L$ in \eqref{eq:full-classical-stability} and letting $L \to \infty$ gives
\begin{equation*}
\sup_{|t| \leq T}\|S_{\mathrm{cl}}(t)\phi_j - S(t)\phi\|_{L^2} \leq C_{R,T}\|\phi_j - \phi\|_{L^2} \to 0.
\end{equation*}
Taking $\phi_j = \phi \in \mathcal{D}$ gives $S(t)\phi = S_{\mathrm{cl}}(t)\phi$. For any $\phi,\psi \in \mathbf E^1$ we can truncate both data in \eqref{eq:full-classical-stability} to obtain in the limit
\begin{equation}\label{eq:full-extended-stability}
\sup_{|t| \leq T}\|S(t)\phi - S(t)\psi\|_{L^2} \leq C_{R,T}\|\phi - \psi\|_{L^2}, \qquad \|\phi\|_{\mathbf E^1} + \|\psi\|_{\mathbf E^1} \leq R.
\end{equation}

For each $t \in \R$ the Fourier coefficients of $u_L(t)$ converge to those of $u(t)$. Thus $\widehat{u}(t,0,n) = 0$ for $n \neq 0$, and by Fatou's lemma in \eqref{eq:Enorm} and the bound in Section \ref{sec:classical-flow},
\begin{equation*}
\|S(t)\phi\|_{\mathbf E^1} \leq \liminf_{L \to \infty}\|u_L(t)\|_{\mathbf E^1} \leq C\big(\|\phi\|_{\mathbf E^1} + \|\phi\|_{\mathbf E^1}^3\big).
\end{equation*}
Since the rectangular partial sums of $u(t)$ are continuous in $t$ with values in $\mathbf E^1$ and converge there at each $t$, $u$ is strongly measurable in $\mathbf E^1$. Thus $u \in C(\R;L^2) \cap L^\infty(\R;\mathbf E^1)$.

We shall use the group law to prove conservation of the Hamiltonian. For $s \in \R$, $S(s)\phi_L \to S(s)\phi$ in $L^2$ and all these functions belong to a fixed ball in $\mathbf E^1$. Thus by \eqref{eq:full-extended-stability} and the group law on $\mathcal{D}$ we have in $L^2$
\begin{equation*}
S(t)S(s)\phi = \lim_{L \to \infty} S(t)S(s)\phi_L = \lim_{L \to \infty} S(t+s)\phi_L = S(t+s)\phi.
\end{equation*}
In particular $S(t)^{-1} = S(-t)$. Passing to the $L^2$ limit in the first two identities of \eqref{eq:smooth-conservation} gives
\begin{equation*}
\int_{\T^2} u(t)\,d\mu = \int_{\T^2} \phi\,d\mu, \qquad \widetilde{E}^0(u(t)) = \widetilde{E}^0(\phi).
\end{equation*}
Also, uniformly on $[-T,T]$,
\begin{equation*}
\|u_L^2 - u^2\|_{L^1} \leq \big(\|u_L\|_{L^2} + \|u\|_{L^2}\big)\|u_L - u\|_{L^2} \to 0.
\end{equation*}
Testing the equation for $u_L$ against $\eta \in C_c^\infty((-T,T) \times \T^2)$ and letting $L \to \infty$ we obtain
\begin{equation*}
\int_{-T}^T \int_{\T^2} \Big(u(\partial_t \eta + \mathcal{L}\eta) + \frac{u^2}{2}\partial_x \eta\Big)\,d\mu\,dt = 0,
\end{equation*}
so $u$ is a distributional solution of \eqref{eq:KP}.

For the Hamiltonian, let $v \in \mathbf E^1$ and $c=\widehat{v}(0, 0)$. Recall from \eqref{eq:weight-comparison} and \eqref{eq:quadratic-energy} that
\begin{equation*}
\widetilde{E}^1(v) = K(v) - \frac{1}{3}\int_{\T^2} v^3\,d\mu, \qquad |c|^2 + K(v) \leq \|v\|_{\mathbf E^1}^2 \leq |c|^2 + 5K(v).
\end{equation*}
Only the quadratic part $K$ requires a lower semicontinuity argument. In fact, applying \eqref{eq:L4} to $f = v - c$ and using $K(f) = K(v)$, we get
\begin{equation*}
\|v\|_{L^4} \leq |c| + \|f\|_{L^4} \leq |c| + C\|f\|_{L^2}^{\frac{1}{4}} K(f)^{\frac{3}{8}} \lesssim \|v\|_{\mathbf E^1}.
\end{equation*}
For $\|v\|_{\mathbf E^1},\|w\|_{\mathbf E^1} \leq R$, H\"older's inequality gives
\begin{equation}\label{eq:cubic-continuity}
\begin{split}
\Big|\int_{\T^2} (v^3 - w^3)\,d\mu\Big| &\leq \|v-w\|_{L^2}\|v^2 + vw + w^2\|_{L^2} \\
&\leq \|v-w\|_{L^2}\big(\|v\|_{L^4}^2 + \|v\|_{L^4}\|w\|_{L^4} + \|w\|_{L^4}^2\big) \\
&\leq CR^2\|v-w\|_{L^2}.
\end{split}
\end{equation}

\begin{lemma}\label{lem:energy-convergence}
Suppose $v_j,v$ belong to a fixed ball in $\mathbf E^1$ and $v_j \to v$ in $L^2$. Then $\widetilde{E}^1(v) \leq \liminf_{j \to \infty}\widetilde{E}^1(v_j)$. If in addition $\widetilde{E}^1(v_j) \to \widetilde{E}^1(v)$, then $v_j \to v$ in $\mathbf E^1$.
\end{lemma}

\begin{proof}
By \eqref{eq:cubic-continuity} it suffices to prove both assertions with $K$ in place of $\widetilde{E}^1$. The Fourier coefficients of $v_j$ converge to those of $v$. Together with boundedness in $\mathbf E^1$ this gives $v_j\rightharpoonup v$ in $\mathbf E^1$ by density of trigonometric polynomials. Applying Fatou's lemma in \eqref{eq:quadratic-energy} to $v_j$ and $v_j + v$, we get
\begin{equation*}
K(v)\leq \liminf_{j\to \infty} K(v_j), \qquad 4K(v)\leq \liminf_{j\to \infty} K(v_j + v).
\end{equation*}
The first inequality proves lower semicontinuity. By the second one and the parallelogram identity,
\begin{equation*}
\limsup_{j\to \infty} K(v_j - v) = \limsup_{j\to \infty}\big(2K(v_j) + 2K(v) - K(v_j + v)\big)\leq 2\limsup_{j\to \infty} K(v_j) - 2K(v).
\end{equation*}
Thus $K(v_j)\to K(v)$ implies $K(v_j - v)\to 0$. Together with $\widehat{v_j}(0, 0)\to \widehat{v}(0, 0)$ this gives $v_j\to v$ in $\mathbf E^1$.
\end{proof}

Fix $t\in\R$. By Lemma~\ref{lem:energy-convergence} and conservation of the Hamiltonian for $u_L$,
\begin{equation*}
\widetilde{E}^1(S(t)\phi)\leq \liminf_{L\to \infty}\widetilde{E}^1(u_L(t)) = \lim_{L\to \infty}\widetilde{E}^1(\phi_L) = \widetilde{E}^1(\phi).
\end{equation*}
The last equality follows from the continuity of $K$ and \eqref{eq:cubic-continuity}. At time $-t$ we may start with $S(t)\phi$ since we already know that $S(-t)S(t)\phi=\phi$. Thus
\begin{equation*}
\widetilde{E}^1(\phi) = \widetilde{E}^1(S(-t)S(t)\phi)\leq \widetilde{E}^1(S(t)\phi).
\end{equation*}

Let $(t_j, \phi_j)\to(t, \phi)$ in $\R\times\mathbf E^1$. Choose $T, R>0$ with $|t|,|t_j|\leq T$ and $\|\phi_j\|_{\mathbf E^1}+\|\phi\|_{\mathbf E^1}\leq R$ for all $j$. By \eqref{eq:full-extended-stability} and $S(\cdot)\phi\in C(\R;L^2)$,
\begin{equation*}
\begin{split}
\|S(t_j)\phi_j - S(t)\phi\|_{L^2} &\leq \|S(t_j)\phi_j - S(t_j)\phi\|_{L^2} + \|S(t_j)\phi - S(t)\phi\|_{L^2} \\
&\leq C_{R, T}\|\phi_j - \phi\|_{L^2} + \|S(t_j)\phi - S(t)\phi\|_{L^2}\to 0.
\end{split}
\end{equation*}
The solutions are uniformly bounded in $\mathbf E^1$ and their Hamiltonians satisfy
\begin{equation*}
\widetilde{E}^1(S(t_j)\phi_j) = \widetilde{E}^1(\phi_j)\to \widetilde{E}^1(\phi) = \widetilde{E}^1(S(t)\phi).
\end{equation*}
By the second assertion of Lemma \ref{lem:energy-convergence}, $S(t_j)\phi_j\to S(t)\phi$ in $\mathbf E^1$. This proves joint continuity in $(t, \phi)$, in particular $S(\cdot)\phi\in C(\R;\mathbf E^1)$.

For every $T > 0$ we obtain
\begin{equation}\label{eq:smooth-energy-approximation}
S(\cdot)\phi_j\to S(\cdot)\phi \qquad \text{in } C([-T, T];\mathbf E^1).
\end{equation}
Indeed, choose $t_j$ where the maximum of $\|S(t)\phi_j - S(t)\phi\|_{\mathbf E^1}$ on $[-T, T]$ is attained. Along any subsequence with $t_j\to t$, both $S(t_j)\phi_j$ and $S(t_j)\phi$ converge to $S(t)\phi$ in $\mathbf E^1$. Thus the maxima tend to zero by compactness. By density of $\mathcal{D}$ in $\mathbf E^1$, $S_T^1(\phi)=S(\cdot)\phi|_{[-T, T]}$ is the unique continuous extension of the classical flow on this interval.

\subsection{Persistence of regularity and uniqueness in \texorpdfstring{$C(I;\mathbf E^3)$}{C(I; E\string^3)}}\label{sec:persistence}

Fix $T > 0$, an integer $\sigma\geq 1$ and $\phi\in \mathbf E^\sigma$. With $\phi_L,u_L$ as in Section \ref{sec:continuous-extension}, we have $\|\phi_L\|_{\mathbf E^r} \leq \|\phi\|_{\mathbf E^r}$ for $r = 1,\sigma$. Thus by Section \ref{sec:classical-flow},
\begin{equation*}
\sup_{|t| \leq T}\|u_L(t)\|_{\mathbf E^\sigma} \leq C(T,\sigma,\|\phi\|_{\mathbf E^1})\|\phi\|_{\mathbf E^\sigma}.
\end{equation*}
By \eqref{eq:smooth-energy-approximation}, $u_L \to S(\cdot)\phi$ in $C([-T,T];\mathbf E^1)$. In particular $\widehat{u_L}(t,m,n) \to \widehat{S(t)\phi}(m,n)$ for every $(m,n) \in \Z^2$ and $|t| \leq T$. Applying Fatou's lemma in \eqref{eq:Enorm} at each $t$ gives $\|S(t)\phi\|_{\mathbf E^\sigma} \leq \liminf_{L \to \infty}\|u_L(t)\|_{\mathbf E^\sigma}$, and hence
\begin{equation}\label{eq:regular-limit-persistence}
\sup_{|t| \leq T}\|S(t)\phi\|_{\mathbf E^\sigma} \leq C(T,\sigma,\|\phi\|_{\mathbf E^1})\|\phi\|_{\mathbf E^\sigma}.
\end{equation}

Suppose $\sigma \geq 2$. By \eqref{eq:regular-limit-persistence} and continuity in $L^2$, $S(t)\phi \rightharpoonup \phi$ in $\mathbf E^\sigma$ as $t \to 0$, first testing against trigonometric polynomials and then using density. To prove strong convergence, let
\begin{equation*}
K_\sigma(v) = \|\partial_x^\sigma v\|_{L^2}^2 + \|\partial_x^{\sigma-2}\partial_y v\|_{L^2}^2 = \sum_{(m,n) \in \Gamma} \big(|m|^{2\sigma} + |m|^{2\sigma-4}n^2\big)|\widehat{v}(m,n)|^2.
\end{equation*}
By \eqref{eq:higher-energy-equivalence} applied to $v-\widehat{v}(0,0)$ we have $\| v \|_{\mathbf E^\sigma}^2 \sim_\sigma |\widehat{v}(0,0)|^2+K_\sigma(v)$. As the mean is conserved, the argument for $K$ in Lemma \ref{lem:energy-convergence} reduces strong convergence to the estimate
\begin{equation*}
\limsup_{t\to 0}K_\sigma(S(t)\phi)\le K_\sigma(\phi).
\end{equation*}
The constant in \eqref{eq:regular-limit-persistence} need not approach $1$ as $T\to0$. For $c=\widehat\phi(0,0)$ write $v_L=S_0^\infty(\cdot)(\phi_L-c)$. We have
\begin{equation*}
\sup_{L,t} \|v_L(t) \|_{\mathbf E^1}\le R,\qquad R=R(\|\phi \|_{\mathbf E^1})\geq1,
\end{equation*}
by \eqref{eq:smooth-E1-bound}. In Proposition~\ref{prop:smooth-stability} take $\delta$ independent of $L$. Set
\begin{equation*}
0<\delta\leq\delta_0(R,\sigma),\quad 0<t\leq\delta^{\frac{3}{2}},\quad I=[0,t],\quad u_1=v_L,\quad u_2=0.
\end{equation*}
By \eqref{eq:smooth-F1-bound} and \eqref{eq:closure-persistence-v2}, with $A=A(\sigma)$,
\begin{equation*}
\|v_L^I\|_{F^1}\leq2AR,\quad \|v_L^I\|_{F^\sigma}\leq C_{R,\sigma}\|\phi_L-c\|_{\mathbf E^\sigma}\leq C_{R,\sigma}\|\phi_L\|_{\mathbf E^\sigma}.
\end{equation*}
In \eqref{eq:derivative-increment} of Section \ref{sec:higher-derivatives}, before applying \eqref{eq:higher-energy-equivalence}, the coefficient of $\|D^\alpha v_L(0)\|_{L^2}^2$ is one. Adding the two estimates for $\alpha = (\sigma,0)$ and $\alpha = (\sigma-2,1)$ gives
\begin{equation*}
\begin{split}
K_\sigma(v_L(t)) &\leq K_\sigma(v_L(0)) + C_\sigma\Big(\frac{t}{\delta} + \sqrt{\delta}\Big)\|v_L^I\|_{F^1}\|v_L^I\|_{F^\sigma}^2 \\
&\leq K_\sigma(\phi_L) + C_{R,\sigma}\sqrt{\delta}\|\phi_L\|_{\mathbf E^\sigma}^2,
\end{split}
\end{equation*}
where $t/\delta \leq \sqrt{\delta}$ and $C_{R,\sigma}$ is independent of $L$ and $\delta$. For $-\delta^{3/2} \leq t < 0$ we apply the estimate on $[0,|t|]$ to $s \mapsto \mathcal{R}v_L(-s)$, since the reflection $\mathcal{R}$ of Section \ref{sec:smooth-stability} preserves $K_\sigma$. By \eqref{eq:constant-mode-flow}, $K_\sigma(u_L(t)) = K_\sigma(v_L(t))$. Take $\delta = |t|^{2/3}$ so that $\delta^{3/2} = |t|$. As $\phi_L \to \phi$ in $\mathbf E^\sigma$, Fatou's lemma on the left-hand side gives
\begin{equation}\label{eq:higher-energy-increment}
K_\sigma(S(t)\phi) \leq K_\sigma(\phi) + C_{R,\sigma}|t|^{\frac{1}{3}}\|\phi\|_{\mathbf E^\sigma}^2, \qquad 0 < |t| \leq \delta_0^{\frac{3}{2}}.
\end{equation}

It follows from Fatou's lemma and \eqref{eq:higher-energy-increment} that
\begin{equation*}
K_\sigma(\phi) \leq \liminf_{t \to 0} K_\sigma(S(t)\phi) \leq \limsup_{t \to 0} K_\sigma(S(t)\phi) \leq K_\sigma(\phi).
\end{equation*}
Applying Fatou's lemma also to $S(t)\phi + \phi$ and using the parallelogram identity as in Lemma \ref{lem:energy-convergence}, we get $K_\sigma(S(t)\phi - \phi) \to 0$. The mean is constant, so $S(t)\phi \to \phi$ in $\mathbf E^\sigma$. For any $s \in \R$, $S(s)\phi \in \mathbf E^\sigma$ by \eqref{eq:regular-limit-persistence}. Using this datum at time zero we obtain $S(t+s)\phi = S(t)S(s)\phi \to S(s)\phi$ in $\mathbf E^\sigma$ as $t \to 0$, i.e., $S(\cdot)\phi \in C(\R;\mathbf E^\sigma)$.

To prove uniqueness in $C(I;\mathbf E^3)$ we estimate the integral in \eqref{eq:difference-equation} at each time by bounding $\partial_x z$ in $L^\infty$. Indeed, by \eqref{eq:reciprocal-weight-sum},
\begin{equation*}
\sum_{(m,n) \in \Gamma}\frac{1}{p(m,n)^2(1+|m|)^4} = \sum_{m \neq 0}(1+|m|)^{-4}\sum_{n \in \Z} p(m,n)^{-2} \lesssim \sum_{m \neq 0}(1+|m|)^{-2} < \infty.
\end{equation*}
For $v \in \mathbf E^3$ the Cauchy--Schwarz inequality in the Fourier series therefore gives
\begin{equation}\label{eq:regular-bounded-derivative}
\begin{split}
\|v\|_{L^\infty} + \|\partial_x v\|_{L^\infty} &\leq |\widehat{v}(0,0)| + \sum_{(m,n) \in \Gamma}(1+|m|)|\widehat{v}(m,n)| \\
&\leq |\widehat{v}(0,0)| + \Big(\sum_{\Gamma}\frac{1}{p(m,n)^2(1+|m|)^4}\Big)^{\frac{1}{2}} \\
&\qquad \times \Big(\sum_{\Gamma} p(m,n)^2(1+|m|)^6|\widehat{v}(m,n)|^2\Big)^{\frac{1}{2}} \\
&\leq C\|v\|_{\mathbf E^3}.
\end{split}
\end{equation}

Let $u_1,u_2 \in C(I;\mathbf E^3)$ be distributional solutions of \eqref{eq:KP} on a compact interval $I$. Put
\begin{equation*}
w = u_1 - u_2, \qquad z = \frac{u_1 + u_2}{2}, \qquad G = \partial_x(zw).
\end{equation*}
We have $(\partial_t+\mathcal L)w=-G$ since $zw=(u_1^2-u_2^2)/2$. By \eqref{eq:Enorm} and \eqref{eq:regular-bounded-derivative}, $w, z, \partial_x w, \partial_x z\in C(I;L^2)\cap C(I;L^\infty)$ and $G=w\partial_x z+z\partial_x w\in C(I;L^2)$.

In proving \eqref{eq:difference-equation} we do not assume $\mathcal L w\in L^2$. We cancel the linear term in the derivative of $|\widehat w|^2$ at each $\mathbf k=(m, n)\in\Z^2$ before summing. As in Section~\ref{sec:smooth-flow}, $\widehat w(\cdot, \mathbf k)\in C^1(I)$ and $\partial_t\widehat w=i\omega\widehat w-\widehat G$ with $\omega=0$ for $m=0$. Therefore
\begin{equation*}
\frac{d}{dt}|\widehat w|^2=2\Rea\big(i\omega|\widehat w|^2-\overline{\widehat w}\widehat G\big)=-2\Rea\big(\overline{\widehat w}\widehat G\big).
\end{equation*}
Integrating at fixed $\mathbf k$ from $a$ to $t$, $a, t\in I$, we obtain
\begin{equation*}
|\widehat{w}(t, \mathbf{k})|^2 - |\widehat{w}(a, \mathbf{k})|^2=-2\Rea\int_a^t \overline{\widehat{w}(s, \mathbf{k})}\,\widehat{G}(s, \mathbf{k})\,ds.
\end{equation*}
We may sum in $\mathbf k$ under the integral by Fubini. Indeed, for $s\in I$,
\begin{equation*}
\sum_{\mathbf{k}\in \Z^2}|\widehat{w}(s, \mathbf{k})\widehat{G}(s, \mathbf{k})|\leq \|w(s)\|_{L^2}\|G(s)\|_{L^2}\in L^1(I).
\end{equation*}
By Parseval's identity and integration by parts in $x$,
\begin{equation*}
\|w(t)\|_{L^2}^2 - \|w(a)\|_{L^2}^2 = -2\int_a^t \int_{\T^2} w\partial_x(zw)\,d\mu\,ds = -\int_a^t \int_{\T^2} (\partial_x z)w^2\,d\mu\,ds.
\end{equation*}
With $M = \sup_{s \in I}\|\partial_x z(s)\|_{L^\infty} < \infty$ by \eqref{eq:regular-bounded-derivative}, it follows that
\begin{equation*}
\big|\|w(t)\|_{L^2}^2 - \|w(a)\|_{L^2}^2\big| \leq M \int_{\min(a,t)}^{\max(a,t)} \|w(s)\|_{L^2}^2\,ds.
\end{equation*}
Hence $\|w(t)\|_{L^2}\leq \exp(M|t-a|/2)\|w(a)\|_{L^2}$ for $a, t\in I$ by Gr\"onwall in both directions. Taking $w(a)=0$ proves uniqueness.

\begin{proof}[Proof of Theorem~\ref{thm:main}]
Let $\phi\in\mathbf E^\infty$. For the distributional solution constructed in Section~\ref{sec:continuous-extension} we proved \eqref{eq:regular-limit-persistence} and continuity in each of the norms $\|\cdot\|_{\mathbf E^\sigma}$. Thus
\begin{equation*}
S(\cdot)\phi\in\bigcap_{\sigma\geq 1}C(\R;\mathbf E^\sigma)=C(\R;\mathbf E^\infty).
\end{equation*}
On compact intervals containing zero we have uniqueness in $C(I;\mathbf E^3)$. Thus $S^\infty(t)\phi=S(t)\phi$, and \eqref{eq:target-persistence} follows, proving (i).

For every $T > 0$, \eqref{eq:smooth-energy-approximation} gives continuity of $\phi \mapsto S(\cdot)\phi|_{[-T,T]}$ from $\mathbf E^1$ to $C([-T,T];\mathbf E^1)$. Since $\mathbf E^\infty$ contains $\mathcal{D}$ and is therefore dense in $\mathbf E^1$, this is the unique continuous extension $S_T^1$ in \eqref{eq:target-flow}. The extensions agree on common intervals. Section \ref{sec:continuous-extension} gives $S(0)\phi = \phi$, the equation \eqref{eq:KP} in distributions and the group law. The Lipschitz bound \eqref{eq:target-lipschitz} in (ii) follows from \eqref{eq:full-extended-stability}, including for data with different means.

Finally, Section \ref{sec:continuous-extension} gives conservation of the mean and \eqref{eq:target-conservation} for every $\phi \in \mathbf E^1$, proving (iii).
\end{proof}

\section*{Acknowledgements}
A.R. was partially supported by a grant of the Ministry of Research, Innovation and Digitization, CCCDI - UEFISCDI, project number ROSUA-2024-0001, within PNCDI IV.

\section*{Use of artificial intelligence}
The research was carried out in 2025 and 2026. All mathematical ideas, arguments and computations are the work of the authors. In preparing the manuscript, the authors used ChatGPT-6 to help organize the exposition, revise the prose, proofread the text and check spelling. We reviewed the manuscript, made the changes we considered necessary and take full responsibility for the final version.

\begingroup
\renewcommand{\bibliofont}{\small}

\endgroup
\end{document}